\documentclass[reqno]{amsart}
\usepackage{textcomp}

\usepackage[dvipsnames]{xcolor}
\usepackage{amsmath}
\usepackage{amsthm}
\usepackage{hyperref}
\usepackage{doi}
\usepackage{amsfonts,graphics,amsthm,amsfonts,amscd,latexsym}
\usepackage{tikz-cd}
\usepackage{epsfig}
\usepackage{flafter}
\usepackage{longtable}
\usepackage{mathtools}
\usepackage{comment}
\usepackage{stmaryrd}
\usepackage{booktabs}
\usepackage{enumitem}
\usepackage{tabularx}
\usepackage{caption}

\usepackage{mathabx,epsfig}

\hypersetup{
    colorlinks=true,    
    linkcolor=blue,          
    citecolor=blue,      
    filecolor=blue,      
    urlcolor=blue           
}
\usepackage{tikz}
\usetikzlibrary{graphs,positioning,arrows,shapes.misc,decorations.pathmorphing}

\tikzset{
    >=stealth,
    every picture/.style={thick},
    graphs/every graph/.style={empty nodes},
}

\tikzstyle{vertex}=[
    draw,
    circle,
    fill=black,
    inner sep=1pt,
    minimum width=5pt,
]
\usepackage[position=top]{subfig}
\usepackage{amssymb}
\usepackage{color}

\calclayout

\usetikzlibrary{decorations.pathmorphing}
\tikzstyle{printersafe}=[decoration={snake,amplitude=0pt}]

\newcommand{\Proj}{\operatorname{Proj}}

\newcommand{\Spec}{\operatorname{Spec}}

\newcommand{\vol}{\operatorname{vol}}

\newcommand{\Gm}{\mathbb{G}_m}
\newcommand{\gr}{\operatorname{gr}}

\newcommand{\pp}{\mathbb{P}}

\newcommand{\qq}{\mathbb{Q}}
\newcommand{\zz}{\mathbb{Z}}

\newcommand{\cc}{\mathbb{C}}

\newcommand{\oo}{\mathcal{O}}

\def\O#1.{\mathcal {O}_{#1}}   
\def\pr #1.{\mathbb P^{#1}}    
\def\af #1.{\mathbb A^{#1}}   
\def\ses#1.#2.#3.{0\to #1\to #2\to #3 \to 0} 
\def\xrar#1.{\xrightarrow{#1}}   
\def\K#1.{K_{#1}}      
\def\bA#1.{\mathbf{A}_{#1}}   
\def\bM#1.{\mathbf{M}_{#1}}    
\def\bL#1.{\mathbf{L}_{#1}}    
\def\bB#1.{\mathbf{B}_{#1}}    
\def\bK#1.{\mathbf{K}_{#1}}   
\def\subs#1.{_{#1}}     
\def\sups#1.{^{#1}}

\DeclareMathOperator{\Supp}{Supp}

\usepackage{tikz}
\usetikzlibrary{matrix,arrows,decorations.pathmorphing}

\newtheorem{theorem}{Theorem}[section]
\newtheorem{lemma}[theorem]{Lemma}
\newtheorem{proposition}[theorem]{Proposition}
\newtheorem{corollary}[theorem]{Corollary}

\theoremstyle{definition}

\newtheorem{definition}[theorem]{Definition}
\newtheorem{example}[theorem]{Example}

\newtheorem{setting}[theorem]{Setting}

\theoremstyle{remark}
\newtheorem{remark}[theorem]{Remark}

\numberwithin{equation}{section}

\usepackage[all]{xy}

\begin{document}
\title[Orbifold degenerations of del Pezzo surfaces]{Orbifold degenerations of del Pezzo surfaces}

\author[J.~Moraga]{Joaqu\'in Moraga}
\address{UCLA Mathematics Department, Box 951555, Los Angeles, CA 90095-1555, USA
}
\email{jmoraga@math.ucla.edu}

\author[J.P.~Z\'u\~niga]{Juan Pablo Z\'u\~niga}
\address{UCLA Mathematics Department, Box 951555, Los Angeles, CA 90095-1555, USA
}
\email{jpzuniga@math.ucla.edu}


\begin{abstract}
In this paper, we study orbifold degenerations of smooth del Pezzo surfaces. We study them from the perspective of cluster type surfaces.
Cluster type surfaces are special compactifications of $\mathbb{G}_m^2$ on which the volume form has no zeros. 
We prove that Fano orbifold degenerations of smooth del Pezzo surfaces are of cluster type except for an explicit bounded family. Furthermore, we show that except for an explicit bounded family, Fano orbifold degenerations of del Pezzo surfaces admit a toric degeneration. 
From the perspective of klt surfaces, we give a characterization of cluster type pairs in terms of the singularities of the linear system $|-K_X|$ and the fundamental group of $X$ minus some of its singular points. Finally, we give a complete characterization of slc degenerations of the complex projective plane and some partial
results on the slc degenerations of smooth del Pezzo surfaces depending on the coregularity.
\end{abstract} 

\maketitle

\setcounter{tocdepth}{1}
{\linespread{0.95}\selectfont\tableofcontents}
\removelastskip\bigskip
\section{Introduction}

One of the aims of algebraic geometry is the classification of smooth projective varieties. 
Among smooth projective varieties the classification of smooth Fano varieties is an active topic of research, i.e., smooth projective varieties with anti-ample canonical divisor.
The only smooth Fano curve is the projective line. 
The Italian school of algebraic geometers classified smooth Fano surfaces in $10$ families: the projective plane $\pp^2$, the product of two projective lines $\pp^1\times \pp^1$, and the blow-up of $\pp^2$ in at most $8$ points in general position. These are known as {\em del Pezzo surfaces}. 
With the development of moduli it becomes natural to study degeneration of smooth projective varieties that have been already classified. We mostly focus on degenerations which have reasonable singularities.
For instance, an important class of singularities is that of finite quotient singularities, also known as orbifold singularities. 
Another important class is the one of semi-log canonical singularities~\cite[Definition 5.10]{Kol13}. Roughly speaking, semi-log canonical singularities are higher-dimensional generalizations of normal crossings of curves.
The degenerations with orbifold or semi-log canonical singularities are paramount for the development of many moduli theories such as K-moduli, GIT-moduli, and KSBA moduli (see, e.g.,~        \cite{BW79,Has99,ACT02,OSS16,Zha24,FSW25,Sch26}).

We review some of the main results in the study of degenerations of smooth del Pezzo surfaces. 
This topic was essentially started by Badescu who, in 1986, proved some structural theorems for the degenerations of smooth rational surfaces. In~\cite{Bad86}, they proved that a normal degeneration would be rational with rational singularities or its minimal resolution is ruled over a curve of genus $g>0$. 
In~\cite{Fuj90}, Fujita find exactly six types of reducible simple normal crossing with smooth total space and relative antiample canonical divisor.
Later, Kachi proved that every single of the six types obtained by Fujita admits an smoothing with smooth total space~\cite{Kac07}.
Later in 1991, Manetti proved that a normal orbifold degeneration of $\pp^2$ is automatically $\qq$-Gorenstein and has at most three Wahl singularities~\cite{Man91}. 
In~\cite{Hac04}, Hacking proves some structural theorems for non-normal surface limits of $\pp^2$. He also classifies the normal strictly lc degenerations of $\pp^2$.
In~\cite{HP10}, Hacking and Prokhorov proved that orbifold degenerations of $\pp^2$ is a partial smoothing of $\pp(a^2,b^2,c^2)$ where $(a,b,c)\in \zz_{\geq 1}^3$ is a Markov triple, i.e., it satisfies $a^2+b^2+c^2=3abc$. Furthemore, they classify all degenerations of del Pezzo surfaces with Picard rank $1$.
In~\cite{OSS16}, identify the Gromov-Hausdorff compatifications of moduli spaces of del Pezzo surfaces in degrees $1$ through $4$. 
In~\cite{KNP17}, based on ideas from Mirror Symmetry, Kasprzyk, Nill, and Prince give a description of toric limits of del Pezzo surfaces up to combinatorial mutations. 
In~\cite{UZ25}, Urz\'ua and Z\'u\~niga classify the possible Wahl singularities that appear in the orbifold degenerations of smooth del Pezzo surfaces. 
Finally, in~\cite{Zun26}, Z\'u\~niga proved that every orbifold degeneration of $\pp^1\times \pp^1$ or $\mathbb{F}_1$ is a partial $\qq$-Gorenstein smoothing of a toric surface. 

The aim of this paper is to study degenerations of smooth del Pezzo surfaces from the perspective of cluster type geometry. A cluster type surface $X$ is a compactification of $\mathbb{G}_m^2$ on which the volume form of the algebraic torus has no zeros. We refer the reader to~\cite{Mor26} for a complete account of the recent developments on cluster type varieties. Our philosophy is that mildly singular degenerations of smooth del Pezzo surfaces are either cluster type or belong to a bounded family of surfaces. Our first set of results focuses on the characterizations of cluster type surfaces by studying their topology and singularities of their anti-pluricanonical systems.

\subsection{Cluster type surfaces} 
Cluster type varieties were introduced by the Enwright, Figueroa, and the first author in~\cite{EFM24}. Cluster type surfaces are a natural generalization of toric surfaces. However, cluster type surfaces may have interesting moduli, unlike toric surfaces. For instance, any smooth del Pezzo surface of degree at least two is of cluster type (see, e.g.~\cite[Theorem 3.8.(1)]{Mor26}). 
For a smooth projective surface $X$ the cluster type condition is equivalent to $|-K_X|$ admitting a nodal singular element (see, e.g,~\cite[Proposition 1.3]{GHK15} and~\cite[Theorem 3.7]{Mor26}). 
However, understanding the cluster type condition for singular surfaces is harder. Indeed, a Gorenstein orbifold projective surface $X$ may fail to be of cluster type even if it admits a singular nodal element in $|-K_X|$ (see Example~\ref{ex:condition-4}).
In~\cite{MY24}, Y\'a\~nez and the first author characterized which Gorenstein del Pezzo surfaces of Picard rank one are of cluster type. Our first main contribution is a characterization of cluster type surfaces from a topological perspective.

\begin{theorem}\label{thm:topological-characterization}
Let $X$ be a projective klt surface
and let $B$ be a boundary divisor on $X$.
Let $p_1,\dots,p_k\in X$ be the singularities of $X$ not contained in $B$. Then, the pair $(X,B)$ is of cluster type if and only if the following conditions are satisfied
\begin{enumerate}
\item[{\rm (i)}] $K_X+B\sim 0$; 
\item[{\rm (ii)}] ${\rm coreg}(X,B)=0$;
\item[{\rm (iii)}] $X\setminus B$ has only $A_n$ singularities; and 
\item[{\rm (iv)}] we have $\pi_1(X\setminus \{p_1,\dots,p_k\})=\{1\}$. 
\end{enumerate} 
\end{theorem} 

In Examples~\ref{ex:condition-1}--\ref{ex:condition-4}, we show that every single of the conditions (i)-(iv) in Theorem~\ref{thm:topological-characterization} are necessary. 
Then, we prove another interesting fact. 
When the volume of $X$ is large enough, the topological obstructions in Theorem~\ref{thm:topological-characterization} disappear. The following theorem is proved using tools from birational geometry.

\begin{theorem}\label{thm:large-volume-ct}
Let $X$ be a projective klt surface with a nodal singular element in $|-K_X|$. Then, the following statement holds 
\begin{enumerate}
\item[{\rm (i)}] If ${\rm vol}(X)>4$, then $X$ is of cluster type if and only if $|-K_X|$ admits a singular nodal element. 
\item[{\rm (ii)}] If $X$ is non-Gorenstein and $\vol(X)>\frac{4}{3}$, then $X$ is of cluster type if and only if $|-K_X|$ admits a singular nodal element.
\end{enumerate} 
\end{theorem} 

In Proposition~\ref{prop:Gor-non-cluster} and Example~\ref{ex:vol-4-3}, we show that the bounds $4$ and $\frac{4}{3}$ in Theorem~\ref{thm:large-volume-ct} are optimal.

\subsection{Orbifold degenerations of del Pezzo surfaces} 

We turn to explain the main theorem of this paper. 
Our main theorem gives a complete characterization of klt Fano degenerations of smooth del Pezzo surfaces. 

\begin{theorem}\label{thm:deg-toric-ct}
There exist two bounded families $\mathcal{F}\subsetneq\mathcal{G}$ satisfying the following. Let $X$ be a klt Fano degeneration of a smooth del Pezzo surface. Then exactly one of the following three cases occurs:
\begin{enumerate}
    \item the surface $X$ is of cluster type and admits a toric degeneration; or 
    \item the surface $X$ belongs to $\mathcal{G}\setminus\mathcal{F}$, is not of cluster type  and admits a toric degeneration.
    \item the surface $X$ belongs to $\mathcal{F}$ and is neither of cluster type nor admits a toric degeneration.
\end{enumerate}
\end{theorem}
We explicitly describe the families $\mathcal{F}$ and $\mathcal{G}$ in Theorem \ref{thm:explicit}.  Both families $\mathcal{F}$ and $\mathcal{G}$ consists only of Gorenstein surfaces or del Pezzo surfaces with a single non-Gorenstein singularity of type $\frac{1}{4}(1,1)$ and volume equal to one. We present some examples of elements in $\mathcal{F}$ and $\mathcal{G}$ of Theorem~\ref{thm:deg-toric-ct}.
A smooth del Pezzo of degree one may not be of cluster type, but it always admits a toric degeneration (see~\cite[Remark 4.5]{Prz18}). This gives an example of a surface in the bounded family $\mathcal{G}$. The first author and Y\'a\~nez proved that the Gorenstein del Pezzo surface $X$ with singularity basket $R(X)=4A_2$ is not cluster type (see~\cite[Theorem 1.3]{MY24}). Below, we prove that any surface with $|X^{\rm sing}|>\rho(X)+2$ does not admit a toric degeneration (see Proposition~\ref{prop:toric-deg-sing}). Hence, the surface $X$ is an example in the family $\mathcal{F}$. 

The proof of Theorem~\ref{thm:deg-toric-ct} uses tools from birational geometry, theory of complements,  cluster type geometry, and K-stability.
From the cluster type geometry perspective, the proof of Theorem~\ref{thm:deg-toric-ct} will use similar techniques to those used to prove Theorem~\ref{thm:topological-characterization} and Theorem~\ref{thm:large-volume-ct}.(ii).

To complement the previous theorem, we present the following result that characterizes toric degenerations of smooth del Pezzo surfaces from their defining polytope.

\begin{theorem}\label{thm:toric-cases}
Let $X=X(\Sigma)$ be a projective toric surface over $\cc$. Let $v_1,\dots,v_k\in \zz^2$ be the primitive ray generators of $\Sigma$. With cyclic indices, for each $i\in \{1,\dots,k\}$, we set
\[
\ell_i:={\rm length}[v_i,v_{i+1}] \quad \text{ and } \quad m_i:=\frac{\ell_i^2}{\det(v_i,v_{i+1})}.
\]
Then $X$ admits a $\qq$-Gorenstein smoothing to a smooth del Pezzo surface if and only if for each $i\in \{1,\dots,k\}$ we have $m_i\in \zz_{>0}$ and $\sum_{i=1}^k m_i\leq 11$.
\end{theorem} 

Let us emphasize that the previous theorem is well-known to the experts. However, a proof in the general cases has not been written, so we give a short argument for the sake of completeness.

\subsection{Slc degenerations of del Pezzo surfaces}
In this subsection, we discuss semi-log canonical degenerations of del Pezzo surfaces of smooth del Pezzo surfaces. Theorem~\ref{thm:deg-toric-ct} completely handles klt degenerations. In the case that the degeneration is normal, we can control the Cartier index of the central fiber to obtain a boundedness result. On the other hand, in the non-normal case of coregularity one, we will argue that the conductor is a rational curve. Depending whether such rational curve contains two or three singular points, we will prove that the central fiber is of cluster type or belongs to a bounded family. This leads to the following theorem. 

\begin{theorem}\label{thm:slc-deg-nice-cases}
There exists a bounded family $\mathcal{F}$ of lc surfaces satisfying the following.
Let $X$ be an slc Fano degeneration of a smooth del Pezzo surface. Assume that either $X$ is normal or ${\rm coreg}(X)=1$. Then, an irreducible component of the normalization of $X$ is either of cluster type or belongs to $\mathcal{F}$.
\end{theorem} 

Finally, we discuss non-normal degenerations of $\pp^2$ of coregularity zero. These surfaces have been studied by Hacking in his Ph.D. thesis~\cite{Hac04}.
In this case, we want to show that the central fiber admits a $1$-complement, i.e., an slc anti-canonical curve. To do so, we want to argue that the central fiber has no dihedral conductors in the sense of Hacking (see~\cite[Theorem 5.1.(3) and Notation 5.2]{Hac04}). We give a symplectic argument. 
If such dihedral conductor exists, then the central fiber admits a Lagrangian Klein bottle on its smooth locus. 
This Klein bottle can be lifted to nearby fibers by using symplectic parallel transport and it remains Lagrangian. However, the complex projective plane $\pp^2$ admits no Lagrangian Klein bottles (see~\cite[Theorem 0.1]{She09}).
The non-existence of these dihedral conductors implies that the central fiber admits a $1$-complement. By analyzing the Milnor fibers of the conductor, we can control the Picard rank of the components of the central fiber. This leads to the following theorem.

\begin{theorem}\label{thm:slc-deg-p2}
Let $X$ be an slc Fano degeneration of $\pp^2$. 
Assume that ${\rm coreg}(X)=0$. Then, any irreducible component of the normalization of $X$ is of cluster type. Furthermore, at most $3$ of such irreducible components can be non-toric.
\end{theorem} 

\subsection*{Acknowledgments}
The second author wishes to express his gratitude to his Ph.D. advisor, Giancarlo Urz\'ua, for introducing him to the study of degenerations of rational surfaces and for his patience and support throughout his doctoral studies.
The authors wants to give special thanks to Audric Lebovitz for several discussions related to cluster type surfaces and explaining to them how to construct some toric degenerations. The authors also want to thank Burt Totaro, Karol Palka, and Yuri Prokhorov for comments and questions during the preparation of this manuscript. In Appendix~\ref{appendix-A}, we explain how AI was used in the preparation of this manuscript.

\section{Preliminaries}
Throughout this paper we work over the field of complex numbers.
We refer the reader to~\cite{KM98,Kol13} for standard results on birational geometry and singularities of the MMP.
For a normal surface $X$, we denote by $R(X)$ its singularity basket, written as the formal sum of its singularity types counted with multiplicity.
In this section, we present some preliminary results regarding T-singularities, Wahl singularities, Milnor numbers, Noether formula, and cluster type surfaces. 

\subsection{Degenerations of rational surfaces}\label{subsec:Degenerations-of-rational-surfaces} In this subsection, we introduce the concept of T-singularities and Wahl singularities. 

\begin{definition}
A \emph{T-singularity} is a 2-dimensional quotient singularity that admits a $\qq$-Gorenstein smoothing. It is either a Du Val singularity or a cyclic quotient singularity of the form $\frac{1}{dn^2}(1,dna-1)$, where $d\geq 1$ and $0<a<n$ are coprime integers.

A \emph{Wahl singularity} is a T-singularity with $d=1$, i.e., a cyclic quotient singularity of the form $$\frac{1}{n^2}(1,na-1).$$
\end{definition}

For $(X;p)$ a $T$-singularity the \emph{Milnor number} is $\mu_p:=b_2(M_p)$, where $M_p$ is the Milnor fiber of its $\qq$-Gorenstein smoothing.
One has $\mu_p=r$ for a Du Val singularity of type $A_r$, $D_r$ or $E_r$, and $\mu_p=d-1$ for $\frac{1}{dn^2}(1,dna-1)$ (see \cite[Section~3]{Man91}).
In particular Wahl singularities have $\mu_p=0$. For normal projective surfaces with at most T-singularities, we have the following Noether's formula (see ~\cite[Proposition~2.6]{HP10}).

\begin{proposition}\label{prop:Noether}
Let $X$ be a normal projective surface with T-singularities.
Then
\[
K_X^2+\chi_{\operatorname{top}}(X)+\sum_{p\in X^{\rm sing}}\mu_p=12\chi(\mathcal{O}_X).
\]
\end{proposition}

The deformations we consider in the present paper require that the central fiber is reduced in the total space.

\begin{definition}\label{def:Orbifold-deg}
Let $X$ be a normal projective klt surface. An \emph{orbifold degeneration of $X$} is a proper flat morphism
$\pi\colon\mathcal{X}\to \mathbb{D}$
satisfying the following conditions:
\begin{enumerate}
\item the variety $\mathcal{X}$ is a threefold and $K_{\mathcal{X}}$ is $\mathbb{Q}$-Cartier;
\item the central fiber $\mathcal{X}_0:=\pi^*\{0\}$ is a reduced normal surface with at most quotient singularities;
\item For $t\neq 0$, the fiber $\mathcal{X}_t$ is isomorphic to to $X$.
\end{enumerate}
\end{definition}

If $\mathcal{X}\rightarrow \mathbb{D}$ is an orbifold degeneration of $X$ then the central fiber $\mathcal{X}_0$ is klt and the equality 
\[
(K_{\mathcal{X}}+\mathcal{X}_0)|_{\mathcal{X}_0}\sim_\qq K_{\mathcal{X}_0} 
\]
holds. Indeed, as $\pi^*\{0\}=\mathcal{X}_0$ the variety $\mathcal{X}$ does not have singularities of codimension two along $\mathcal{X}_0$. For such degenerations we write $\mathcal{X}_t\rightsquigarrow \mathcal{X}_0$. 
For degenerations of smooth rational surfaces with $K_{\mathcal{X}_t}^2\geq 1$, we list a few classical results (see~\cite[Lemma~1.2]{Man91}).

\begin{theorem}\label{thm:rational-degeneration}
Let $\mathcal{X}\to\mathbb{D}$ be a normal projective degeneration with smooth general fiber $\mathcal{X}_t$. Assume that
$p_g(\mathcal{X}_t)=q(\mathcal{X}_t)=0$. Then
$\rho(\mathcal{X}_0)\leq \rho(\mathcal{X}_t)$.
Moreover, if $\mathcal{X}_t$ is rational and $K^2_{\mathcal{X}_t}\geq 0$, and $\mathcal{X}_0$ has at most rational singularities, then $\mathcal{X}_0$ is rational.
\end{theorem}
In particular, Noether formula for rational surfaces with T-singularities (see Proposition~\ref{prop:Noether}) becomes 
\begin{equation}\label{eq:Noether-eq}
K_X^2+\rho(X)+\sum_{p\in X^{\rm sing}}\mu_p=10.
\end{equation}
If $\mathcal{X}_t\rightsquigarrow \mathcal{X}_0$ is a $\qq$-Gorenstein degeneration of a rational surface with $K_{\mathcal{X}_t}^2\geq 1$ by upper semi-continuity of the cohomology dimension function $t\mapsto h^i(X,nK_{\mathcal{X}_t})$ for any $n\in\zz$ (see \cite[Lemma 1.3]{Bad86}), it follows that the central fiber $\mathcal{X}_0$ satisfies $h^0(X,-K_{\mathcal{X}_0})\geq 1$. The following result shows that $\mathcal{X}_0$ is always unobstructed (see~\cite[Proposition 5.3]{M96}).

\begin{proposition}\label{prop:no-obstruction}
Let $X\subset \pp^n $ be a normal projective surface with $H^2(X,\oo_X)=H^1(X,\oo_X)=0$, and $h^0(X,-K_X)\geq 1$ with at most rational singularities. Then, we have 
\[
H^2\left(X,T_X\right)=H^1\left(X,\mathcal{O}_X(1)\right)=0.
\] 
\end{proposition}
For rational surfaces with T-singularities such that $-K_X$ is big and nef it holds that 
\[
h^0(\mathcal{O}_X(-n K_X))=1+\frac{1}{2}n(n+1)K_X^2
\]
(see~\cite[Proposition 2.6]{HP10}). In particular, del Pezzo surfaces with T-singularities are unobstructed and consequently, they admit a global $\qq$-Gorenstein smoothing.

\subsection{Cluster type surfaces}
In this subsection, we recall the concept of cluster type surfaces
and a statement regarding the number of singular points of cluster type surfaces.

Let $\Omega=\frac{du}{u}\wedge\frac{dv}{v}$ on
$\mathbb{G}_m^2=\operatorname{Spec}\mathbb{C}[u^{\pm1},v^{\pm1}]$. A pair $(X,B)$, with $X$ a normal projective surface and $B$ reduced, is of \emph{cluster type} if there is an embedding $j\colon\mathbb{G}_m^2\dashrightarrow X$ in codimension $1$ such that $\operatorname{div}_X(j_*\Omega)=-B$. The surface $X$ is said of cluster type if some $(X,B)$ is of cluster type (see~\cite{EFM24,Mor26}). Assume that $X$ is klt. If the pair $(X,B)$ is of cluster type, then $K_X+B\sim 0$, $B$ is reduced, and $B$ is either an irreducible rational curve with one node or a cycle of smooth rational curves. The singular points of $X$ away from $B$ are of type $A_n$ (see~\cite[Proposition~5.1]{EFM24}). The singular points of $X$ on $B$ are cyclic quotient singularities at nodes of $B$, where $(X,B)$ is locally toric~\cite[Theorem~4.15]{KM98}. In particular, the surface $X$ has only cyclic quotient
singularities. For a klt del Pezzo surfaces, we have the following bound on the number of singularities of $X$ (see~\cite[Theorem 1.13]{EFM24}).

\begin{lemma}\label{lem:singbound}
If $(X,B)$ is of cluster type and $X$ is del Pezzo, then $| X^{\rm sing}|\leq\rho(X)+2$.
\end{lemma}

\section{Cluster type surfaces}

In this section, we will prove several results regarding characterizations and detections of cluster type surfaces. In Subsection~\ref{subsec:top-char}, we will prove a topological characterizations of cluster type surfaces. In Subsection~\ref{subsec:finite-cover}, we will study finite covers of surfaces with only toric singularities. Finally, in Subsection~\ref{subsec:large-vol} we study klt Fano surfaces with large volume and when these are cluster type surfaces.

\subsection{A topological characterization of cluster type surfaces}\label{subsec:top-char}

In this subsection, we give a topological characterization of cluster type surfaces. Towards the end of the section, we will show that all the conditions in our characterization are indeed necessary.
First, we will prove the following lemma regarding log smooth Calabi--Yau surface pairs that have a positive component in the boundary.

\begin{lemma}\label{lem:torus-avoiding-curves}
Let $(S,B)$ be a log smooth Calabi--Yau surface pair of index one and coregularity zero. Let $E\subset S$ be a union of curves disjoint from $B$. 
Assume that $B$ has an irreducible component $C$ for which $C^2>0$. Then $S\setminus (B\cup E)$ contains an algebraic torus $\mathbb{G}_m^2$ whose volume forms has poles precisely along $B$.
\end{lemma} 

\begin{proof}
Let $S_0\rightarrow S$ be a surface obtained by succesively blowing-up nodes of $B$ contained in $C$ and its strict transform. Each blow-up decreases $C^2$ by precisely one. Thus, after finitely many blow-ups, we may assume that the strict transform of $C$ in $S_0$ has self-intersection zero. 
Let $(S_0, B_0)$ be the log pull-back of $(S,B)$ to $S_0$. Let $C_0$ be the strict transform of $C$ in $S_0$. Let $E_0$ be the strict transform of $E$ to $S_0$. Since $S_0\rightarrow S$ is an isomorphism near $E$, we know that $E_0$ is disjoint from $B_0$.
Since $C_0^2=0$ and $S_0$ is a rational surface, we have that there is an induced fibration $\pi_0\colon S_0\rightarrow \pp^1$ for which one of the reduced fibers is $C_0$. By construction, the divisor $B_0$ has two components which are sections over $\pp^1$. 
Furthermore, there is a node of $B_0$ which does not lie in $C_0$. Let $S_1\rightarrow S_0$ be the blow-up of such node. Let $(S_1,B_1)\rightarrow (S_0,B_0)$ be the log pull-back. Let $E_1$ be the strict transform of $E_0$ in $S_1$. By construction, the pair 
$(S_1,B_1)$ is of cluster type over $\pp^1$ (see, e.g.,~\cite[Theorem 3.4]{AdSFM24}).
Note that $E_1$ is disjoint from $B_1$. 
Thus, we can contract all the curves of $E_1$, relatively over $\pp^1$, to obtain a new model
$(S_2,B_2)$ over $\pp^1$.
From the proof of~\cite[Theorem 3.4]{AdSFM24}, we can conclude again that $(S_2,B_2)$ is of cluster type over $\pp^1$ and in particular it is cluster type.
Thus, there exists an algebraic torus $\mathbb{G}_m^2\hookrightarrow S_2\setminus B_2$ whose volume form has poles along $B_2$. 
Note that the centers of $E_1$ on $S_2$ are contained in $B_2$. Therefore, we get an induced embedding
$\mathbb{G}_m^2\hookrightarrow S\setminus (B\cup E)$ whose volume form has poles along $B$.
\end{proof} 

\begin{theorem}\label{thm:topo-char-cluster-type-surf}
Let $X$ be a projective klt surface and $B$ be a boundary divisor on $X$. Let $p_1,\dots,p_k\in X$ be the singular points of $X$ which do not lie in $B$. 
Then, the pair $(X,B)$ is of cluster type if and only if the following four conditions hold:
\begin{enumerate}
\item[{\rm (i)}] we have $K_X+B\sim 0$; 
\item[{\rm (ii)}] the curve $B$ is singular and nodal; 
\item[{\rm (iii)}] each $(X;p_i)$ is an $A_n$ singularity; and 
\item[{\rm (iv)}] we have $H_1(X\setminus \{p_1,\dots,p_k\},\zz)=\{0\}$.
\end{enumerate} 
\end{theorem}

\begin{proof}
First, we argue that the four conditions are implied if the pair $(X,B)$ is of cluster type. By~\cite[Definition 5.7]{Mor26} we know that $(X,B)$ is crepant birational equivalent to $(\pp^2,H_0+H_1+H_2)$ and so by~\cite[Corollary 3.3]{FMM22} we deduce that $K_X+B\sim 0$. The coregularity of a log Calabi--Yau pair is invariant under crepant birational modifications~\cite[Proposition 5.4]{Mor26}. Therefore, we conclude that ${\rm coreg}(X,B)=0$ and so $(X,B)$ has a zero-dimensional log canonical center. Since $(X,B)$ is slc, we conclude that $B$ is an slc curve and so it is nodal. On the other hand, since $(X,B)$ has coregularity zero, we conclude that $B$ must be singular. 
By~\cite[Proposition 5.1]{EFM24}, we know that $X\setminus B$ has only toric singularities singularities. Since $K_X$ is Gorenstein in the complement of $B$, we conclude that $X\setminus B$ has only $A_n$ singularities. Finally, we argue that $H^1(X\setminus \{p_1,\dots,p_k\},\zz)=\{0\}$ provided that the pair $(X,B)$ is of cluster type. 
Indeed, consider a torus embedding $\mathbb{G}_m^2 \hookrightarrow X\setminus \{p_1,\dots,p_k\}\cup B$. 
This implies that $\pi_1(X\setminus B\cup \{p_1,\dots,p_k\})$ is an abelian group of rank at most two, generated by the images of the loops in each copy $\mathbb{G}_m$ of $\mathbb{G}_m^2$. 
Let $p_0\in X$ be a node of $B$.
Then, the pair $(X,B;p_0)$ is toric (see, e.g.~\cite[Theorem 2]{MS21}).
In particular, we have that the homomorphism  
\[
\pi_1(X,B;p_0)\rightarrow \pi_1(X\setminus \{B\} \cup \{p_1,\dots,p_k\}) 
\]
is surjective. Indeed, the group $\pi_1(X,B;p_0)$ is generated by the two loops in each copy of $\mathbb{D}^*$ in the product $(\mathbb{D}^*)^2$.
We conclude that the homomorphism 
\[
\pi_1(\mathbb{D}_{p_0,\epsilon};p_0) \rightarrow 
\pi_1(X\setminus \{p_1,\dots,p_k\})
\]
is surjective as well. Here, $\mathbb{D}_{p_0,\epsilon}$ denotes a small ball of radius $\epsilon>0$ centered at $p_0$. 
Since its fundamental group is trivial, we conclude that the fundamental group of $X\setminus \{p_1,\dots,p_k\}$ and its abelianization are trivial. This proves (iv).

Now, we turn to prove the opposite direction.
We may proceed by induction on the Picard rank.
We assume that (i)-(iv) hold and we argue that the pair $(X,B)$ is of cluster type. 
Let $\phi\colon (Y,B_Y)\rightarrow (X,B)$ be a dlt modification.
By assumptions (i) and (ii), we conclude that $(Y,B_Y)$ is smooth along $B_Y$.
Let $Z\rightarrow Y$ be a minimal resolution.
Let $E_1,\dots,E_k$ be the exceptional curves of $Z\rightarrow Y$. 
Let $R\subset {\rm Pic}(Y)$ be the lattice generated by the classes $[E_i]$ of the curves $E_i$.

We argue that condition (iv) implies that $R$ is a primitive lattice in ${\rm Pic}(Y)\simeq H_2(Y,\zz)$. 
We consider the homology sequence for the pair $(Y,Y\setminus E)$ which gives 
\[
H_2(Y\setminus E,\zz) \rightarrow 
H_2(Y,\zz) \rightarrow 
H_2(Y,Y\setminus E) \rightarrow 
H_1(Y\setminus E,\zz) \rightarrow 0. 
\]  
Duality with supports identify 
$H_2(Y,Y\setminus E)$ with $H^2(E,\zz)$ and the second map with the intersection with components of $E$.
Since $H_2(Y,\zz)$ is unimodular, we can identify it with ${\rm Hom}(H_2(Y,\zz),\zz)$. Under this identification, the previous sequence becomes 
\[
{\rm Hom}(H_2(Y,\zz),\zz) \rightarrow 
{\rm Hom}(R,\zz) \rightarrow H_1(X\setminus \{p_1,\dots,p_k\},\zz) \rightarrow 0.
\]
Here, the first homomorphism is restriction. 
We conclude that $R$ is primitive if and only if 
\[
H_1(X,\setminus \{p_1,\dots,p_k\},\zz)=0.
\]

Now, we turn to run a $K_Y$-MMP. 
First, we will analyze how the surface log pair $(Y,B_Y)$ changes under this MMP.
Let $Y\rightarrow Y_1$ be a step of this MMP.
Let $B_{Y_1}$ be the push-forward of $B_Y$ on $Y_1$.
Let $C$ be the curve contracted.
The strict transform $C_Z$ of $C$ in $Z$ must be a $(-1)$-curve. We analyze how $C_Z$ intersects the exceptional divisors $E_1,\dots,E_k$. 
Let $-M_i$ be the intersection matrix of the curves over a point $p_i \in X$. 
Consider the matrix $M={\rm diag}(M_1,\dots,M_k)$. 
The matrix $M$ is negative-definite. 
Let $v$ be the vector of intersections of $C_Z$ with the curves $E_1,\dots,E_k$.
Consider the symmetric matrix 
\[
M^+ = \begin{bmatrix}
-1 & v^t \\
v & - M \\
\end{bmatrix} 
\]
The Schur complement of $-M$ in $M^+$ is 
$-1+v^t M^{-1}v$. We conclude that 
$v^tM^{-1}v<1$. Each entry of $M^{-1}$ is positive and the diagonal entries are at least $1/2$.
Diagonal entries of $M^{-1}$ which do not correspond to end-points of chains of $(-2)$-curves are at least $1$.
This implies that $v$ is either $(0,\dots,0)$
or $v$ has at most a single one which corresponds to an end-point of one of the chains of $(-2)$-curves. 
Thus, we conclude that there are two cases:
\begin{itemize}
\item the curve $C_Y$ intersects $B_Y$ transversally at a single point and is disjoint from the $A_n$ singularities in $Y\setminus B_Y$; or 
\item the curve $C_Y$ intersects $B_Y$ transversally at a single point and goes through a single $A_n$ singularity in $Y\setminus B_Y$.
\end{itemize} 
If the pair $(Y_1,B_{Y_1})$ is of cluster type, then
$(Y,B_Y)$ is of cluster type by~\cite[Lemma 2.7]{AdSFMY26}.
On the other hand, assume that $(Y,B_{Y})$ is of cluster type. 
Therefore, the four conditions (i)-(iv) are satisfied for $(Y_1,B_{Y_1})$. The first three conditions are trivial while the last follows from~\cite[Lemma 7.2]{GLM23}. Therefore, the pair $(Y_1,B_{Y_1})$ is of cluster type by induction on the Picard rank. 
We conclude that $(Y,B_Y)$ is of cluster type if and only if the pair $(Y_1,B_{Y_1})$ is of cluster type.
By~\cite[Lemma 2.8]{AdSFMY26}, we know that $(Y,B_Y)$ is of cluster type if and only if $(X,B)$ is of cluster type. Thus, it suffices to prove the theorem for $(Y,B_Y)$ assuming that $Y$ is the outcome of a surface $K_Y$-MMP. In particular, we may assume that $(Y,B_Y)$ is dlt as the $K_Y$-MMP preserves the dlt property in this setting (see, e.g.,~\cite[Lemma 7.2]{GLM23}). 

Now, we assume that we have a Mori fiber space 
$\pi\colon Y \rightarrow \pp^1$. 
If $B_Y$ has two sections over $\pp^1$, then the pair $(Y,B_Y)$ is of cluster type and we are done.
Thus, we may assume that $B_Y$ only contains a bisection over $\pp^1$. Let $Z\rightarrow Y$ be the minimal resolution and $(Z,B_Z)$ be the log pull-back of $(Y,B_Y)$ to $Z$. Consider the induced fibration $\pi_Z\colon Z \rightarrow \pp^1$. 
Let $p\in \pp^1$ be a closed point over which $Y$ has a singularity, i.e., one of the $A_n$ singularities contained in $Y\setminus B_Y$.
The fiber of $\pi_Z$ over $p$ can be written as $mF+W$ where $W$ is exceptional over $Y$ and $F$ is the strict transform in $Z$ of the reduced fiber of $\pi$ over $p$. 
Let $M_p$ be the intersection matrix of the curves in $Z$ which are exceptional over $Y$ and map to $p$ via $\pi_Z$. 
Let $v$ be the vector of intersections of $L$ with these exceptional curves. 
The equalities $(mF+W)\cdot E_i=(mF+W)\cdot L=0$ imply that $v^t M_p^{-1} v =1$. We conclude that there are precisely two options:
\begin{itemize}
\item the curve $L$ intersects two $(-2)$-curves which are the exceptional divisors of two $A_1$-singularities;  or 
\item the curve $L$ intersects the middle $(-2)$-curve of the minimal resolution of an $A_3$-singularity.
\end{itemize}
This corresponds to the cases in which a fiber of $\pi$ passes through two $A_1$ singularities and in which a fiber of $\pi$ passes through a single $A_3$ singularity.
In both cases, the fiber intersects a ramification point for the unique horizontal component of $B_Y$.
The canonical bundle formula implies that $Y\rightarrow \pp^1$ has at most two fibers with $A_n$ singularities. 
If there are two fibers with $A_n$ singularities, then one can compute $\pi_1(Y^{\rm sm})\neq \{1\}$, and so the pair cannot be of cluster type. 
Thus, we may assume that only one fiber contains $A_n$ singularities. 
In this case, we have $K_Y^2=8-r$ (see equality~\eqref{eq:Noether-eq}). Here, $r=2$ if the fiber contains two $A_1$ points and $r=3$ if the fiber contains an $A_3$ point. In particular, we have $K_Y^2\geq 5$.
If the bisection equals the whole boundary $B_Y$, then $B_Y^2\geq 5$. By blowing-up the node and contracting the introduced $(-1)$-curve, we obtain a model which is cluster type by Lemma~\ref{lem:torus-avoiding-curves}.
If $B_Y=C_Y+F_Y$ where $F_Y$ is a fiber, then 
$C_Y^2\geq 1$. Thus, we may apply Lemma~\ref{lem:torus-avoiding-curves} to conclude that $(Y,B_Y)$ is of cluster type again.

Now, assume that $\rho(Y)=1$.
If $B_Y$ is reducible, then we can apply Lemma~\ref{lem:torus-avoiding-curves}. 
Thus, from now on, we assume that $B_Y$ is irreducible. 
Let $q_1,\dots,q_k$ be the singular points of $Y$ outside $B_Y$. Let $n_1,\dots,n_k$ be the positive integers for which $(Y;q_i)$ is an $A_{n_i}$ singularity.
As usual, we let $Z$ be the minimal resolution of $Y$ and $(Z,B_Z)$ be the log pull-back of $(Y,B_Y)$ to $Z$. 
Note that $\rho(Z)=1+\sum_{i=1}^k n_i$
and $\rho(Z)=10-K_Z^2$ as $Z$ is a smooth rational surface (see equality~\eqref{eq:Noether-eq}). 
As above, let $R$ be the lattice generated by the $(-2)$-curves.
Since $R\subset K_Z^{\perp}$ has full rank and $R$ is primitive, we conclude that $R=K_Z^{\perp}$. 
Assume that $K_Z^2\leq 4$. In this case, we have that $\rho(Z)\geq 3$ and so $Z$ is non-minimal.
The existence of a $(-1)$-curve in $Z$ implies that pairing with $K_Z$ gives a surjective homomorphism from ${\rm Pic}(Z)$ to $\zz$. We conclude that $|{\rm det}(K_Z^{\perp})|=|{\rm det}(R)|=K_Z^2$.
Hence, we have 
\[
|{\rm det}(R)| = \prod_{i=1}^k (n_i+1) \geq 
1 + \sum_{i=1}^k n_i = 10 - K_Z^2 \geq K_Z^2.
\]
This leads to a contradiction. Henceforth, we conclude that $R$ is not primitive whenever $K_Z^2\leq 4$.
Thus, we must have $K_Z^2 \geq 5$. 
Blowing up the node of $B_Z$ and applying Lemma~\ref{lem:torus-avoiding-curves}, we conclude that $(Y,B_Y)$ is of cluster type whenever $K_Z^2\geq 5$. This finishes the proof.
\end{proof} 

Note that in the proof of Theorem~\ref{thm:topo-char-cluster-type-surf}, we also showed that the cluster type property implies 
\[
\pi_1(X\setminus \{p_1,\dots,p_k\})=\{1\}.
\]
Thus, the previous argument also provides a proof for Theorem~\ref{thm:topological-characterization}. We conclude this section by providing examples in which the cluster type property is not safisfied if we 
drop any of the conditions in Theorem~\ref{thm:topological-characterization}. 

\begin{example}\label{ex:condition-1}
Consider the pair $(\pp^2,H_0+H_1+H_2+H_3)$ where each $H_i$ is a general line. Then, we have ${\rm coreg}(\pp^2,H_0+H_1+H_2+H_3)=0$, $\pp^2$ is smooth, and 
$\pi_1(\pp^2)=\{1\}$. However, the pair is clearly not of cluster type and any cluster type must be log Calabi--Yau. This shows that Theorem~\ref{thm:topological-characterization}.(i) is a necessary condition.
\end{example}

\begin{example}\label{ex:condition-2}
Consider the pair $(\pp^2,E)$ where $E$ is a smooth elliptic curve. Then, we have that $K_{\pp^2}+E\sim 0$, $\pp^2$ is smooth, and $\pi_1(\pp^2)=\{1\}$. Then, this pair satisfies all the conditions from Theorem~\ref{thm:topological-characterization} except for (3). 
A cluster type pair must have coregularity zero. 
Therefore, we conclude that $(\pp^2,E)$ is not of cluster type. Thus, Theorem~\ref{thm:topological-characterization}.(ii) is a necessary condition. 
\end{example}

\begin{example}\label{ex:condition-3}
Let $X$ be a Gorenstein del Pezzo of Picard rank one with a single $D_5$ singularity. 
This surface exists due to~\cite[Lemma 3]{MZ88}.
By~\cite[Lemma 3.7]{EFM24}, there exists $B\in |-K_X|$ such that $(X,B)$ is log canonical of coregularity zero. 
Furthermore, by~\cite[Table 1, Page 77]{MZ88}, we know that $\pi_1(X^{\rm sm})=\{1\}$. Thus, conditions 
(i), (ii), and (iv) of Theorem~\ref{thm:topological-characterization} are satisfied for the pair $(X,B)$. 
However, by~\cite[Propositioin 5.4]{EFM24}, the pair $(X,B)$ is not of cluster type. We conclude that condition (iii) of Theorem~\ref{thm:topological-characterization} is indeed necessary.
\end{example} 

\begin{example}\label{ex:condition-4}
We consider the pair $(\pp^1\times\pp^1,F+S)$ where $F$ is a fiber of the first projection and $S$ is a divisor of bi-degree $(2,1)$. Consider the $2$-to-$1$ finite map $S\rightarrow \pp^1$ induced by the projection to the first coordinate. 
Let $p$ and $q$ be the points over which $S\rightarrow \pp^1$ ramifies. 
Let $X\rightarrow \pp^1\times \pp^1$ be the blow-up of $p$ and $q$ followed by blowing-up the nodes of the reducible fibers after this first blow-up. 
Let $(X,B)$ be the log pull-back of $(\pp^1\times\pp^1,F+S)$ to $X$.
The surface $X$ has four disjoint $(-2)$-curves which are vertical over $\pp^1$.
Let $X\rightarrow Y$ be the blow-down of these $(-2)$-curves. Let $B_Y$ be the push-forward of $B$ to $Y$.
The pair $(Y,B_Y)$ is log Calabi--Yau of coregularity zero. By construction, we know that $X\setminus B$ has only $A_n$ singularities. However, by considering the short exact sequences of fundamental groups for the fibration $Y^{\rm sm}\rightarrow \pp^1$, we conclude that $\pi_1(Y^{\rm sm})\simeq \zz/2\zz$ (see~\cite[Lemma 1.5.(C)]{Nor83}).  
Thus, the pair $(Y,B_Y)$ is not of cluster type.
We conclude that condition (iv) of Theorem~\ref{thm:topological-characterization} is indeed necessary.
\end{example} 

\subsection{Finite covers and the cluster type property}\label{subsec:finite-cover}

In this subsection, we study log Calabi--Yau surface pairs of index one and coregularity zero with only $A_n$ singularities outside the boundary. First, we prove that such surface pairs are finite quotients of cluster type pairs. Then, we provide a recongition lemma for cluster type pairs in terms of quasi-\'etale finite covers. 

\begin{theorem}\label{thm:finite-cover-ct}
Let $X$ be a projective klt surface and let $B$ be a boundary divisor on $X$. Assume that $(X,B)$ is log Calabi--Yau of index one and coregularity zero. Assume that $X\setminus B$ has only $A_n$ singularities. Then, there exists a finite quasi-\'etale cover $f\colon Y\rightarrow X$ such that if we write $f^*(K_X+B)=K_Y+B_Y$, then $(Y,B_Y)$ is of cluster type.
Moreover, $f$ can be chosen to be a cyclic morphism of degree at most $6$.
\end{theorem} 

\begin{proof}
Let $p_1,\dots,p_k\in X\setminus B$ be the singular points of $X$ outside $B$. Set $U:=X\setminus \{p_1,\dots,p_k\}$.  
By~\cite[Theorem 2]{BF26}, we know that $\pi_1(X^{\rm sm})$ is finite.  Therefore, we conclude that $\pi_1(U)$ is finite. Let $V\rightarrow U$ be its universal cover. 
Let $Y$ be the normalization of $X$ in the function field of $V$. Therefore, we get a finite morphism 
$Y\rightarrow X$ possibly branching at the points $p_1,\dots,p_k$. 
Any quasi-\'etale cover of an $A_n$ singularity is an $A_m$ singularity with $m\mid n$. 
Therefore, we conclude that $V$ has $A_n$ singularities as well. 
Write $f^*(K_X+B)=K_Y+B_Y$. 
By~\cite[Proposition 3.12]{FMM22}, we know that $(Y,B_Y)$ is a log Calabi--Yau pair of index one and coregularity zero. Furthermore, we have $Y\setminus B_Y \subset V$. Hence, any singularity in $Y\setminus B_Y$ is an $A_n$ singularity. On the other hand, if $q_1,\dots,q_{\ell}$ are the $A_n$ singularities in $Y\setminus B_Y$, we have 
$V \subset Y\setminus \{q_1,\dots,q_\ell\}$. Therefore, we conclude that $\pi_1(Y\setminus \{q_1,\dots,q_\ell\})=\{1\}$. Thus, we may apply Theorem~\ref{thm:topological-characterization} to conclude that the pair $(Y,B_Y)$ is of cluster type.
Set $G:=\pi_1(U)$. 
Therefore, $G$ acts on the pair $(Y,B_Y)$. 
Since $Y\rightarrow X$ is \'etale near $B_Y$, we conclude that $G$ acts freely on the dual complex of $(Y,B_Y)$. Hence, $G$ acts freely on a circle. 
This implies that $G$ is cyclic. From~\cite[Lemma 4.1 and Lemma 4.2]{Wan25} it the follows that $G$ embeds into the dihedral group $D_6$. Thus, the group $G$ is cyclic of order at most $6$.
\end{proof} 

Now, we turn to give an example that shows that the inequality ${\rm deg}(f)\leq 6$ is sharp in the previous statement.

\begin{example}
Consider a toric surface pair $(S,B_S)$ where the polytope associated to $S$ is a regular hexagon. 
Let $\mu_6$ be the action induced by rotation. 
Then, the pair $(X,B):=(S,B_S)/\mu_6$ is log Calabi--Yau of index one and coregularity zero.
The singularities in $X\setminus B$ are precisely $A_1$, $A_2$, and $A_5$. Let's call these singular points $p_1,p_2$, and $p_3$. 
We argue that $S\rightarrow X$ restricts to the universal cover of $X^{\rm sm}$.
The quotient $S/\mu_6^3$ is the Cayley cubic, whose smooth locus has non-trivial fundamental group.
On the other hand, the quotient $S/\mu_6^2$ is the blow-up of the toric cubic $T:=\{xyz=w^3\}\subset \pp^3$ at a single smooth point. We have $\pi_1(T^{\rm sm})=\zz/3\zz$. Therefore, both quotients 
$S/\mu_6^3$ and $S/\mu_6^2$ have non-trivial fundamental group of their smooth loci. 
We conclude that $S\rightarrow X$ restricts to the universal cover of $X^{\rm sm}$. This shows that ${\rm deg}(f)\leq 6$ cannot be improved in Theorem~\ref{thm:finite-cover-ct}. 
\end{example} 

To conclude this subsection, we prove a lemma that allow us to identify cluster type surfaces by characterizing their quasi-étale coverings.

\begin{lemma}\label{lem:gorenstein-covering}
Let $X$ be a klt projective surface such that $-K_X$ is big and nef. Assume it admits a 1-complement $B\in |-K_X|$ such that $X\setminus B$ has at most $A_n$ singularities. Write $A_{n_p}$ for the singularity at $p\in X\setminus B$. Then
every Galois quasi-étale cover $f\colon Z\to X$ of degree $N\geq2$, étale over $B\cap  X^{\rm sing}$ with local degree $e_p$ over $p$, satisfies
\begin{equation}\label{eq:gorenstein-covering}
\sum_{p\in X^{\rm sing}\setminus B}
(n_p+1)\left(1-\frac{1}{e_p^2}\right)
= 12\left(1-\frac{1}{N}\right).
\end{equation}
Furthermore, assume that $\operatorname{coreg}(X,B)=0$. If every Galois quasi-étale cover $f\colon Z\to X$ of degree $N\geq2$, étale over $B\cap  X^{\rm sing}$, satisfies
\begin{equation}\label{eq:gorenstein-covering-bound}
\sum_{p\in X^{\rm sing}\setminus B}(n_p+1)
<
\frac{12N}{N+1}
\end{equation}
then the pair $(X,B)$ is cluster type.
\end{lemma}
\begin{proof}
For the first equation, we compare both Noether formulas for $X$ and $Z$. For $p\in  X^{\rm sing}\setminus B$, we assume that $p$ has the singularity type $A_{n_p}$ and we also assume that $e_p$ is the local degree of $f$ near $p$. First, we compare the topological Euler characteristics of $X$ and $Z$. Indeed,
\[
\chi_{\operatorname{top}}(Z)=N\chi_{\operatorname{top}}(X)-\sum_{p\in X^{\rm sing}\cap(X\setminus B)}N\Big(1-\frac{1}{e_p}\Big).
\]
Since the singularities over $p$ have the singularity type $A_{k_p}$ with $k_p=\frac{n_p+1}{e_p}-1$, we observe that the Noether formula as in \cite[proof of Proposition~2.6]{HP10} gives 
\[
12=NK_X^2+\chi_{\operatorname{top}}(Z)+\sum_{p\in X^{\rm sing}\cap B}Nc_p+\sum_{p\in X^{\rm sing}\cap(X\setminus B)}\frac{N}{e_p}\Big(\frac{n_p+1}{e_p}-1\Big).
\]
Dividing by $N$ and comparing to the Noether formula on $X$, we deduce the equation \eqref{eq:gorenstein-covering}. 

Now, we assume that $B$ is a 1-complement of coregularity $0$. Furthermore, we assume that $(X,B)$ is not a cluster type pair and $U=X^{\rm sm}\cup B$. By Theorem \ref{thm:topological-characterization} it follows that $\pi_1(U)\neq \{1\}$. 
Furthermore, by \cite[Theorem 2]{Bra20} it follows that $\pi_1(X^{{\rm sm}})$ is finite. Thus, since $\pi_1(X^{\rm sm})$ surjects onto $\pi_1(U)$, then $\pi_1(U)$ is finite. This implies that the universal covering of $U$ given as $g\colon V\to U$ is a finite morphism of degree $N=|\pi_1(U)|$.
Let $Z$ be the normalization of $X$ in $\cc(V)$. The morphism $f\colon Z\to X$ is finite of degree $N$ and its restriction over $f^{-1}(U)$ is the étale cover $V\to U$. Since $X\setminus U$ is a finite set of points, $f$ is quasi-étale of degree $N\geq 2$.

Since the local degrees satisfy $e_p\leq N$. Then by \eqref{eq:gorenstein-covering}, it follows that 
\[
12\left(1-\frac{1}{N}\right) \leq \left(1-\frac{1}{N^2}\right)\sum_{p\in X^{\rm sing}\setminus B}(n_p+1).
\]
This yields the inequality $\frac{12N}{N+1}\leq \sum_{p\in X^{\rm sing}\setminus B}(n_p+1)$.
\end{proof}

\subsection{The cluster type property at large volumes} \label{subsec:large-vol}

For smooth projective surfaces, being of cluster type is equivalent to admitting an anti-canonical singular nodal curve. In Theorem~\ref{thm:topo-char-cluster-type-surf}, we prove that the existence of such curve is only sufficient subject to further topological conditions. Now, we turn to prove that the topological conditions are unnecessary whenever the anti-canonical volume of the surface is large enough.

The following proposition is similar to Lemma~\ref{lem:torus-avoiding-curves}. Again, we use some positive component of the boundary to produce a fibration that allows us to prove the cluster type property.
Note that in the next proposition the surface is not smooth and taking a minimal resolution may undo the bigness condition.

\begin{proposition}\label{prop:cluster-criterion}
Let $S$ be a normal projective klt surface, $E$ a prime divisor and $C$ a reduced divisor with $E\not\subset\operatorname{Supp}C$. Let $B=E+C$, if $(S,B)$ is a 1-complement such that $\operatorname{coreg}(S,B)=0$ and that $C$ is a big divisor, then $(S,E+C)$ is a cluster type pair.
\end{proposition}

\begin{proof}
As a first step, we reduce the cluster type criterion of $(S,E+C)$ to a pair $(Z,E_Z+C_Z)$ where $Z$ is a MFS. Since $K_S+C\sim-E$ is not pseudo-effective, a $(K_S+C)$-MMP ends with a MFS $f\colon Z\to T$.
Let $\phi\colon S\to Z$ be the composition of the steps of the MMP and $E_Z,C_Z$ the pushforwards of $E$ and $C$ under $\phi$ respectively. A curve $R$ contracted at some step satisfies $E\cdot R>0$ and $R^2<0$, so $E$ is never
contracted, thus $E_Z$ is prime and $E_Z\not\subset\operatorname{Supp}C_Z$. As $K_S+E+C\sim 0$, the morphism $\phi$ is crepant. Consequently, $(Z,E_Z+C_Z)$ is lc, $K_Z+E_Z+C_Z\sim 0$, and $C_Z$ is big. Furthermore, since $K_S+E+C=\phi^*(K_Z+E_Z+C_Z)$, then it suffices to prove that $(Z,E_Z+C_Z)$ is a cluster type pair.

Let us assume that $\dim T=0$. Then $\rho(Z)=1$, and $E_Z+C_Z$ has at least two components because $C_Z\neq0$. Hence $c(Z,E_Z+C_Z)\leq 1$, and $(Z,E_Z+C_Z)$ is a cluster type pair by \cite[Theorem~6]{ELY25}.

Let us assume that $\dim T=1$. The argument is similar to such of~\cite[Theorem 1.5]{MY24}. Since $\rho(Z/T)=1$, all fibers of $Z\to T$ are irreducible. For a general fiber $F\cong \mathbb{P}^1$ we have $E_Z\cdot F>0$, as $E_Z\sim -(K_Z+C_Z)$ is $f$-ample, and $C_Z\cdot F>0$, as $C_Z$ is big. 
Since $E_Z\cdot F+C_Z\cdot F=-K_Z\cdot F=2$, it follows that $E_Z\cdot F=C_Z\cdot F=1$. Thus $E_Z$ is a section of $Z\to T$, and $C_Z=H+V$ with $H$ a section and $V$ an effective vertical divisor. Therefore $E_Z\cong T$ and by adjunction it follows that $$2g(E_Z)-2+\deg\operatorname{Diff}_{E_Z}(C_z)=0.$$
If $g(E_Z)=1$, the different vanishes and consequently $E_Z\cap C_Z=\emptyset$. Since every vertical component meets $E_Z$ we obtain that $V=0$. Thus both $E_Z$ and $C_Z$ are elliptic sections, implying that $\operatorname{coreg}(Z,E_Z+C_Z)=1$, a contradiction. Thus, we conclude that $T\cong \pp^1$. 

We construct the torus embedding explicitly. Fix a rational $2$-form $\omega$ with $\operatorname{div}_Z\omega=-(E_Z+C_Z)$. As a second step, we construct an open torus in $Z\setminus(E_Z\cup C_Z)$ on which $\omega$ is the standard volume form. 
By \cite[Theorem~4.15]{KM98}, then $Z$ is smooth at every point where $E_Z+C_Z$ has a single branch, and $(Z,E_Z+C_Z)\cong(\mathbb{C}^2,\{xy=0\})/\mu_m$ near points of $E_Z\cap C_Z$. Consequently, the residue $\operatorname{Res}_{E_Z}\omega$ has no zeroes and has simple poles exactly at the points of $E_Z\cap C_Z$. As $E_Z\simeq\mathbb{P}^1$, there are exactly two such points $p$ and $q$.

Set $T^\circ=T\setminus\{f(p),f(q)\}$ and $Z^\circ=f^{-1}(T^\circ)$. For $t\in T^\circ$, the section $E_Z$ meets $f^{-1}(t)$ transversally at a smooth point of $Z$ not on $C_Z$. Hence $f^{-1}(t)$ is reduced, thus a smooth rational curve contained in the smooth locus of $Z$, and it is not a component of $V$. 
Therefore $Z^\circ\to T^\circ$ is a $\mathbb{P}^1$-bundle on which $C_Z$ restricts to the section $H$, disjoint from $E_Z$. Since $T^\circ\simeq\Gm$, we may write $Z^\circ=T^\circ\times\mathbb{P}^1$ with fiber coordinate $z$, such that  $E_Z=\{z=0\}$ and
$H=\{z=\infty\}$. Consequently, we consider 
\[
U:=Z^\circ\setminus(E_Z\cup H)\simeq\operatorname{Spec}\mathbb{C}[t^{\pm1},z^{\pm1}].
\]
On $U$ we have $\omega=c\,t^az^b\,\frac{dt}{t}\wedge\frac{dz}{z}$ with
$c\in\mathbb{C}^*$. The simple pole along $E_Z$ gives $b=0$. Then
$\operatorname{Res}_{E_Z}\omega=\pm c\,t^a\frac{dt}{t}$ has divisor
$(a-1)p-(a+1)q$, which equals $-p-q$ only if $a=0$. This implies that $\omega|_U=c\,\frac{dt}{t}\wedge\frac{dz}{z}$. The inclusion
$\Gm^2\simeq U\subset Z$ realizes $(Z,E_Z+C_Z)$ as a cluster type pair.
\end{proof}

Now, we turn to prove the characterization of cluster type surfaces at large volumes for non-Gorenstein klt surfaces. This corresponds to Theorem~\ref{thm:large-volume-ct}.(ii).

\begin{theorem}\label{thm:nonGor-clustercrit}
Let $X$ be a klt non-Gorenstein normal projective surface. Assume that $$K_X^2>\frac{4}{3}.$$ Then, the surface $X$ is cluster type if and only if $X$ admits a 1-complement. Moreover, every 1-complement $B\in|-K_X|$ makes $(X,B)$ a cluster type pair.
\end{theorem}

\begin{proof}
A cluster type boundary $(X,B)$ makes $B\in|-K_X|$ a 1-complement. Conversely, we assume that $X$ admits a 1-complement and contains a non-Gorenstein point $p$. We first prove that under the condition $K_X^2>0$, this implies that $X$ is a rational surface and $B$ is connected. 
By the classification of 2-dimensional reduced log canonical pairs \cite[Theorem 4.15]{KM98}, we have that 
\[
(X,B;p)\cong \left(\frac{1}{r}(1,q),(xy=0);(0,0)\right)
\]
with $0<q<r$ and $\gcd(r,q)=1$.

Let $\mu\colon Y\to X$ be the extraction of the end curve $E$ of the minimal resolution of $p$ meeting the strict transform of the branch $(y=0)$ and let $C=\mu^{-1}_*B$. It follows that $(Y,E+C)$ is a log-canonical pair because it is crepant to $(X,B)$. Since $\mu$ extracts an lc place of $(X,B)$, we have $K_Y+E+C=\mu^*(K_X+B)\sim 0$.
As $E$ and $C$ meet transversally at a smooth point of $Y$, we have $\operatorname{coreg}(Y,E+C)=0$.

Using the volume hypothesis we proceed to prove that $C$ is big. Since $C$ is an effective divisor, this is equivalent to $C^2>0$ by the Zariski decomposition of $C$ (see~\cite[Corollary 7.5]{S84}). We see that $\mu^*B\sim C+aE$ where $a=\frac{q+1}{r}$. Hence, $C^2=K_X^2-\frac{(q+1)^2}{rq}$. Since $p$ is not Gorenstein, we observe that $r\geq q+2$ and consequently, 
\[
\frac{(q+1)^2}{rq}\leq 1+\frac{1}{q(q+2)}\leq \frac{4}{3}.
\]
The previous inequality gives $C^2\geq K^2_X-\frac{4}{3}>0$, which implies that $C$ is big. Therefore, by Proposition \ref{prop:cluster-criterion} we deduce that $(X,B)$ is a cluster type pair.
\end{proof}

Part (i) of Theorem~\ref{thm:large-volume-ct} continues on Subsection \ref{subsec:proof-MT2}. Indeed, we will need a characterization of cluster type Gorenstein del Pezzo surfaces that to continue with the proof of the first item of Theorem~\ref{thm:large-volume-ct}. We conclude this section providing an example that show that the constant $\frac{4}{3}$ in Theorem~\ref{thm:large-volume-ct} is indeed sharp.

\begin{example}\label{ex:vol-4-3}
This example shows that ${\rm vol}(X)=\frac{4}{3}$ is optimal in Theorem~\ref{thm:large-volume-ct} among non-Gorenstein klt surfaces.

Let $Y=\mathbb P^1\times\mathbb P^1$ with homogeneous coordinates $([x_0:x_1],[y_0:y_1])$. Let $G\cong\mathfrak{S}_3$ act on $Y$ via
\[
\begin{aligned}
r\cdot ([x_0:x_1],[y_0:y_1])&=([\zeta x_0:\zeta^{-1}x_1],[\zeta y_0:\zeta^{-1}y_1]),\\
s\cdot ([x_0:x_1],[y_0:y_1])&=([x_1:x_0],[y_1:y_0]),
\end{aligned}
\]
where $\zeta\in\mu_3(\cc)$ is a primitive cubic root of unity. We consider the quotient map $\pi\colon Y\to X=Y/G$. We observe that every nontrivial element of $G$ has only isolated fixed points, so $\pi$ is quasi-étale. Hence $X$ is a klt del Pezzo surface with degree $K_X^2=K_Y^2/6=4/3$.

The four fixed points of $r$ form two $G$-orbits, represented by $([1:0],[1:0])$ and $([1:0],[0:1])$. By \cite[Remark 3.5]{T18}, their images give a singular point $p$ of type $\frac{1}{3}(1,1)$ and another $q$ of type $A_2$, respectively. Moreover, for $k \in \{0,1,2\}$, the fixed locus of the involution $r^ks$ is given by the points satisfying $x_1^2=\zeta^k x_0^2$ and $y_1^2=\zeta^k y_0^2$.
Thus, we obtain twelve distinct points with stabilizer of order two. These form four orbits of size three. Moreover, they determine four $A_1$ singularities. Consequently, the surface $X$ is not Gorenstein and has singularity basket $R(X)=\frac{1}{3}(1,1)+A_2+4A_1$. 

Let $F_1=\{x_0=0\}$, $F_2=\{y_0=0\}$ and $B_i=\pi(F_i)$. Since $\pi^*B_i=F_i+s(F_i)\sim 2F_i$, the image of the injective map $\pi^*:N^1(X)_{\mathbb Q}\to N^1(Y)_{\mathbb Q}$ contains both ruling classes of $Y$. Therefore, it follows that $\rho(X)=2$.

Now, we construct a 1-complement for $X$. We consider the divisor $B=B_1+B_2$. Note that $\pi^*B=\{x_0x_1y_0y_1=0\}$ is a reduced simple normal crossings divisor in $|-K_Y|$ and
\[
\pi^*(K_X+B)=K_Y+\pi^*B\sim 0.
\]
Then, the pair $(X,B)$ is log Calabi--Yau. Note that $B$ contains precisely the singular points $p$ and $q$. By the classification of reduced two-dimensional log-canonical pairs, it follows that $K_X+B$ is Cartier. Consequently, rationality of $X$ implies that $K_X+B\sim 0$. By Lemma \ref{lem:singbound}, we observe that $X$ is not cluster type since $| X^{\rm sing}|>\rho(X)+2$.
\end{example}

\section{Smoothable del Pezzo surfaces and the cluster type property}\label{subsec:ct-criteria-smoothable}

In this section, we study the cluster type property for smoothable del Pezzo surfaces.
In Subsection~\ref{sec:smoothable-D-E}, we provide a classification of the smoothable del Pezzo surfaces with a $D$ or $E$ singular point. This extends the characterization obtained by Hacking-Prokohorov in \cite[Theorem~5.1]{HP10} for $\rho(X)=1$ to the situation of smoothable del Pezzo surfaces. In Subsection \ref{subsec:ct-dp}, we characterize the cluster type property for smoothable non-Gorenstein del Pezzo surfaces. Indeed, for such $X$ by Theorem~\ref{thm:nonGor-clustercrit} it follows that the only possible non-cluster type cases lie in anticanonical degree $K_X^2=1$. We rule all singularity baskets aside a single non-Gorenstein point of the form $\frac{1}{4}(1,1)$.
In Subsection~\ref{subsec:non-Gor-deg-1}, we classify the cluster type property for the limiting case described in the previous sentence.
In Subsection~\ref{subsec:ClusterGordelPezzo}, we fully classify the cluster type property for Gorenstein del Pezzo surfaces.

\subsection{Smoothable del Pezzo surfaces with a D or E singularity}
\label{sec:smoothable-D-E}
In this subsection, we study smoothable del Pezzo surfaces with $D$ or $E$ singularities.
For $\rho(X)=1$, the klt del Pezzo surfaces admitting a $D$ or $E$ singularity share the following property established in \cite[Theorem~5.1]{HP10},
\begin{theorem}\label{thm:HP-DE}
Let $X$ be a log del Pezzo surface with $\rho(X)=1$ and $\dim|-K_X|\geq 1$.
\begin{enumerate}
\item[{\rm (i)}] If $X$ has a Du Val singularity of type $E$, then $K_X$ is Cartier.
\item[{\rm (ii)}] If $X$ has a Du Val singularity of type $D$, then either $K_X$ is Cartier, or $X$ has a unique non Du Val singularity, of type $\frac{1}{m}(1,1)$ with $m\geq 3$.
\end{enumerate}
In both cases a general member of $|-K_X|$ is irreducible and does not pass through the Du Val singularities.
\end{theorem}

Assume now that $X$ has only T-singularities and $\rho(X)=1$. The hypothesis $\dim|-K_X|\geq 1$ is automatic since $\dim|-K_X|=K_X^2$. Among the singularities $\frac{1}{m}(1,1)$ with $m\geq 3$, only $\frac{1}{4}(1,1)$ is a T-singularity. Hence the divisor $2K_X$ is Cartier, so $X$ has index at most two and is one of the surfaces classified by Alexeev and Nikulin \cite[Theorem~4.2 and Theorem~4.3]{AN06}.
The resulting list is the following obtained in \cite[Example~8.3]{HP10}.

\begin{example}\label{ex:sporadic}
The log del Pezzo surfaces $X$ with only T-singularities and $\rho(X)=1$ which have a $D$ or an $E$ singularity, or at least four Du Val singularities, all have index at most two.
If $K_X$ is Cartier, then
\[
\begin{aligned}
R(X)\in\{&D_5,\ E_6,\ E_7,\ D_6+A_1,\ D_4+3A_1,\ E_8,\ D_8,\ E_7+A_1,\\
         &E_6+A_2,\ D_6+2A_1,\ D_5+A_3,\ 2D_4,\ 2A_3+2A_1,\ 4A_2\}.
\end{aligned}
\]
Moreover, $R(X)$ determines $X$ up to isomorphism with the following exceptions. If $R(X)\in\{E_8,E_7+A_1,E_6+A_2\}$, there are two surfaces for each basket. If $R(X)=2D_4$, the surfaces form a family parametrized by $\mathbb{A}^1$.
If $X$ has index two, then
\[
R(X)\in\bigl\{\tfrac14(1,1)+D_8,\ \tfrac14(1,1)+D_6+2A_1,\ \tfrac14(1,1)+D_5+A_3,\ \tfrac14(1,1)+2D_4\bigr\},
\]
and $R(X)$ determines $X$ uniquely.
In total one obtains $20$ isolated surfaces together with the one-dimensional family for $R(X)=2D_4$.
\end{example}

Each surface $X$ above has a $D$ or $E$ singularity unless $R(X)\in\{2A_3+2A_1,4A_2\}$. In this section, we prove that the analogous Theorem~\ref{thm:HP-DE} holds independently of the Picard rank for smoothable del Pezzo surfaces. Furthermore, as in the previous example, we provide a finite list of all possible singularity baskets of smoothable del Pezzo surfaces containing a $D$ or $E$ singularity.

\begin{lemma}\label{lem:rulingDE}
Let $X$ be a log del Pezzo surface with at most quotient singularities and $\pi\colon S\to X$ its minimal resolution. Let $|-K_S|= |M|+F$, with $F\neq 0$, where $F$ is the fixed divisor and $\dim|M|\geq 1$. Suppose that $X$ contains a $D$ or $E$ singularity. Then $|M|$ is base-point-free and
\[
M\sim kf, \qquad \mathcal{O}_S(M)\cong \psi^*\mathcal{O}_{\pp^1}(k)
\]
for some genus zero generic fibration $\psi\colon S\to\pp^1$ and an integer $k\geq 1$. In addition, every component of the dual graph of the $D/E$ point is vertical and $F\cdot f=2$.
\end{lemma}
\begin{proof}
Following the approach of \cite[Theorem 5.1]{HP10} we prove that such $M$ is base-point-free. First, we observe that every effective anticanonical divisor $D$ on $S$ is connected. Indeed, the short exact sequence 
\[
0\to \mathcal{O}_S(K_S)\to \mathcal{O}_S\to \mathcal{O}_D\to 0
\]
along with $h^1(S,K_S)=0$ give $h^0(D,\mathcal{O}_D)=1$. By Bertini and Stein factorization and using that $h^1(S,\mathcal{O}_S)=0$, a general member of $|M|$ has the form $M_0=C_1+\cdots+C_k$ where $C_i\sim C$ are irreducible and reduced curves, $C_i\neq C_j$ for $i\neq j$, and $|C|$ is movable. Set $G=F+C_2+\cdots+C_k$, since $C_1+G$ is connected and $G\neq 0$ by hypothesis, consequently $C_1\cdot G>0$. Adjunction formula then yields $2p_a(C_1)-2=(K_S+C_1)\cdot C_1=-G\cdot C_1<0$, implying that $C_1$ is a smooth rational curve and that $C_1\cdot G=2$. Since $C$ is movable it then follows that $C^2\geq 0$. By the restriction short exact sequence to $C$, it follows that $H^0(S,\mathcal{O}_S(C))$ surjects onto $H^0(C,\mathcal{O}_C(C))$. The sheaf $\mathcal{O}_C(C)\cong \oo_{\pp^1}(C^2)$ is globally generated, which combined with the previous sentence gives that $|C|$ is bpf. Furthemore, it follows that $h^0(S,C)=C^2+2$. Consequently, $|M|$ is bpf since $M\sim kC$.

If $C^2>0$, the associated morphism $\varphi\colon S\to \pp^{C^2+1}$ has a two-dimensional image $V$, and consequently $$C^2=\deg(\varphi)\deg(V)\geq \deg(\varphi)C^2\geq C^2.$$ Therefore, $\varphi$ is birational and $V$ has minimal degree. By \cite[Theorem 1]{EH87}, the surface $V$ must be smooth or a cone over a smooth rational curve. Let $R$ denote the dual configuration of the singular point $p\in X$ that is $D/E$. We note that $M\cdot R=0$. Indeed, by \cite[Proposition 3.1]{P15}, it follows that $p\notin \operatorname{Bs}|-K_X|$, consequently there exists an element $D\in|-K_X|$ whose lift $D_S=\pi^*(K_X+D)-K_S$ does not contain any curve of $R$. Hence writing $D_S=M_D+F$ gives $M\cdot R=M_D\cdot R=0$. Consequently, $\varphi$ contracts $R$. This leads to a contradiction because $V$ contains at most a singularity of the form $\frac{1}{n}(1,1)$ for some $n\geq 2$. Thus, $C^2=0$ and $\varphi$ is the desired generic $\pp^1$-fibration which gives $C\sim f$. Consequently, $M\sim kf$, $\mathcal{O}_S(M)\cong \psi^*\mathcal{O}_{\pp^1}(k)$ and $F\cdot f=(-K_S-M)\cdot f=2$. Since for every component $R_i$ of $R$ we have that $k(f\cdot R_i)=M\cdot R_i=0$, then every $R_i$ is vertical, which places all $R$ in a single fiber.
\end{proof}

\begin{theorem}\label{thm:D/Esing}
Let $X$ be a normal surface with only $T$-singularities and $-K_X$ ample. Suppose that $X$ has a Du Val singularity of type $D_n$ or $E_n$.
\begin{enumerate}
\item If $X$ has an $E$ point, then $K_X$ is Cartier. The possible values of $R(X)$ are listed in Table~\ref{tab:gorE}.
\item If $X$ contains a $D$ point, then either $K_X$ is Cartier, or $X$ has a unique non-Gorenstein point of the form $\frac{1}{4}(1,1)$. If $K_X$ is Cartier, Table~\ref{tab:gorD} lists the possible values of $R(X)$. Otherwise, Table~\ref{tab:nongorD} lists the Du Val part $R(X)-\tfrac14(1,1)$.
\end{enumerate}
\end{theorem}
\begin{proof}
We first address the case where $K_X$ is not a Cartier divisor. Let $\pi\colon S\to X$ its minimal resolution. By \cite[Lemma 3.1]{HP10}, it follows that $\dim |-K_X|=K_X^2$. Since $X$ has only rational singularities, it follows that $h^0(S,-K_S)=h^0(X,-K_X)$ and consequently that $\dim |-K_S|\geq 1$. Similarly, since we assume $X$ is not Gorenstein, then $\operatorname{Fix}|-K_S|\neq\emptyset$, for which Lemma \ref{lem:rulingDE} applies. By \cite[Corollary 3.2]{P15} a general element $A\in |-K_S|$ avoids the dual resolution of any $D_n/E_n$ singularity. By the arguments of Lemma \ref{lem:rulingDE}, we obtain a generic $\pp^1$-fibration $\psi\colon S\to\pp^1$ such that such that the dual graph of a $D$ or $E$ singularity is contained in a fiber of $\psi$. We call such configuration $R$. We contract $R$ with a birational morphism $S\to S_0$, thus $S_0$ is smooth away the $D$ or $E$ points. 

We run a $K_{S_0}$-MMP over $\pp^1$. In this situation every step of the MMP is contracting a $(-1)$ curve. Indeed, by \cite[Lemma 3.3]{KMCK99}, the induced contraction by a $K$-negative extremal curve is a weighted blow-up over a smooth point of weights $(1,n)$ for some $n\geq 1$, which for $n\geq 2$ gives a $A_{n-1}$ singularity. If $n\geq 2$, this contradicts that $S_0$ is smooth away the $D/E$ points. The $K_{S_0}$-MMP over $\pp^1$ ends in a MFS $\psi_Y\colon Y\to\pp^1$ where $\rho(Y/\pp^1)=1$. Following \cite[Lemma 11.5.12]{KMCK99}, we exclude the possibility of having a $E$ singularity contained in a fiber of a $\pp^1$-fibration.

Suppose now that $(X;p)$ is of type $D$. We proceed to show that $F$ has a horizontal component of degree $2$. As in Lemma \ref{lem:rulingDE}, we observe that $\operatorname{Supp}(F)$ always has a horizontal component $H$ of $F$ with respect the fibration $\psi\colon S\to\pp^1$. For contradiction, assume that $F$ contains a horizontal component such that $\deg(\psi|_H)=1$. The image $H_Y$ of $H$ induces a section of $\psi_Y\colon Y\to\pp^1$. We prove that the fibration $Y\to\pp^1$ has irreducible fibers. If $\psi_Y$ had a reducible fiber $\psi_Y^*(t)$ and an irreducible component $C$, it follows that 
\[
0=C\cdot \psi_Y^*(t)=m_1C^2+\sum_{j>1}m_jC\cdot C_j
\]
 implying that $C^2<0$. The condition $\rho(Y/\pp^1)=1$ gives the equality of classes $[C]=\lambda[f]$ which gives $C\cdot f\neq 0$, a contradiction, thus $\psi_Y^*(t)=mC$. By the existence of $H$, we have that $1=m(H\cdot C)$, implying that $m=C\cdot H=1$ since $H$ avoids the point $p$. By \cite[Lemma 11.5.2]{KMCK99}, integrality of fibers implies $Y$ is smooth, a contradiction.  Hence every horizontal component of $F$ has degree at least two.
As $F\cdot f=2$ in $S$ by Lemma \ref{lem:rulingDE}, its horizontal part $B$ is a single irreducible bisection with coefficient one. 

Following the approach of \cite[Theorem 5.1]{HP10} we show that $F$ is irreducible. Since $-(K_S+B)\cdot B=(M+F-B)\cdot B\geq M\cdot B\geq 2$., by adjunction formula, $B\cong\pp^1$, $M\cdot B=2$ and $(F-B)\cdot B=0$. In particular, this gives $M\sim f$. As $B$ is the only horizontal component of $F$, a general $M\in|f|$ is disjoint from $F-B$, and $(F-B)\cdot B=0$ with $B\not\subset\Supp(F-B)$ gives $B\cap\Supp(F-B)=\emptyset$. Hence $M+B$ and $F-B$ have disjoint supports, and since $M+F\in|-K_S|$ is connected, then $F=B$.
Since we assume that $X$ is non-Gorenstein, this forces that $B^2=-m<0$. Thus, the unique non Gorenstein point of $X$ is of the form $\frac{1}{m}(1,1)$, which for T-singularities forces $m=4$. The surface $X$ falls in the singularity basket classification of \cite[Section 4.2]{AN06}. For the Gorenstein case, again \cite[Section 4.2]{AN06} provides the possible values of $R(X)$.
\end{proof}

\begin{center}
\small
\renewcommand{\arraystretch}{1.5}
\setlength{\aboverulesep}{0pt}
\setlength{\belowrulesep}{0pt}
\setlength{\tabcolsep}{4pt}
\binoppenalty=10000 
\captionsetup{font=footnotesize,skip=6pt,hypcap=false}

\begin{minipage}{\linewidth}
\centering
\begin{tabular}{|c|l|}
\toprule
$\rho(X)$ & $R(X)$ \\
\midrule
$1$ & $E_6;\; E_7;\; E_8;\; E_7+A_1;\; E_6+A_2$ \\
\midrule[\cmidrulewidth]
$2$ & $E_7;\; E_6;\; E_6+A_1$ \\
\midrule[\cmidrulewidth]
$3$ & $E_6$ \\
\bottomrule
\end{tabular}
\captionof{table}{Baskets containing an $E$ point.}
\label{tab:gorE}
\end{minipage}

\par\bigskip

\begin{minipage}{\linewidth}
\centering
\begin{tabularx}{\linewidth}{|c|>{\raggedright\arraybackslash}X|
  p{\dimexpr0.04\linewidth-2\tabcolsep\relax}|c|>{\raggedright\arraybackslash}X|}
\cmidrule[\heavyrulewidth]{1-2}\cmidrule[\heavyrulewidth]{4-5}
$\rho(X)$ & $R(X)$ && $\rho(X)$ & $R(X)-\tfrac14(1,1)$ \\
\cmidrule[\lightrulewidth]{1-2}\cmidrule[\lightrulewidth]{4-5}
$1$ & $D_5$; $D_6+A_1$; $D_4+3A_1$; $D_8$;\newline
      $D_6+2A_1$; $D_5+A_3$; $2D_4$
    && $1$ & $D_8$; $D_6+2A_1$; $D_5+A_3$; $2D_4$ \\
\cmidrule{1-2}\cmidrule{4-5}
$2$ & $D_7$; $D_6$; $D_6+A_1$; $D_5$; $D_5+A_1$;
      $D_5+A_2$; $D_5+2A_1$; $D_4$; $D_4+2A_1$;
      $D_4+A_3$; $D_4+3A_1$
    && $2$ & $D_7$; $D_6+A_1$; $D_5+A_2$;\newline
      $D_5+2A_1$; $D_4+A_3$; $D_4+3A_1$ \\
\cmidrule{1-2}\cmidrule{4-5}
$3$ & $D_6$; $D_5$; $D_5+A_1$; $D_4$;\newline
      $D_4+A_1$; $D_4+A_2$; $D_4+2A_1$
    && $3$ & $D_6$; $D_5+A_1$; $D_4+A_2$; $D_4+2A_1$ \\
\cmidrule{1-2}\cmidrule{4-5}
$4$ & $D_5$; $D_4$; $D_4+A_1$
    && $4$ & $D_5$; $D_4+A_1$ \\
\cmidrule{1-2}\cmidrule{4-5}
$5$ & $D_4$
    && $5$ & $D_4$ \\
\cmidrule[\heavyrulewidth]{1-2}\cmidrule[\heavyrulewidth]{4-5}
\end{tabularx}
\par\nointerlineskip\vskip 0.65ex
\begin{minipage}[t]{0.48\linewidth}
\captionsetup{width=\linewidth}
\captionof{table}{Gorenstein containing a $D$ point.}
\label{tab:gorD}
\end{minipage}\hfill%
\begin{minipage}[t]{0.48\linewidth}
\captionsetup{width=\linewidth}
\captionof{table}{Du Val part of $R(X)$ for non-Gorenstein $X$
  with a $D$ point.}
\label{tab:nongorD}
\end{minipage}
\end{minipage}
\end{center}

\begin{remark}
In the non-Gorenstein case, the table classifies singularity baskets, not surfaces up to isomorphism. Unlike the Picard-rank-one case of \cite[Proposition 6.1]{HP10}, uniqueness need not hold when
$\rho(X)>1$. For example, the baskets
\[
R(X)=\tfrac14(1,1)+D_4+A_3
\qquad\text{and}\qquad
R(X)=\tfrac14(1,1)+D_4+2A_1,
\]
with Picard numbers $2$ and $3$, respectively, each admit
two distinct root invariants and hence at least two
nonisomorphic surfaces (see \cite[Section 8.2]{AN06}). Moreover, the second basket admits positive-dimensional
moduli even after fixing either root invariant.
Indeed, its main invariants are $(r,a,\delta)=(10,8,1)$
and its Du Val rank is $6$. Thus the dimension formula
in \cite[Section 8.4]{AN06} gives
\[
\begin{aligned}
\dim\mathcal M_{\mathfrak R}
&=\frac{10+3\cdot8}{2}-10-6
  +\dim\operatorname{Aut}(X_{\mathrm{gen}})\\
&=1+\dim\operatorname{Aut}(X_{\mathrm{gen}})\ge1,
\end{aligned}
\]
where $\mathcal M_{\mathfrak R}$ is the parameter space
of surfaces with the chosen root invariant and
$X_{\mathrm{gen}}$ is a generic member.
\end{remark}

\subsection{Non-Gorenstein del Pezzo surfaces}
\label{subsec:ct-dp}
In this subsection, we give cluster type criteia for smoothable non-Gorenstein del Pezzo surfaces.

For $X$ a non-Gorenstein del Pezzo surface with T-singularities, we denote $\ell=K_X^2$.
We know that $X$ admits a $1$-complement $B\in |-K_X|$ (see~\cite[Theorem 4.1]{P15}).
We write $p\in X$ for the non-Gorenstein point. By the classification of log-canonical pairs \cite[Theorem 4.15]{KM98}, it follows that $(X,B;p)\cong(\frac1m(1,q),(xy=0);(0,0))$ with $m=dn^2$ and $q=dna-1$. Exchanging the coordinates $x$ and $y$ replaces $a$ by $n-a$. Let $E_1$ be the end curve of the minimal resolution of $p$ meeting the strict transform of the curve $(y=0)$. Let $\mu\colon Y\to X$ be its end extraction and set
\[
E:=\mu^{-1}(p),
\qquad C:=\mu^{-1}_*B,
\quad \text{ and } \quad M:=-(K_Y+E).
\]
Let $p_0\in E$ (resp.\ $p_1\in E$) be the point where the strict transform $C_0$ (resp.\ $C_1$)
of the branch $(y=0)$ (resp.\ $(x=0)$) of $B$ at $p$ meets $E$. We know $E$ is a log
canonical place of $(X,B)$ with $a_E(X)=\frac{a}{n}$, so
\begin{equation}\label{eq:extraction}
K_Y+E+C=\mu^*(K_X+B)\sim 0,\qquad M\sim C,\qquad K_Y+\big(1-\tfrac an\big)E=\mu^*K_X .
\end{equation}

We now show that bigness of $M$ may possibly fail in situations of Gorenstein indices less or equal than $2$. 

\begin{proposition}\label{prop:nonbigM}
Let $X$ be a non-Gorenstein del Pezzo surface with T-singularities. Using the notation above, assume that $M=-(K_Y+E)$ is not big. Then $K_X^2=1$ and $p$ is the unique non-Gorenstein point of $X$, which is of type $\frac{1}{4}(1,1)$.
\end{proposition}

\begin{proof}
We first proceed identifying the numerical constraints over $p$ non-Gorenstein point of $X$. Intersecting $\mu^*(y=0)=C_0+\frac{q}{m}E$ with $E$ and using $(C_0\cdot E)_{p_0}=1$ gives $E^2=-\frac{m}{q}$. Since $M=-\mu^*K_X-\frac{a}{n}E$ by \eqref{eq:extraction}, it follows that
\[
M^2=\ell-\frac{da^2}{q},\qquad \text{and} \qquad M\cdot E=1+\frac{1}{q} .
\]
Let $C=P_C+N_C$ be the Zariski decomposition of $C$ (see~\cite[Corollary 7.5]{S84}). Since $M\sim C$ is assumed not big, neither is the nef divisor $P_C$, so $P_C^2=0$. As $P_C\cdot N_C=0$ and
$N_C^2\le0$, we get $M^2=N_C^2\le0$. Since $\ell$ is a positive integer and $q-da^2=da(n-a)-1\ge0$, we obtain the equality if and only if
$(d,n,a)=(1,2,1)$. This forces $\ell=1$ and $(d,n,a)=(1,2,1)$, which implies that the point $p$ is of type $\frac{1}{4}(1,1)$. In addition, $Y$ is smooth along $E$ and $N_C^2=0$. Consequently, it follows that $N_C=0$ by negative definiteness and $M$ is nef.

As $Y$ is of Fano type, $M$ is semiample (see for example \cite[Theorem~3.3]{KM98}). Since $M^2=0$ and $M\not\equiv 0$, it defines a morphism $\pi\colon Y\to\mathbb P^1$ with connected fibers and $M\equiv\lambda f$ for a general fiber $f\subset Y^{\rm sm}$ and some $\lambda>0$, where $Y^{\rm sm}$ denotes the smooth locus of $Y$. Adjunction with $K_Y\equiv-(E+M)$ gives $(K_Y+f)\cdot f=-E\cdot f-M\cdot f=-E\cdot f<0$, hence $E\cdot f=2$ and $\lambda=1$. Since $C\cdot f=0$, it implies that $C$ is supported on a single fiber $\pi^*(t)$. By Zariski's lemma \cite[Lemma~III.8.2]{BHPV04} and $C^2=0$, there is $\lambda'\in\qq_{>0}$ with $C=\lambda'\pi^*(t)$, and $C\cdot E=2=\pi^*(t)\cdot E$ gives $\lambda'=1$. Thus $C$ is Cartier, and so is $K_Y\sim-E-C$, since $E\subset Y^{\rm sm}$. Hence $Y$ has only Du Val singularities and since $Y\setminus E\cong X\setminus\{p\}$, every point of $X$ other than $p$ is Du Val.
\end{proof}

\begin{theorem}\label{thm:unbounded-cluster}
Let $X$ be a non-Gorenstein del Pezzo surface with T-singularities. Unless
$K_X^2=1$ and $X$ has a unique non-Gorenstein point of type $\frac{1}{4}(1,1)$, the surface $X$ is of cluster type.
\end{theorem}
\begin{proof}
Let $p$ be a non-Gorenstein point of $X$ and $\mu\colon Y\to X$ the extraction of an end curve $E$ of the minimal resolution of $p$. By Proposition \ref{prop:nonbigM}, if $X$ does not satisfy $K^2_X=1$ and $(X;p)$ is of type $\frac{1}{4}(1,1)$ is the unique non-Gorenstein point, then $M=-(K_Y+E)$ is big. For $B\in |-K_X|$ a 1-complement of $X$ and $C=\mu_*^{-1} B$ we have that $C\sim M$ and $K_Y+E+C=\mu^*(K_X+B)\sim 0$.

Since $(Y,E+C)$ is crepant to $(X,B)$, it is a lc pair. Moreover, as $E$ and $C$ meet transversally at the smooth point $p_0$, we have $\operatorname{coreg}(Y,E+C)=0$. We then apply Proposition \ref{prop:cluster-criterion} to $(Y,E+C)$. Since $\operatorname{Exc}(\mu)\subset \operatorname{Supp}(E+C)$, it follows that $(X,B)$ is a cluster type pair.
\end{proof}

\subsection{Non-Gorenstein del Pezzo surfaces of degree one}\label{subsec:non-Gor-deg-1}

Now we invest our effort to provide cluster type criteria for del Pezzo surfaces with $K^2=1$ and a unique non-Gorenstein point $(X;p)$ is of type $\frac{1}{4}(1,1)$. Since the crucial hypothesis of Theorem~\ref{thm:unbounded-cluster} is that $M=-(K_Y+E)$ is big, we assume that $M$ is not big. By Proposition \ref{prop:nonbigM}, the linear system $|M|$ defines a $\pp^1$-fibration $\pi_Y\colon Y\to\pp^1$ with general fibre $F$, for which $E$ is a bisection and $K_Y+E+F\sim 0$. Moreover, $\mu^{-1}_*B$ is a fibre of $\pi_Y$ for every $1$-complement $B$ of $X$.

Let $\sigma\colon S\to Y$ be the minimal resolution and $\pi=\pi_Y\circ\sigma$, and denote again by $E$ and $F$ their pullbacks to $S$. Then $K_S+E+F\sim 0$, and the $\sigma$-exceptional curves are vertical $(-2)$-curves. Conversely, if $\Gamma\subset S$ is a vertical $(-2)$-curve, then $E\cdot\Gamma=-K_S\cdot\Gamma=0$, so $(\mu\circ\sigma)^*(-K_X)\cdot\Gamma=-(K_S+\frac12E)\cdot\Gamma=0.$ 
Since $-K_X$ is ample and $\operatorname{Exc}(\mu)=E$ is horizontal, the divisor $\Gamma$ is $\sigma$-exceptional. Thus $\sigma$ is the contraction of all vertical $(-2)$-curves of $S$. This leads to the following set up.

\begin{setting}\label{set:conic}
Let $\pi\colon S\to\pp^1$ be a $\pp^1$-fibration of a smooth projective surface with general fibre $F$, and let $E\subset S$ be a smooth rational curve with $E\cdot F=2$ and $K_S+E+F\sim 0$. Assume that every connected component of the union of the $\pi$-vertical $(-2)$-curves is an $A$-chain. We denote by $\tau\colon S\to Y$ the contraction of the vertical $(-2)$-curves, by $\pi_Y\colon Y\to\pp^1$ the induced fibration, and by $E_Y$ the image of $E$ on $Y$. By Riemann--Hurwitz, the restriction $\pi|_E$ has exactly two branch points, which we take to be $0$ and $\infty$. We let $b_0$ and $b_\infty$ denote the number of irreducible components of $\pi^*\{0\}$ and $\pi^*\{\infty\}$, respectively.
\end{setting}

\begin{lemma}\label{lem:fibers}
We use Setting~\ref{set:conic}. Let $t\in\{0,\infty\}$. It follows that $b_t\le 4$. Furthermore: 
\begin{enumerate}
\item If $b_t=1$, then $\pi^*t$ is a smooth curve tangent to $E$.
\item If $b_t=2$, then $\pi^*t=C'+C''$, where $C'$ and $C''$ are $(-1)$-curves meeting transversally at a point of $E$.
\item If $3\leq b_t$, then $\pi_Y^*t=2C_Y$ for an irreducible rational curve $C_Y$. Moreover, $C_Y=\tau_*C'$ for a $(-1)$-curve $C'$ and the dual graph of $\pi^*t$ is:
\begin{itemize}
\item $b_t=3$: $C_1-C'-C_2$, where $C_1,C_2$ are $(-2)$-curves;
\item $b_t=4$: $C_1-C_2-C_3$, where $C_1,C_2,C_3$ are $(-2)$-curves, together with $C'$ meeting only $C_2$.
\end{itemize}
\end{enumerate}
\end{lemma}
\begin{proof}
A component $C$ of a reducible fiber satisfies $C\cong\pp^1$, $C^2<0$ and $K_S\cdot C=-E\cdot C$, so $E\cdot C=C^2+2$ by adjunction. Thus $C$ is either a $(-1)$-curve with $E\cdot C=1$ or a $(-2)$-curve disjoint from $E$. 

Let $q$ be the unique point of $E\cap \pi^*t$. Then $\sum_C m_C(E\cdot C)_q=2$, where $C$ runs over the components of $\pi^*t$ through $q$ and $m_C$ is the multiplicity of $C$ in $\pi^*t$. So exactly one of the following holds:
\begin{enumerate}[label=(\alph*)]
\item a single component $C$ passes through $q$, with $m_C=1$ and $(E\cdot C)_q=2$;
\item two components $C',C''$ pass through $q$, both of multiplicity one;
\item a single component $C'$ passes through $q$, with $m_{C'}=2$ and $(E\cdot C')_q=1$.
\end{enumerate}

Case (a) is the situation of (1), $E\cdot C\ge 2$, so $\pi^*t$ is irreducible and $\pi^*t=C$. Hence, it follows that $b_t=1$. Case (b) is the situation of (2), $C'$ and $C''$ are $(-1)$-curves and the only ones in $\pi^*t$. Since $C'\cdot \pi^*t=C''\cdot \pi^*t=0$, we get $C'\cdot C''=1$ and neither meets another component, so $\pi^*t=C'+C''$ and $b_t=2$. 

In case (c), $E\cdot C'=1$ and $K_S\cdot C'=-1$, so $C'^2=-1$ and $\pi^*t$ is reducible. As $E\cdot \pi^*t=2E\cdot C'$, the curve $C'$ is the unique $(-1)$-curve of $\pi^*t$, and the other components are $(-2)$-curves.

We show that $b_t\in\{3,4\}$ in case (c), which proves $b_t\le 4$. The connected components $\Gamma_1,\dots,\Gamma_r$ of $\operatorname{Supp}(\pi^*t-2C')$ are $A$-chains.
Since $\pi^*t$ is an snc tree, each chain $\Gamma_k=C_{k,1}-\cdots-C_{k,n_k}$ has exactly one curve $C_{k,i_k}$ meeting $C'$, and $C_{k,i_k}\cdot C'=1$. In particular, $b_t=1+n_1+\cdots+n_r$.
Let $m_{k,j}\ge 1$ be the multiplicity of $C_{k,j}$ in $\pi^*t$, and set $m_{k,0}=m_{k,n_k+1}=0$.
For $j\ne i_k$, the condition $C_{k,j}\cdot \pi^*t=0$ gives $$2m_{k,j}=m_{k,j-1}+m_{k,j+1}.$$
So $m_{k,j}=j\,m_{k,1}$ for $j\le i_k$ and $m_{k,j}=(n_k+1-j)\,m_{k,n_k}$ for $j\ge i_k$. In particular $m_{k,i_k}\ge\max\{i_k,n_k+1-i_k\}$.
As $C'\cdot \pi^*t=0$, we have $m_{1,i_1}+\cdots+m_{r,i_r}=2$.

Hence either $r=2$ and $m_{1,i_1}=m_{2,i_2}=1$, so $i_k=n_k=1$ for $k=1,2$, or $r=1$ and $m_{1,i_1}=2$, so $n_1\le 3$.
In the latter case, the condition $C_{1,i_1}\cdot \pi^*t=0$ excludes $n_1=1,2$, hence $n_1=3$ and $i_1=2$. Then, we derive that $b_t=3$ if $r=2$, and $b_t=4$ if $r=1$. Since $\tau$ contracts $\operatorname{Supp}(\pi^*t-2C')$, we get $\pi_Y^*t=2C_Y$ with $C_Y=\tau_*C'$.
\end{proof}

We obtain a similar criterion to Proposition \ref{prop:nobig-toricdeg} in the non-Gorenstein setting with $M$ non-big. 

\begin{lemma}\label{lem:cluster-conic}
We use Setting~\ref{set:conic}. Let $t\in\pp^1\setminus\{0,\infty\}$ be such that $F_t:=\pi_Y^*t$ is reduced. Then $(Y,E_Y+F_t)$ is of cluster type if and only if $\min\{b_0,b_\infty\}\le 2$.
\end{lemma}
\begin{proof}
We first assume that $\min\{b_0,b_\infty\}\geq 3$, we proceed to show that $(Y,E_Y+F_t)$ is not cluster type as in \cite[Example 3.10]{Mor26}. In this situation every fibre of $\pi_Y$ is either reduced or of the form $2C_Y$ with $C_Y$ an irreducible curve. Let $s\in\pp^1$. Indeed, if $\pi^*s$ is irreducible, it is reduced by the parity argument in the Lemma~\ref{lem:fibers}. If $\pi^*s$ is reducible, its components not contracted by $\tau$ are $(-1)$-curves $C$ with $E\cdot C=1$, and the sum of their multiplicities is $E\cdot \pi^*s=2$. Hence $\pi_Y\colon(Y,E_Y+F_t)\to(\pp^1,\frac{1}{2}\{0\}+\frac{1}{2}\{\infty\}+\{t\})$ is an equimultiple fibration (see \cite[Definition~2.15]{GLM23}), where $\pi_Y^*\{0\}$ and $\pi_Y^*\{\infty\}$ are double fibers by Lemma~\ref{lem:fibers}.
If $(Y,E_Y+F_t)$ is a cluster type pair, then we obtain a surjection of fundamental groups:
\[
  \pi_1\bigl(Y^{\rm sm}\setminus(E_Y\cup F_t)\bigr)\twoheadrightarrow
  \pi_1^{\rm orb}\bigl(\pp^1;\tfrac12\{0\}+\tfrac12\{\infty\}+\{t\}\bigr)\simeq\mathbb{Z}/2*\mathbb{Z}/2.
\]
Since the target is not abelian, we obtain that  $\pi_1\bigl(Y^{\rm sm}\setminus(E_Y\cup F_t)\bigr)$ is not abelian and consequently, $(Y,E_Y+F_t)$ is not a cluster type pair by \cite[Proposition 3.9]{Mor26}.

For the converse direction, note that $E$ is disjoint from the vertical $(-2)$-curves, hence 
\[
\tau^*(K_Y+E_Y+F_t)=K_S+E+\pi^*t\sim 0.
\]
Assume that $b_\infty\leq2$. We construct a birational morphism $S\to\widehat{Y}$ as follows. If $b_0\leq 2$, contract $(-1)$-curves successively in every reducible fibre until all fibers are irreducible. Then $\widehat{Y}$ is a $\pp^1$-bundle over $\pp^1$. If $b_0\ge 3$, we perform the same in every reducible fiber other than $\pi^*\{0\}$, and then contract the $(-2)$-curves of $\pi^*\{0\}$. Thus, $\widehat{Y}$ has exactly one reducible fiber on its minimal resolution, namely $\pi^*\{0\}$.

As in the proof of Lemma~\ref{lem:fibers}, at each step the contracted $(-1)$-curve meets the image of $E$ transversally at one point. In both cases $S\to\widehat{Y}$ contracts all vertical $(-2)$-curves of $S$, so it factors as $g\circ\tau$ with $g\colon Y\to\widehat{Y}$. The images $\widehat{E}$ and $\widehat{F}_t$ of $E_Y$ and $F_t$ are smooth rational curves in $\widehat{Y}^{\rm sm}$ meeting transversally at two points. Moreover $\widehat{F}_t$ is a fiber and $K_{\widehat{Y}}+\widehat{E}+\widehat{F}_t\sim 0$. Hence, $\widehat{E}^2=K_{\widehat{Y}}^2-4$, and $K_{\widehat{Y}}^2=8$ if $b_0\le 2$, and $K_{\widehat{Y}}^2=9-b_0$ if $b_0\ge 3$. 
By Lemma~\ref{lem:fibers}, it follows that $\widehat{E}^2\in\{1,2,4\}$ is positive. We observe that $-K_{\widehat{Y}}\sim\widehat{E}+\widehat{F}_t$ is nef and big and consequently $\widehat{Y}$ is a Fano type surface. Proposition \ref{prop:cluster-criterion} applied to $K_{\widehat{Y}}+\widehat{E}+\widehat{F}_t\sim 0$ with $\widehat{E}$ big implies that $(\widehat{Y},\widehat{E}+\widehat{F}_t)$ is a cluster type pair.

Since $K_Y+E_Y+F_t=g^*(K_{\widehat{Y}}+\widehat{E}+\widehat{F}_t)$ and $g^{-1}$ is an isomorphism away from finitely many points, composing a torus chart with $g^{-1}$ implies that $(Y,E_Y+F_t)$ is of cluster type.
\end{proof}

\begin{theorem}\label{thm:clusterMnotbig}
Let $X$ be a del Pezzo surface with $K_X^2=1$, a unique non-Gorenstein point $p$ of type $\frac{1}{4}(1,1)$ and at most $A_n$ Gorenstein singularities. Let $S\rightarrow X$ be the minimal resolution. Then, we have an associated fibration $\pi\colon S\rightarrow \pp^1$ as in Setting~\ref{set:conic}. 
Furthermore, the surface $X$ is of cluster type if and only if $\min \{b_0,b_\infty\}\leq 2$. Equivalently, at most one fiber $\pi^*(t)$ with $t\in\{0,\infty\}$ contains an $A_k$ chain.
\end{theorem}

\begin{proof}
By Proposition \ref{prop:nonbigM}, we obtain the fibration $S\to \pp^1$ that belongs to Setting~\ref{set:conic}. For $t\in\pp^1$, we set $D_t:=\mu_*\pi_Y^*t$. Since $E$ is horizontal, then $\mu^*(K_X+D_t)=K_Y+\pi_Y^*t+aE$ for some $a\in\mathbb{Q}$.  Now, by intersecting with $E$ and using $K_Y+E+\pi_Y^*t\sim 0$ gives $(a-1)E^2=0$. Thus, $a=1$ and $K_Y+E+\pi_Y^*t=\mu^*(K_X+D_t)$.

We claim that $(X,D_t)$ is of cluster type if and only if $(Y,E+\pi_Y^*t)$ is. Let $j\colon\mathbb{G}_m^2\dashrightarrow Y$ be a torus chart of $(Y,E+\pi_Y^*t)$  restricting to an open embedding on $\mathbb{G}_m^2\setminus\Sigma$, where $\Sigma$ is finite. Since $\Omega$ is regular and nowhere vanishing on $\mathbb{G}_m^2$, the image $j(\mathbb{G}_m^2\setminus\Sigma)$ is disjoint from $\operatorname{Supp}(E+\pi_Y^*t)$, in particular from $E$. As $\mu$ is an isomorphism over $X\setminus\{p\}$, the composition $\mu\circ j$ restricts to an open embedding on $\mathbb{G}_m^2\setminus\Sigma$. Moreover, $\operatorname{div}_X((\mu\circ j)_*\Omega)=\mu_*\operatorname{div}_Y(j_*\Omega)=-D_t$. Hence $(X,D_t)$ is of cluster type.
Conversely, let $j\colon\mathbb{G}_m^2\dashrightarrow X$ be a torus chart of $(X,D_t)$, restricting to an open embedding on $\mathbb{G}_m^2\setminus\Sigma$. Then $\mu^{-1}\circ j$ restricts to an open embedding on $\mathbb{G}_m^2\setminus(\Sigma\cup j^{-1}(p))$, and $j^{-1}(p)$ is at most one point. The rational $2$-form $\omega=(\mu^{-1}\circ j)_*\Omega=\mu^*(j_*\Omega)$ satisfies $\operatorname{div}_Y\omega=-\pi_Y^*t+cE$ for some $c\in\mathbb{Z}$, because $\mu$ is an isomorphism away from $E$. Since $\operatorname{div}_Y\omega\sim K_Y\sim-E-\pi_Y^*t$, we get $(c+1)E\sim0$. As $E^2\neq0$, this gives $c=-1$, so $\operatorname{div}_Y\omega=-(E+\pi_Y^*t)$. Hence $(Y,E+\pi_Y^*t)$ is of cluster type.

The boundary $B$ of a cluster type pair $(X,B)$ is a $1$-complement, so $\mu^{-1}_*B=\pi_Y^*t$ for some $t\in\pp^1$ by Proposition \ref{prop:nonbigM}. Equivalently, we have $B=D_t$. Therefore $X$ is of cluster type if and only if $(Y,E+\pi_Y^*t)$ is of cluster type for some $t\in\pp^1$.

It remains to show that $(Y,E+\pi_Y^*t)$ is of cluster type for some $t\in\pp^1$ if and only if $\min\{b_0,b_\infty\}\leq 2$. If $\min\{b_0,b_\infty\}\le 2$, choose $t\notin\{0,\infty\}$ general, so that $\pi_Y^*t$ is reduced, and apply Lemma~\ref{lem:cluster-conic}. Conversely, if $(Y,E+\pi_Y^*t)$ is of cluster type, then $\pi_Y^*t$ is reduced. If $t\in\{0,\infty\}$, then $b_t\le 2$ by Lemma \ref{lem:fibers}. Otherwise, Lemma \ref{lem:cluster-conic} gives $\min\{b_0,b_\infty\}\le 2$.
\end{proof}

\subsection{Gorenstein del Pezzo surfaces}\label{subsec:ClusterGordelPezzo}
In this subsection, we characterize the cluster type property for Gorenstein del Pezzo surfaces.

We first recall the elliptic fibration associated with a
degree-one del Pezzo surface. Suppose $K_X^2=1$, and let $\nu\colon S\to X$ be the minimal resolution. Since $\nu$ is crepant, $K_S=\nu^*K_X$. Since $h^0(X,-K_X)=2$, we choose a basis $s_1,s_2$ of $H^0(X,-K_X)$. We observe that every anticanonical member is irreducible and reduced.
Indeed, if $D=\sum_i m_iC_i\in|-K_X|$, then $(-K_X)\cdot C_i\in\zz_{>0}$. On the other hand, 
\[
(-K_X)\cdot D=\sum_i m_i\bigl((-K_X)\cdot C_i\bigr)=1,
\]
thus $D$ has a single component with multiplicity one, and the pencil has no fixed components. As $s_1,s_2$ span $H^0(X,-K_X)$, the intersection $D_{s_1}\cap D_{s_2}$ is precisely the base locus of the pencil. Hence it is a unique point $q$. The local equations of $D_{s_1},D_{s_2}$ generate the maximal ideal of
$\mathcal O_{X,q}$, so $q$ is smooth.

Let $\sigma\colon Y\to S$ be the blow-up of the point lying over $q$, with exceptional curve $E$. Since the local equations of $s_1,s_2$ form regular functions near $q$, the transformed pencil is bpf and defines a morphism $\pi\colon Y\longrightarrow\pp^1$ resolving $\varphi_{|-K_X|}$. 
Its fiber class satisfies $F\sim\sigma^*(-K_S)-E=-K_Y$ and $F\cdot E=1$.
The general fibre is the strict transform of a general anticanonical member, which is an elliptic curve. Moreover, $F\cdot E=1$ makes $E$ a section, and $K_Y\sim-F$ excludes vertical $(-1)$-curves.
Since $Y$ is rational, the fibration $\pi\colon Y\to \pp^1$ is a relatively minimal rational elliptic surface.

\begin{remark}\label{rem:gorenstein-small-covers}
In the setting of Lemma~\ref{lem:gorenstein-covering}, assume the following conditions in $X$ hold:
\begin{itemize}
\item $\operatorname{coreg}(X,B)=0$;
\item the singularities outside $B$ are of types $A_1,A_2$; and
\item $\sum_{p\in X^{\rm sing}\setminus B}(n_p+1)\leq 9$.
\end{itemize} 
If $(X,B)$ is not cluster type, there exists a Galois quasi-étale cover $f\colon Z\to X$, étale over $B\cap X^{\rm sing}$, which is either a double cover ramified at four $A_1$ points or a triple cover ramified at three $A_2$ points.
Indeed, the proof of Lemma \ref{lem:gorenstein-covering} provides such a cover of degree $N\geq2$ satisfying
\[
\frac{12N}{N+1}
\leq
\sum_{p\in X^{\rm sing}\setminus B}(n_p+1)
\leq9,
\]
hence $N\in\{2,3\}$.
Since $e_p$ divides both $N$ and $n_p+1$, a double cover can ramify only at $A_1$ points. While a triple cover can ramify only at $A_2$ points.
Hence \eqref{eq:gorenstein-covering} then gives exactly four ramification points in the first case and three in the second.
\end{remark}

\begin{theorem}\label{thm:gorenstein-cluster}
Let $X$ be Gorenstein del Pezzo surface with at most $A_n$ singularities.
Then $X$ is cluster type if and only if $| X^{\rm sing}|\leq\rho(X)+2$ and $\operatorname{coreg}(X)=0$.
\end{theorem}
\begin{proof}
If $X$ is cluster type, a cluster type pair $(X,B)$ has $\operatorname{coreg}(X,B)=0$ and Lemma \ref{lem:singbound} gives $| X^{\rm sing}|\leq\rho(X)+2$.
Conversely, assume the conditions $| X^{\rm sing}|\leq\rho(X)+2$ and $\operatorname{coreg}(X)=0$ hold.
We first verify that $X$ admits a $1$-complement of coregularity zero. If $K_X^2\geq2$, this follows directly from \cite[Theorem 1.3]{LT26}. If $K_X^2=1$, the same theorem implies that the associated rational elliptic fibration is not isotrivial.
Its $j$-function is therefore nonconstant and has a pole. since $X$ has at most $A_n$ singularities, the degenerate fiber over a pole has type $\mathrm{I}_m$ for some $m\geq 1$. By \cite[Lemma~3.6]{LT26}, it follows that the image of this fiber is a $1$-complement $B\in|-K_X|$ satisfying $\operatorname{coreg}(X,B)=0$. If $X$ is smooth, Lemma \ref{lem:gorenstein-covering} applies immediately. Therefore we assume $X$ to be singular.

Let $d=K_X^2$ and write $A_{n_p}$ for the singularity at $p$. The singularity inequality gives $\sum_{p\in X^{\rm sing}}(n_p+1)\leq 12-d$ (see equality~\eqref{eq:Noether-eq}). Moreover, by Lemma \ref{lem:gorenstein-covering}, a $1$-complement $B$ of coregularity zero gives a cluster type pair if $\sum_{p\in X^{\rm sing}\setminus B}(n_p+1)<8$. Suppose first that $d\geq2$.
For any singular point $p$, a general anticanonical member $B_p$ through $p$ avoids the other singularities and is a $1$-complement of coregularity zero. We choose $p$ with $n_p$ maximal. We note that $\sum_{q\in X^{\rm sing}\setminus B_p}(n_q+1)\leq 12-d-(n_p+1)$. Lemma \ref{lem:gorenstein-covering} applies if $d\geq3$, or if $d=2$ and $n_p\geq2$.
If $d=2$ and all singularities are of type $A_1$, then there are at most five singular points, and the Lemma \ref{lem:gorenstein-covering} applies unless $R(X)=5A_1$. In this only remaining case, we choose distinct singular points $p,q$ and the corresponding complements $B_p,B_q\in |-K_X|$. If neither pair is cluster type, Remark~\ref{rem:gorenstein-small-covers} gives double covers ramified at the four singular points other than $p$ and $q$, respectively. Since both covers have different ramification sets, they admit a common connected Galois quasi-étale cover $f\colon Z\to X$ of degree four by \cite[Tag~03SF]{Stack}.
Since the local fundamental group of each $A_1$ point is $\zz/2$, every local degree $e_x$ of this cover is at most two. By applying Lemma \ref{lem:gorenstein-covering} with a general smooth anticanonical member avoiding all singularities, it follows that $$9=12\left(1-\frac{1}{4}\right)=2\sum_{x\in X^{\rm sing}}\left(1-\frac{1}{e_x^2}\right)\leq5\cdot2\left(1-\frac{1}{4}\right)=\frac{15}{2},$$ a contradiction. Hence, the pair $(X,B_p)$ or $(X,B_q)$ must be a cluster type pair.

Now suppose that $d=1$, and let $\pi\colon Y\to\mathbb P^1$ be the associated rational elliptic fibration.
Since $\pi$ is not isotrivial, it has a fibre of type $\mathrm{I}_m$. We choose one with $m$ maximal. Its image $B\in|-K_X|$ is a $1$-complement of coregularity zero.
If $m\geq4$, then equality~\eqref{eq:Noether-eq} gives $\sum_{p\in X^{\rm sing}\setminus B}(n_p+1)
\leq11-m\leq7$. Therefore, by Lemma~\ref{lem:gorenstein-covering}, $(X,B)$ is cluster type. For the case $m=1$, all $A_n$ points arise from degenerate fibers of types $\mathrm{III}$ and $\mathrm{IV}$. Writing $a,b$ for their respective numbers of singularities, the existence of a $\mathrm{I}_1$-fibre must have $3a+4b\leq11$ (see Proposition~\ref{prop:Noether}), and consequently $2a+3b\leq8$. By Remark~\ref{rem:gorenstein-small-covers}, the only possibility for not cluster type would requires double cover ramified at four $A_1$ points. These correspond to exactly four $\mathrm{III}$-fibers. However, the sum of the Euler characteristics of these degenerate fibers give $12$, a contradiction.

It remains to consider $m\in\{2,3\}$, which implies  $\sum_{p\in X^{\rm sing}\setminus B}(n_p+1)
\leq11-m\leq9$ (see equality~\eqref{eq:Noether-eq}). Suppose that $(X,B)$ is not cluster type. By Remark \ref{rem:gorenstein-small-covers}, the triple cover case forces $m=2$. By maximality of $m$, the three ramification points of type $A_2$ correspond to three $\mathrm{IV}$-fibre, but this contradicts the Euler characteristic since the sum of Euler characteristics give $12$.
Hence, there is a double cover ramified at four $A_1$ points. Thus, $R(X)\in\{5A_1,A_2+4A_1\}$. 
In the first case, at most two of the five $A_1$ points can correspond to $\mathrm{III}$-fibers because $\chi_{\operatorname{top}}(Y)=12$ (see Proposition~\ref{prop:Noether}). Thus there are at least three $\mathrm{I}_2$-fibers. We choose two of these $\mathrm{I}_2$-fibres and denote the 1-complements given by their images as $B_p,B_q\in|-K_X|$. Following the same argument as for $d=2$, we observe that at least one of the pairs $(X,B_p)$ or $(X,B_q)$ must be cluster type. 
In the second case, the $A_2$ point corresponds to the chosen $\mathrm{I}_3$ fibre, therefore, at most one of the four $A_1$ points can correspond to a $\mathrm{III}$ fibre. Now, consider the 1-complement $B'$ corresponding to an $\mathrm{I}_2$ fibre. Hence, $R(X\setminus B')=A_2+3A_1$. However, this case is ruled out by Remark \ref{rem:gorenstein-small-covers}, leading to a contradiction. Hence the pair $(X,B')$ must be a cluster type pair and the result follows. 
\end{proof}

\begin{remark}
If $K_X^2\geq3$, both conditions in Theorem \ref{thm:gorenstein-cluster} always hold. If $K_X^2=2$, the existence of a nodal member is automatic.
\end{remark}

Let $X$ be a Gorenstein del Pezzo surface of degree one. By~\cite[Theorem 4.4]{HW81} the anticanonical ring of $X$ admits a graded presentation
\[
\mathcal R(X,-K_X)
:=\bigoplus_{m\geq 0}H^0(X,-mK_X)
\cong \cc[x,y,z,w]/(F_6),
\qquad \deg(x,y,z,w)=(1,1,2,3),
\]
where $F_6$ is weighted homogeneous of degree $6$. Since the degree-one part is $H^0(X,-K_X)$, we may take the degree-one generators to be the previously chosen basis $s_1,s_2$.
Thus $X\cong\{F_6=0\}\subset\pp(1,1,2,3)$ and the anticanonical pencil is the projection $[x:y:z:w]\dashrightarrow[x:y]$. Moreover, by \cite[Proposition 4.6]{HW81},
after a change of coordinates fixing $x,y$, the
anticanonical model takes the form
\begin{equation}\label{eq:gorenstein-weierstrass}
X=\{w^2=z^3+a_4(x,y)z+b_6(x,y)\}
\subset\pp(1,1,2,3),
\end{equation}
where $a_4,b_6$ are homogeneous of degrees $4$ and $6$ respectively.

\begin{theorem}\label{thm:gorenstein-noncluster}
Let $X$ be a Gorenstein del Pezzo surface with at most $A_n$ singularities, degree $d=K_X^2$, and singularity basket $R(X)$.
When $d=1$, use the presentation \eqref{eq:gorenstein-weierstrass}.
Then $X$ is not cluster type if and only if at least one of the following holds:
\begin{enumerate}
\item[{\rm (1)}] $d=2$ and $R(X)=6A_1$.
\item[{\rm (2)}] $d=1$ and $R(X)\in\{6A_1,\ A_3+4A_1,\ 2A_3+2A_1,\ 4A_2\}$.
\item[{\rm (3)}] $d=1$ and $a_4(x,y)=0$ or $b_6(x,y)=0$.
\end{enumerate}
In case \textup{(3)}, we have $R(X)=kA_2$ with $0\leq k\leq3$ when $a_4=0$, and $R(X)=4A_1$ when $b_6=0$.
\end{theorem}

\begin{proof}
By Theorem~\ref{thm:gorenstein-cluster}, every such surface with $d\geq3$ is cluster type, so we may assume $d\leq 2$.
Write $R(X)=\sum_j A_{n_j}$ and $s=| X^{\rm sing}|$.
Since $\rho(X)=10-d-\sum_j^s n_j$ (see equality~\eqref{eq:Noether-eq}), as in Proposition \ref{prop:toric-deg-sing} the inequality $| X^{\rm sing}|\leq\rho(X)+2$ is equivalent to $\sum_j^{s}(n_j+1)\leq 12-d$. By Theorem \ref{thm:gorenstein-cluster}, $X$ is cluster type if and only if this inequality holds and $|-K_X|$ contains a nodal member. When $d=2$, the latter condition holds.

Suppose $d=2$. By \cite[Proposition~4.6(i)]{HW81}, the anticanonical morphism $\varphi_{|-K_X|}\colon X\to\pp^2$ is a double cover branched along a reduced quartic $C$.
By the degree-two classification in \cite[Theorem 4.9 and Example 4.11]{HW81}, the inequality $\sum_j(n_j+1)\leq 10$ holds unless $R(X)=6A_1$.
In particular, the branch quartic consists of four lines in general position, giving \[X\cong\{w^2=xyz(x+y+z)\}\subset\pp(1,1,1,2).\]
This proves \textup{(1)}.

Suppose $d=1$, and consider the rational elliptic surface $\pi\colon Y\to\pp^1$ constructed above.
Its singular fibres have types $\mathrm{I}_m$, $\mathrm{II}$, $\mathrm{III}$, or $\mathrm{IV}$, contributing $A_{m-1}$ for $m\geq2$, no singularity for $\mathrm{II}$, $A_1$ for $\mathrm{III}$, and $A_2$ for $\mathrm{IV}$ \cite[Table 1.1]{Mir90}.
If $\nu_1,\nu_{\mathrm{II}},\nu_{\mathrm{III}},\nu_{\mathrm{IV}}$ count the number of fibers of the indicated types, the Euler characteristic of rational elliptic surface (see Proposition~\ref{prop:Noether} and equality~\eqref{eq:Noether-eq}) gives $\rho(X)+2-s=\nu_1+2\nu_{\mathrm{II}}+\nu_{\mathrm{III}}+\nu_{\mathrm{IV}}-1.$
Hence the numerical condition fails precisely when every singular fibre has type $\mathrm{I}_m$ with $m\geq2$.
By~\cite[Section 4]{Mir90}, the possibilities are $$ 6\mathrm{I}_2,\quad \mathrm{I}_4+4\mathrm{I}_2,\quad 2\mathrm{I}_4+2\mathrm{I}_2, \quad 4\mathrm{I}_3$$ giving precisely the baskets in \textup{(2)}.

Under the hypothesis on $A_n$ singularities, nodal anticanonical members correspond to fibres of type $\mathrm{I}_m$, $m\geq1$, and hence precisely to poles of the $j$-function, see for example \cite[Section (1.7)]{Mir90}.
Since $j=1728\frac{4a_4^3}{4a_4^3+27b_6^2}$, the pencil $|-K_X|$ contains no nodal member if and only if $j$ is constant. As $e(Y)=12$ (see Proposition~\ref{prop:Noether}), there is a singular fibre whose type must then be $\mathrm{II}$, $\mathrm{III}$, or $\mathrm{IV}$, forcing the constant value to be $0$ or $1728$. Thus the absence of nodal members is equivalent to $a_4b_6\equiv0$.
If $a_4=0$, the singular fibres have types $\mathrm{II}$ or $\mathrm{IV}$, giving $R(X)=kA_2$ with $0\leq k\leq3$. If $b_6=0$, all singular fibres have type $\mathrm{III}$. Thus, Euler characteristic gives four such fibres and $R(X)=4A_1$.
This proves \textup{(3)}.
\end{proof}

\subsection{The cluster type property at large volumes}\label{subsec:proof-MT2}
In this subsection, we study the cluster type property for Gorenstein surfaces of large volume. We return to the proof of Theorem~\ref{thm:large-volume-ct}.(i). In the non-Gorenstein case, Theorem~\ref{thm:nonGor-clustercrit} relates the cluster type property to the existence of a $1$-complement for sufficiently large volume. We now treat the Gorenstein case.

In the following proposition we characterize the Gorenstein surfaces with $K_X^2>1$ that admit a 1-complement but are not cluster type. This characterization also includes the case of Theorem \ref{thm:gorenstein-noncluster} with $K_X^2=2$.

\begin{proposition}\label{prop:Gor-non-cluster}
Let $X$ be a projective Gorenstein surface with at most Du val singularities. Assume that $K_X^2>1$ and that $X$ admits a 1-complement. If $X$ is not cluster type, then $X$ is a weak Fano surface and belongs to a bounded family. The possibilities for $K_X^2$ and $R(X)$ are as follows.
\begin{itemize}
\item $K_X^2=2$ with singularity basket $R(X)\in \{6A_1, D_5, D_5+A_1, D_6, D_6+A_1,E_6,E_7\}\cup \{D_4+kA_1\;|\;0\leq k\leq 3\}$.
\item $K_X^2=3$ with singularity basket $R(X)\in\{D_4,D_5,E_6\}$.
\item $K_X^2=4$ with singularity basket $R(X)\in\{D_4,D_5\}$.
\end{itemize}

\end{proposition}
\begin{proof}
As a first step, we show that $X$ must be a weak Fano, i.e., $-K_X$ is big and nef. As in Theorem \ref{thm:nonGor-clustercrit}, the condition $K_X^2>1$ forces any 1-complement $B\in |-K_X|$ to be connected. By contradiction, we show that $-K_X$ is nef. Assume that $-K_X$ is not nef, we pick an irreducible component $C\subset \operatorname{Supp}(B)$ such that $C\cdot B<0$. We write $B=C+D$. Since $-K_X$ is Cartier, then it follows that $C\cdot B\leq -1$. 
Since $D\geq 0$, then $(X,C)$ is also lc. Since $D\sim -(K_X+C)$, by the adjunction formula we observe that 
\[
D\cdot C=-(K_X+C)\cdot C =2-\operatorname{Diff}_C(0)\leq 2.
\]
Consequently, $D^2=(B-C)^2=K^2_X-B\cdot C-C\cdot D\geq K_X^2-1>0$. Since $D$ is effective, we obtain that $D$ is big. We observe that Proposition \ref{prop:cluster-criterion} holds for the pair $(X,C+D)$, which implies that $(X,B)$ is of cluster type, a contradiction.

As a second step, we study the anticanonical map of $X$, i.e., the morphism $\phi\colon X\to Y$ induced by $|-mK_X|$ for $m$ sufficiently divisible. The surface $Y$ is Gorenstein del Pezzo and consequently lies in the classification studied in Subsection \ref{subsec:ClusterGordelPezzo}. Since $\phi$ is crepant, a cluster type structure $(Y,B_Y)$ gives a cluster type structure on $X$. Consequently, $Y$ is not a cluster type Gorenstein del Pezzo surface.

We study the case where $Y$ contains at most $A_n$ points. Since $K_X^2>1$, we have $R(Y)=6A_1$ and $K_Y^2=2$. We claim that $X=Y$ and $\phi$ is the identity map. Indeed, Let us assume that $\phi$ resolves a singular point $p$. From the 2:1 cover $\pi\colon Y\to \pp^2$ that ramifies on a quartic $C$. We consider $L\subset \pp^2$ such that intersects $C$ at two points of multiplicity 2 that have $A_1$ over them and does not contain $\pi(p)$. So $\pi^*L\in |-K_Y|$ consists of two rational curves meeting exactly at two $A_1$ points. The boundary $B=\phi^*(\pi^*L)$ is a 1-complement of coregularity $0$ in $X$. Hence $|X\setminus B\cap  X^{\rm sing}|\leq 6$. But this contradicts the construction of the quasi-étale covering of Lemma \ref{lem:gorenstein-covering}, implying that $(X,B)$ is a cluster type pair, a contradiction. 

We now study the case where $X$ has at most $A_n$ singularities and $Y$ has a $D/E$ point. The crepant pullback to $X$ of a $1$-complement of coregularity zero on $Y$ is again a $1$-complement of coregularity zero.
Since $X$ has at most $A_n$ singularities and is not of cluster type, then \ref{lem:gorenstein-covering} gives a nontrivial finite quasi-\'etale cover $X'\to X$. Normalizing $Y$ in $\cc(X')$ gives a nontrivial quasi-étale cover of $Y$. We denote the cover by $Z\to Y$. Furthermore, by \cite[Theorem 4.1]{G24}, the singularity basket of $Y$ is forced to the possible cases $R(Y)\in\{D_6+A_1, D_4+2A_1, D_4+3A_1\}$ where the first two satsify $\pi_1(Y^{\rm sm})\cong\zz/2\zz$ and the latter $\pi_1(Y^{\rm sm})\cong(\zz/2\zz)^2$.

Assume first that $R(Y)\in\{D_6+A_1,D_4+2A_1\}$.
By \cite[Theorem 4.1]{G24}, the unique nontrivial quasi-étale cover $Z\to Y$ is of degree $2$ and $R(Z)=D_4$ if $R(Y)=D_6+A_1$ and $R(Z)=A_3$ if $R(Y)=D_4+2A_1$. 
In particular, $Z$ has no $A_1$ points, so the cover must ramify over every $A_1$ point $q\in Y$. Consequently, the homomorphism $\pi_1^{\mathrm{loc}}(Y;q)\to \pi_1(Y^{\rm sm})$ is an isomorphism. We choose a general $C\in |-K_Y|$ crossing $q$ and avoiding the other singular points. Let $B=\phi^*C$, it follows that $B$ is a 1-complement of coregularity zero in $X$. Set $U=X^{\rm sm}\cup B$, it follows that under the surjection $\pi_1(Y^{\rm sm})\twoheadrightarrow\pi_1(U)$ the image of $\pi_1^{\mathrm{loc}}(Y;q)$ becomes trivial.
Indeed, $\phi^{-1}(q)$ has a neighborhood in $U$ that is contractible if $q$ is unresolved, and retracts onto $\mathbb{P}^1$ otherwise.
Since this local group surjects onto $\pi_1(Y^{\rm sm})$,
we obtain $\pi_1(U)=\{1\}$. However, by Theorem \ref{thm:topo-char-cluster-type-surf} it would follow that $(X,B)$ is of cluster type, a contradiction.

Consequently, the basket $R(Y)$ is forced to be equal to $D_4+3A_1$. Let us suppose that $\phi$ extracts a curve $E$ different from the curve $E_0$ forming the fork of the dual graph of $D_4$. The curve $E$ lies either over the $D_4$ point or over one of the three $A_1$ points. Let $\rho\colon S\to Y$ be the minimal resolution. By \cite[Theorem 4.1]{G24}, $\pi_1(Y^{\rm sm})\simeq(\zz/2)^2$ and one of the induced double covers of $S$ is branched along the strict transform of $E$. Consequently, a small loop $\gamma_E$ around this curve that is contained in $S\setminus\operatorname{Exc}(\rho)\cong Y^{\rm sm}$ defines a nonzero class in $\pi_1(Y^{\rm sm})$. The nontrivial local classes at the three $A_1$ points have distinct nonzero images in $\pi_1(Y^{\rm sm})$. We pick an $A_1$ point $q$ and a local loop $\gamma_q$ around $q$ such that $[\gamma_q]\neq[\gamma_E]$ in $\pi_1(Y^{\rm sm})$. We consider a general $C\in|-K_Y|$ crossing $q$ and avoiding the other singular points. 
Set $B=\phi^*C$ and define $U$ as above. It follows $B$ is a $1$-complement of coregularity zero. We observe that both classes are mapped to $1$ under the surjection $\pi_1(Y^{\rm sm})\to\pi_1(U)$. Indeed, we pick a general point $p\in E\cap X^{\rm sm}$, and the loop $\gamma_E$ contracts inside a small smooth neighborhood of $p$. The loop $\gamma_q$ contracts inside a neighborhood of the $A_1$ point in $U$, or we use the same argument as before if $q$ is resolved. Since $[\gamma_E]$ and $[\gamma_q]$ are distinct nonzero elements of $\pi_1(Y^{\rm sm})\simeq(\zz/2)^2$, they generate $\pi_1(Y^{\rm sm})$. Hence $\pi_1(U)=\{1\}$, which contradicts Theorem \ref{thm:topo-char-cluster-type-surf}, since $(X,B)$ is not cluster type. Therefore, $\phi$ can only extract the curve $E_0$. Since $X$ has only $A_n$ singularities, this curve must be extracted, and hence $X$ has singularity basket $R(X)=6A_1$.

We now study the case where $X$ contains a $D$ or $E$ singularity. Let $\pi\colon S\to X$ be its minimal resolution, then since $\pi$ is crepant, then $K_X^2=d$ and $\rho(S)=10-d$ (see equality~\eqref{eq:Noether-eq}) where $d=K_X^2$. The curves over the $D$ or $E$ singularity form a lattice of rank at least four in $K_S^\perp$. Consequently $4\leq 9-d$ which implies that $d\leq 5$. Furthermore, by \cite[Theorem 1.6]{PW11} the root system of a weak Fano of degree $5$ is $A_4$, implying that $d\leq 4$. In this situation the surfaces are classified in \cite[Table 8.8]{Dol12}.
\end{proof}

\section{Smoothable del Pezzo surfaces and toric degenerations}

In this section, we study toric degenerations of smoothable del Pezzo surfaces.
In Subsection \ref{subsec:numerical-toric-deg} we establish necessary numerical conditions for a projective surface with at most T-singularities to admit a toric degeneration and prove Theorem~\ref{thm:deg-toric-ct}. In Subsection~\ref{subsec:Kstab-toricdegerations}, we study the test configurations induced by quasi-monomial valuations centered at a smooth point of a birational model of a klt del Pezzo surface. Using these quasi-monomial valuations, in Subsection~\ref{subsec:toric-deg-nonGor}, we provide toric degenerations for many non-Gorenstein smoothable del Pezzo surfaces. The same argument will lead to toric degenerations of Gorenstein del Pezzo surfaces of large degree or with some $A_n$ singularities for $n$ large (see Corollary~\ref{cor:gorenstein-big}). In Subsection~\ref{subsec:toricdeg-gor}, using Gr\"obner degenerations, we determine the existence of toric degenerations of Gorenstein del Pezzo surfaces for the cases not covered in the previous subsection. In Subsection \ref{subsec:toric-degree-one}, we fully classify the non-Gorenstein del Pezzo surfaces that fail to admit a toric degeneration. Finally, in Subsection \ref{subsec:proof-deg-toric-ct}, we explictly determine the families $\mathcal{F}$ and $\mathcal{G}$ of Theorem \ref{thm:deg-toric-ct}.

\subsection{Numerical obstructions to toric degenerations}\label{subsec:numerical-toric-deg}
In this subsection, we study the number of singular points of a surface admitting a toric degeneration. Then, we prove the numerical criterion of Theorem~\ref{thm:toric-cases}.

\begin{proposition}\label{prop:toric-deg-sing}
Let $X$ be a normal projective surface with at most $T$-singularities and admitting a toric degeneration. Then $| X^{\rm sing}|\leq \rho(X)+2$.
\end{proposition}
\begin{proof}
First we proceed showing that the singularities of $X_0$ are T-singularities. Let $X\rightsquigarrow X_0$ be a toric degeneration and let $p\in X_0^{\rm sing}$ a non-Gorenstein point such that $(X_0;p)=(\frac{1}{nh}(1,ha-1);0)$, where $n$ denotes the Gorenstein index of $p$ with $\operatorname{gcd}(h,a)=1$. Locally, the $\qq$-Gorenstein deformation near $p$ is induced by an equivariant deformation of its index-one cover, see \cite[Proposition 2.3]{HP10}. Indeed, it has local equation
\[
\{uv=f(z,t)\}/\mu_n\subset \mathbb{A}^3/\mu_n\times\cc_t,
\quad
f(z,t)=z^h+a_{h-1}(t)z^{h-1}+\cdots+a_0(t),
\]
where $a_i(0)=0$, $i<h$, and $\mu_n$ acts on $(u,v,z,t)$ with weights $(1,ha-1,a,0)$. By the equivariant action we obtain the relation $f(\zeta^az,t)=\zeta^{ha}f(z,t)$ for $\zeta\in\mu_n$ primitive root of unity. For a general $t$ let $q=\operatorname{ord}_{z=0} f_t(z)$, which gives $a_q(t)\zeta^{qa}=a_q(t)\zeta^{ha}$, setting $a_h(t)=1$. This further implies that $q\equiv h \pmod{n}$, since $\operatorname{gcd}(h,a)=1$. If $q=0$, this already gives $n\mid h$.

For $q>0$, by making $f_t(z)=z^qH(z^n)$ and replacing $u$ by $u/H(z^n)$, the substitution $u=\xi^q$, $v=\eta^q$, and $z=\xi\eta$ identifies $\{uv=z^q\}$ with $\mathbb A^2/\mu_q$. The $\mu_{qn}$-action of weights $(1,qk-1)$ induces the original $\mu_n$-action on this quotient $\mathbb A^2/\mu_q$. Consequently, the singularity germ at the general fiber $(X_t;y_t)$ has the form $\frac{1}{qn}(1,qk-1)$. Now, by hypothesis, since $(X_t;y_t)$ is a T-singularity, then $n|q$. Consequently, $n|h$ as well, implying that $(X_0;p)$ is a T-singularity.

 Now we control the Milnor numbers of the general fiber. Following \cite[Proposition 2.3]{HP10}, we obtain 
\begin{equation}\label{eq:ineq_bd}
\sum_{y}(\mu_y+1)\leq \mu_p+1,
\end{equation}
 where the singular points $y$ are those in the central fiber that specialize to a single singular point $p\in X_0$. Let $x_{\sigma_1},\dots,x_{\sigma_n}$ be the tours invariant points of the central fiber $X_0$. From Noether formula~\eqref{eq:Noether-eq}, it follows that $\sum_{i=1}^n (\mu_{x_{\sigma_i}}+1)=12-K_X^2$. 
 Furthermore, by Noether formula~\eqref{eq:Noether-eq}, on the general fiber we have $\sum_{y\in X^{\rm sing}}(\mu_y+1)=10-K_X^2-\rho(X)+| X^{\rm sing}|$. Consequently, by  (\ref{eq:ineq_bd}) on every torus invariant point of $X_0$ gives $| X^{\rm sing}|\leq \rho(X)+2$.
\end{proof}

\begin{proof}[Proof of Theorem~\ref{thm:toric-cases}]
The value $m_i$ is an integer if and only if the corresponding toric surface singularity is a T-singularity~\cite[Proposition 2.2]{HP10}. Furthermore,~\cite[Lemma 2.4]{HP10} implies that $m_i+1$ is the Milnor fiber of such singularity.

Assume that the $m_i$'s are positive integeres and their sum is not larger than $11$. By~\cite[Theorem 4.13]{CLS11}, we know that $\rho(X)=k-2$. Then by Noether's formula~\eqref{eq:Noether-eq} we have 
\[
K_X^2=10 -\rho(X) - \sum_{x\in X^{\rm sing}} \mu_x = 
10 - (k-2) - \sum_{i=1}^k (m_i-1) = 
12- \sum_{i=1}^k m_i>0.
\]
The toric boundary $-K_X$ is big, so we conclude that $H^2(X,T_X)=0$ (see, e.g.,~\cite[Proposition 3.1]{HP10}). $\qq$-Gorenstein deformations are unobstructed so $X$ admits a smoothing $S$. 
Since $S$ is smooth with $q(S)=0$, then $S$ must be the blow-up of $\pp^2$ or a Hirzebruch surface $\mathbb{F}_e$. Depening on the parity of $e$, we may deform $\mathbb{F}_e$ to $\mathbb{F}_0$ or $\mathbb{F}_1$ (see~\cite[Theorem 4.1.1]{Zun26}). 

Conversely, if $X$ admits a smoothing to a del Pezzo surface $S$, then the $m_i$'s must be integers. 
Indeed, all its toric singularities must be T-singularities. 
In this case, we would have $K_X^2=K_S^2\geq 1$. Thus, Noether's formula~\eqref{eq:Noether-eq} implies that $\sum_{i=1}^k m_i \leq 11$. This finishes the proof.
\end{proof}

\subsection{Finite generation and special test configurations}\label{subsec:Kstab-toricdegerations}
In this subsection, we will introduce some finite generation results for quasi-monomial valuations. Later, in Proposition~\ref{prop:two-divisors} we will use these finite generation results to construct toric degenerations.

\begin{definition}[{\cite[Definition 2.18]{P26}}]\label{def:qdlt-FT}
Let $X$ be a normal projective variety. A projective birational morphism $f\colon(Z,E)\to X$, with $E$ a reduced divisor, is a \emph{qdlt Fano type model} if there exists an effective $\qq$-divisor $D$ on $Z$ such that $(Z,E+D)$ is qdlt, $\lfloor E+D\rfloor=E$, and $-(K_Z+E+D)$ is ample.
\end{definition}

Neither the exceptionality of $E$ over $X$ nor the condition that $D$ be a strict transform from $X$ is required in the definition. Furthermore, a dlt pair is qdlt. 

Let $E_1,\dots,E_r$ be the components of $E$ containing $\eta$. We denote by $\operatorname{QM}_\eta(Z,E)$ to the cone of quasi-monomial valuations $v_\alpha$ with weights $\alpha=(\alpha_1,\dots,\alpha_r)\in\mathbb{R}_{\geq 0}^r$ along
$E_1,\dots,E_r$, respectively (see for example \cite[Section 1.2]{Xubook25}). These valuations are defined on a local simple normal crossing cover at $\eta$. In particular, $v_\alpha$ is centered at $\eta$ if and only if $\alpha\in\mathbb{R}^r_{>0}$. We recall the following result of Liu--Xu--Zhuang and Xu--Zhuang (see for example \cite[Section~5.2]{Xubook25}) in the formulation of \cite[Theorem~2.19]{P26}.

\begin{theorem}\label{thm:FG}
Let $X$ be a klt Fano variety, let $r$ be the Cartier index of $K_X$, and set $R=\bigoplus_{m\in r\mathbb{N}}R_m$ with $R_m=H^0(X,-mK_X)$. Let $f\colon(Z,E)\to X$ be a qdlt Fano type model with $E=E_1+\dots+E_p$ and $\bigcap_iE_i\neq\emptyset$, and let $\eta$ be the generic point of an irreducible component of $\bigcap_iE_i$. Let $v\in\operatorname{QM}(Z,E)$ be a valuation whose center on $Z$ contains $\eta$. Then
\begin{enumerate}[label=(\alph*)]
\item $\operatorname{gr}_vR$ is finitely generated;
\item $\Proj\operatorname{gr}_vR$ is a klt Fano variety;
\item if the center of $v$ is $\eta$, then the $r\mathbb{N}$-graded ring $\operatorname{gr}_vR$ is, up to isomorphism, independent of $v$.
\end{enumerate}
\end{theorem}

For $s\in R_m$, the value $v(s)$ is computed after trivializing $f^*\oo_X(-rK_X)$ near the center of $v$ on $Z$. Here we further assume that $r$ is a sufficiently divisible multiple of the Cartier index, so that $-rK_X$ is very ample. We use the notions of test configuration and special test configuration of $(X,-K_X)$ from \cite[Definitions 2.7 and 2.9]{P26}. Recall that every test configuration
$(\mathcal{X},\mathcal{L}_r)$ admits a
$\mathbb{G}_m$-equivariant isomorphism
\[
\mathcal{X}\times_{\mathbb{A}^1}\mathbb{G}_m
\cong X\times\mathbb{G}_m.
\]
A test configuration is said to be special if $(\mathcal{X},\mathcal{X}_0)$ is plt and $\frac{1}{r}\mathcal{L}_r\sim_\qq-K_{\mathcal{X}}$.
For a prime divisor $F$ over $X$, let $\mathcal F^\lambda_FR_m=\{u\in R_m:\operatorname{ord}_F(u)\geq\lambda\}$. The following theorem follows from \cite[Proposition~2.10]{P26}.

\begin{theorem}\label{thm:special}
Let $X$ be a klt Fano variety and $F$ a prime divisor over $X$. Assume that there exist a projective birational morphism $\nu\colon Z'\to X$ on which $F$ is a divisor, and an effective $\qq$-divisor $D'$ on $Z'$, such that $(Z',F+D')$ is plt and $-(K_{Z'}+F+D')$ is ample. Then, for a suitable $r$,
\[
\mathcal{X}_F:=\Proj_{\mathbb{A}^1}\bigoplus_{m\in r\mathbb{N}}\bigoplus_{\lambda\in\zz}\mathcal F^\lambda_FR_m\,t^{-\lambda}\longrightarrow\mathbb{A}^1
\]
is a special test configuration of $(X,-K_X)$, with central fiber $\Proj\operatorname{gr}_{\operatorname{ord}_F}R$.
\end{theorem}
\begin{proof}
For $0<\epsilon\ll 1$, we pick a general effective $\qq$-divisor $H\sim_\qq-(K_{Z'}+F+D')+\epsilon\nu^*K_X$ such that $(Z',F+D'+H)$ is plt. It follows that $\nu_*(F+D'+H)\sim_\qq-(1-\epsilon)K_X$ and
$F$ is the unique lc place of $(X,\nu_*(F+D'+H))$. This implies that the divisor $F$ is special over $X$, see \cite[Theorem 2.30]{LXZ21}. Consequently, the theorem assertion follows from \cite[Proposition~2.10]{P26}.
\end{proof}

Now on we focus on the study of degenerations of klt del Pezzo surfaces coming from special test configurations of $(X,-K_X)$. 

\begin{lemma}\label{lem:special-QG}
Let $X$ be a klt del Pezzo surface and let
$(\mathcal{X},\mathcal{L}_r)$ be a special test configuration of $(X,-K_X)$. Then $\mathcal{X}_0$ is a normal klt del Pezzo surface. Furthermore, $\mathcal{X}\to\mathbb{A}^1$ is a $\qq$-Gorenstein degeneration of $X$. 
\end{lemma}

\begin{proof}
The morphism $\mathcal{X}\to\mathbb{A}^1$ is flat and projective. Moreover, $K_\mathcal{X}$ is $\qq$-Cartier, and $-K_\mathcal{X}\sim_\qq\frac{1}{r}\mathcal{L}_r$ is relatively ample. Since $(\mathcal{X},\mathcal{X}_0)$ is plt, it follows that $\mathcal{X}$ is klt and $\mathcal{X}_0$ is normal by \cite[Proposition 5.51]{KM98}.
As $\mathcal{X}_0$ is a normal Cartier divisor, it follows that $(K_\mathcal{X}+\mathcal{X}_0)|_{\mathcal{X}_0}=K_{\mathcal{X}_0}$. Furthermore, $\mathcal{X}_0$ is klt by inversion of adjunction \cite[Theorem 5.50]{KM98}. Since $\mathcal{X}_0\sim 0$, we have that $-K_{\mathcal{X}_0}\sim_\qq\frac{1}{r}\mathcal{L}_r|_{\mathcal{X}_0}$ is ample. Thus, $\mathcal{X}_0$ is a normal del Pezzo surface.
From $(\mathcal{X},\mathcal{X}_0)$ it directly follows that $K_{\mathcal{X}}$ is a $\qq$-Cartier divisor. 
As $\mathcal{X}\times_{\mathbb{A}^1}\mathbb{G}_m
\cong X\times\mathbb{G}_m$, we conclude that $\mathcal{X}\to\mathbb{A}^1$ is a $\qq$-Gorenstein degeneration of $X$.
\end{proof}

\begin{proposition}\label{prop:two-divisors}
Let $X$ be a klt del Pezzo surface and let $f\colon Z\to X$ be a projective birational morphism. Let $E_1,E_2\subset Z$ be prime divisors meeting transversally at a smooth point $p\in Z$. Assume that there is an effective $\qq$-divisor $\Delta$ on $Z$ such that
\[
(Z,E_1+E_2+\Delta)\ \text{is dlt},\qquad \lfloor E_1+E_2+\Delta\rfloor=E_1+E_2,\quad \text{and} \quad -(K_Z+E_1+E_2+\Delta)\ \text{is ample}.
\]
Then there is a $\Gm$-equivariant flat projective morphism $\mathcal{X}\to\mathbb{A}^1$ with $\mathcal{X}\times_{\mathbb{A}^1}\Gm\cong X\times\Gm$, normal toric central fiber and $-K_\mathcal{X}$ relatively ample, whose restriction over a disc is a toric degeneration of $X$.
\end{proposition}
\begin{proof}
By Definition \ref{def:qdlt-FT}, $f\colon(Z,E_1+E_2)\to X$ is a qdlt Fano type model with $D=\Delta$. Since $p$ is a stratum of the dlt pair $(Z,E_1+E_2+\Delta)$ lying on two components of $\lfloor E_1+E_2+\Delta\rfloor$, we have $p\notin\Supp\Delta$. Assume $x,y$ are local coordinates of $E_1,E_2$ at $p$. For $(\alpha,\beta)\in\mathbb{R}^2_{>0}$ let $v_{\alpha,\beta}$ be the monomial valuation with $v_{\alpha,\beta}(x)=\alpha$, $v_{\alpha,\beta}(y)=\beta$. Then $v_{\alpha,\beta}\in\operatorname{QM}_p(Z,E_1+E_2)$ has center $p$, so Theorem \ref{thm:FG} applies to it. We study both cases where $\frac{\alpha}{\beta}$ is rational and irational.

\noindent\emph{Irrational $\frac{\alpha}{\beta}$:} Let $v=v_{\alpha,\beta}$ and denote by $r$ the Gorenstein index of $X$. Assume $s_0$ is a local generator of $f^*\oo_X(-rK_X)$ at $p$, and write $s=h_s s_0^{m/r}$ with $h_s\in\oo_{Z,p}$ for $s\in R_m$. Distinct monomials $x^iy^j$ have distinct values $i\alpha+j\beta$, so the minimum is attained by a unique monomial $\operatorname{in}_v(h)=c\,x^iy^j$ with $c\in\mathbb{C}^*$ for every $0\neq h\in\mathbb{C}[[x,y]]$. Hence every graded piece of $\gr_vR$ has dimension at most one, and
\[
\gr_vR\rightarrow\mathbb{C}[t,x,y],\qquad [s]\mapsto t^m\,\operatorname{in}_v(h_s)\quad(s\in R_m),
\]
is an injective ring homomorphism with image spanned by monomials. Thus $\gr_vR\cong\mathbb{C}[S]$ for a semigroup $S\subset\mathbb{N}^3$, finitely generated by Theorem \ref{thm:FG}.(a). The filtration induced by $v$ on each $R_m$ is finite, so $\dim(\gr_vR)_m=\dim R_m$, and $\zz S$ has rank three. The torus $\Spec\mathbb{C}[\zz S]$ acts on $\Spec\mathbb{C}[S]$ with a dense orbit preserving the $m$-grading, so a two-dimensional torus acts on $X_0:=\Proj\mathbb{C}[S]$ with a dense orbit. By Theorem \ref{thm:FG}.(b), $X_0$ is klt, hence normal. Therefore $X_0$ is a normal projective toric surface.

\noindent\emph{Rational $\frac{\alpha}{\beta}$:} 
Choose coprime $(a',b')\in\zz^2_{>0}$, and let $\psi\colon Z_w\to Z$ be the weighted blow-up of $p$ with weights $(a',b')$ in the coordinates $x,y$, with exceptional divisor $F_w$. Then $v_{a',b'}=w=\operatorname{ord}_{F_w}$. Since $v$ and $w$ both lie in $\operatorname{QM}_\eta(Z,E_1+E_2)$ with center $p$, Theorem \ref{thm:FG}.(c) gives $\gr_wR\cong\gr_vR$ as $r\mathbb{N}$-graded rings. Hence $\Proj\gr_wR\cong X_0$, which is a normal projective toric surface as in the irational case.

We verify the hypothesis of Theorem \ref{thm:special} for $F_w$. Let $E_i'$, $\Delta'$ be the strict transforms of $E_i$, $\Delta$, and set $L=-(K_Z+E_1+E_2+\Delta)$. Since $w$ is a monomial valuation in $x,y$, the divisor $F_w$ is a log canonical place of the simple normal crossing pair $(Z,E_1+E_2)$, and $p\notin\Supp\Delta$. Hence, $K_{Z_w}+F_w+E_1'+E_2'+\Delta'=-\psi^*L$. For $0<\epsilon\ll 1$ define $D':=(1-\epsilon)(E_1'+E_2')+\Delta'$, so that
\[
-(K_{Z_w}+F_w+D')=\psi^*L+\epsilon(E_1'+E_2').
\]
Since $E_1'\cap E_2'=\emptyset$, this divisor has positive intersection with $F_w$, with $E_i'$ (as $L\cdot E_i+\epsilon E_i'^2>0$), and with every other curve. It also follows that its square is positive for $\epsilon\ll 1$. Consequently, it is ample by the Nakai--Moishezon criterion. Since $p\notin\Supp\Delta$, near $F_w$ we have $F_w+D'=F_w+(1-\epsilon)(E_1'+E_2')$. The surface $Z_w$ is smooth along $F_w$ except at the two points $F_w\cap E_i'$, where it has cyclic quotient singularities with $F_w$ and $E_i'$ as the two branches.
At the smooth points of $Z_w$ on $F_w$ the pair is plt and at $F_w\cap E_i'$ we obtain positive log discrepancies for all exceptional curves. Hence $(Z_w,F_w+D')$ is plt near $F_w$. Away from $F_w$, the pair $(Z_w,F_w+D')$ is isomorphic to $(Z,(1-\epsilon)(E_1+E_2)+\Delta)$, which is klt because $(Z,E_1+E_2+\Delta)$ is dlt. Thus $(Z_w,F_w+D')$ is a plt pair globally.

By Theorem~\ref{thm:special}, the divisor $F_w$ induces a special test configuration $\mathcal{X}\to\mathbb{A}^1$ with central fiber $\Proj\gr_wR\cong X_0$. We proceed to identify its nearby fibers. Let us denote $\mathcal{R}=\bigoplus_{m,\lambda}\mathcal F^\lambda_{F_w}R_m\,t^{-\lambda}$, the corresponding Rees algebra. Since the pullback of a non-zero section $u\in R_m$ to $Z_w$ is regular along $F_w$, it follows that $w(u)\geq 0$. In particular, we have $\mathcal{F}_{F_w}^{\lambda}R_m=R_m$ for every $\lambda\leq 0$.
Therefore, we obtain the inclusion $R[t]\subseteq\mathcal{R}\subseteq R[t,t^{-1}]$, which gives $\mathcal{R}[t^{-1}]=R[t,t^{-1}]$. As $\Proj$ commutes with localization, it follows that
\[
\mathcal{X}_{F_w}\times_{\mathbb{A}^1}\Gm=\Proj_{\Gm}\big(R\otimes_\mathbb{C}\mathbb{C}[t,t^{-1}]\big)=\Proj R\times\Gm\cong X\times\Gm,
\]
where the last isomorphism follows from the ampleness of $-rK_X$. Under this identification, the $\Gm$-action is given by $c\cdot(x,t)=(x,ct)$. Moreover, the test configuration gives $(\mathcal{X}_{F_w})_t\cong X$ for every $t\neq 0$. By restricting the deformation to a disk $\mathbb{D}\subset \mathbb{A}^1$ around the origin, the result follows.
\end{proof}

\subsection{Toric degenerations via test configurations}\label{subsec:toric-deg-nonGor}
In this subsection, we study smoothable del Pezzo surfaces for which Theorem~\ref{prop:two-divisors} induces a toric degeneration. In Theorem~\ref{thm:bigM}, we focus on the non-Gorenstein case and in Corollary~\ref{cor:gorenstein-big}, we focus on the Gorenstein case. 

First, we deal with the non-Gorenstein case.
We return to the notation of Subsection~\ref{subsec:ct-dp}. Let $\mu\colon Y\to X$ be the extraction in~\eqref{eq:extraction} and set $M=-(K_Y+E)$. When $M$ is big, we construct a model to which Proposition~\ref{prop:two-divisors} applies.

\begin{theorem}\label{thm:bigM}
Let $X$ be a non-Gorenstein del Pezzo surface with T-singularities. Using the notation above, assume that $M=-(K_Y+E)$ is big. Then there exist a projective birational
morphism $\sigma\colon Y'\to Y$ with exceptional curve $F$ over $C_0$ and an effective
$\qq$-divisor $\Delta'$ on $Y'$ such that the strict transform $E'$ of $E$ meets $F$
transversally at a smooth point of $Y'$, and
\[
(Y',E'+F+\Delta')\ \text{is dlt},\qquad \lfloor E'+F+\Delta'\rfloor=E'+F,\qquad
-(K_{Y'}+E'+F+\Delta')\ \text{is ample}.
\]
In particular, the surface $X$ admits a toric degeneration.
\end{theorem}
\begin{proof}
As in \cite[Proposition 6.1]{P15}, the 1-complement $B\in|-K_X|$ is either a chain of rational curves or an irreducible nodal curve with node the non-Gorenstein point $p$. Since $C$ is connected and obtained by separating both branches of $B$ at $p$, it follows that $C$ is a chain of rational curves. By (\ref{eq:extraction}), the pair $(Y,E+C)$ is crepant to $(X,B)$, which implies that it is a log-canonical pair by \cite[Lemma 2.30]{KM98}. Since $C$ is an effective divisor, it admits a Zariski decomposition by \cite[Corollary 7.5]{S84}. We use this to construct a boundary $\Delta$ that makes $(Y,E+\Delta)$ a plt pair with $-(K_Y+E+\Delta)$ ample.

Let $C=P_C+N_C$ with $P_C$ nef, $N_C\ge0$ with negative definite support and $P_C\cdot N_C=0$. Since $C$ is big, it follows that $P_C^2>0$. For a component $\Gamma$ of $C$, let $a_\Gamma$ be its coefficient in $P_C$.
We claim that $P_C=\sum_\Gamma a_\Gamma\Gamma$ with $0<a_\Gamma\le1$. Since $N_C\ge0$, it
suffices to show $N_C\le C$ and $a_\Gamma\neq0$.

First we show that $N_C\le C$. Write $P_C=P'-Z$ with $P',Z\geq 0$ having no common component. Since $C\geq 0$, every component $D$ of $Z$ lies in $\operatorname{Supp}N_C$, therefore $0=P_C\cdot D=P'\cdot D-Z\cdot D\ge-Z\cdot D$. Hence $Z^2\geq 0$, which forces that $Z=0$ by negative
definiteness of $\operatorname{Supp}N_C$.  Second, assume that there exists $a_\Gamma=0$ for some component $\Gamma$ of $C$. It follows that $0=P_C\cdot\Gamma=\sum_{\Gamma'\neq\Gamma}a_{\Gamma'}\,\Gamma'\cdot\Gamma$. So $a_{\Gamma'}=0$ for every component $\Gamma'$ meeting $\Gamma$. 
Since $C$ is connected, this implies $P_C=0$ which gives a contradiction.

We can now compute $P_C\cdot E$ by computing the local intersection numbers over $p_0$ and $p_1$. Indeed, we obtain
\[
P_C\cdot E = a_{C_0}(C_0\cdot E)_{p_0}+ a_{C_1}(C_1\cdot E)_{p_1}
= a_{C_0}+\frac{a_{C_1}}{q}
> a_{C_0}.
\]
We now show that $(Y,E+N_C)$ is a plt pair. Since $C$ is reduced, the coefficient of each component $\Gamma \subseteq \operatorname{Supp} C$ in $N_C$ is $1-a_\Gamma<1$. Hence $\lfloor E+N_C\rfloor=E$. Let $G'$ be a divisor exceptional over $Y$ with center
$x$. If $x\in C$, then $$a_{G'}(Y,E+N_C)=a_{G'}(Y,E+C)+\operatorname{mult}_{G'}P_C>0,$$
since every component of $C$ appears in $P_C$. If $x\notin E\cup C$, then $\mu$ is an isomorphism near $x$ and $a_{G'}(Y,E+N_C)=a_{G'}(X,0)>0$. Thus, $(Y,E+N_C)$ is plt.

We produce an ample divisor $L$ and a boundary $\Delta$ in Y, such that $K_Y+E+\Delta\sim_{\mathbb Q}-L$.
Since $a_E(X)=\frac{a}{n}<1$ and $-K_X$ is nef, then $Y$ is of Fano type by \cite[Proposition~4.3(iii)]{P15}. Hence, $P_C$ is a semiample divisor.
Let $g\colon Y\to V$ be the induced birational contraction and  choose an effective $g$-exceptional $\qq$-divisor $G$ such that $-G$ is $g$-ample.
A $P_C$-null curve $T\not\subset C$ satisfies $\sum_\Gamma a_\Gamma\,\Gamma\cdot T=0$ with all $a_\Gamma>0$, hence $T\cap C=\emptyset$. Thus, near $p_0$ the support of $N_C+G$ is contained in $C_0$. Since $P_C\cdot E>0$, $E$ is not $g$-exceptional. Let $g_0$ be the coefficient of $C_0$ in $G$ and for rational $\varepsilon>0$, we define
\[
L:=P_C-\varepsilon G,\qquad \Delta:=N_C+\varepsilon G,\qquad \gamma:=a_{C_0}-\varepsilon g_0 .
\]
Then $K_Y+E+\Delta\sim_{\mathbb Q}-L$ by \eqref{eq:extraction}. For $0<\varepsilon\ll 1$ it follows that $L$ is ample, see for example \cite[Proposition 1.45]{KM98}. Also it follows that $(Y,E+\Delta)$ is plt with $\lfloor E+\Delta\rfloor=E$. 
Indeed, let $h\colon\widetilde Y\to Y$ be a log resolution of $(Y,E+C+G)$. The coefficients of $h^*(K_Y+E+\Delta)-K_{\widetilde Y}-\widehat{E}$ along the $h$-exceptional curves and the strict transforms of the components of $C+G$ are affine in $\varepsilon$. Since $\widehat{E}$ is the only component of coefficient one of this snc boundary, the claim is equivalent to all of them being $<1$. These finitely many
strict inequalities hold at $\varepsilon=0$ by the argument in the previous paragraph, hence for $0<\varepsilon\ll1$.

To apply Proposition \ref{prop:two-divisors}, we require another lc place over $p_0$. Let $f_k\colon Y_k\to Y$ be the composition of $k$ blow-ups, the first at $p_0$ and the subsequent ones at the intersection of the strict transform with the last exceptional curve. Let $F_1,\cdots,F_k$ denote the exceptional curves of the blow-ups. This way over $p_0$, we obtain the chain of rational curves 
\[
C_0 - F_1 - \cdots - F_{k-1} - F_k - E
\]
with $F_j^2=-2$ for $j<k$. By contracting the chain containing $F_1,\dots,F_{k-1}$ we obtain a surface $Y'_k$ containing an $A_{k-1}$ singularity. Further, this gives a morphism $\sigma_k\colon Y_k'\to Y$ which extracts only the curve $F=F_k$. Here the coefficient of $F_j$ in the pull-back of $E$ is $j$. Consequently $\sigma_k^*E=\widehat{E}+kF$, which gives $\widehat{E}\cdot F=1$ and $F^2=-\frac{1}{k}$. Since $(Y,\Delta;p_0)\sim (Y,(1-\gamma)C_0;p_0)$, we observe that $a_{F_j}(Y,E+\Delta)=\gamma$ for all $j$. 
If $\Delta_k$ denotes the strict transform of $\Delta$, we consider the divisor 
\[
L_k:=-(K_{Y_k}+\widehat{E}+F+\Delta_k)\sim_{\mathbb Q}\sigma_k^*L-\gamma F.
\]
In this case the pair $(Y_k,\widehat E+F+\Delta_k)$ is dlt and satisfies $\lfloor \widehat{E}+F+\Delta_k\rfloor=\widehat{E}+F$. Its lc centers are $\widehat{E}$, $F$ and $F$ and $\widehat{E}\cap F$, where it is snc.  Indeed, away from $F$ it is $(Y,E+\Delta)$, which is plt. Along $F\setminus\{\widehat{E}\cap F,x_k\}$ the surface is smooth with boundary $F$. At the $A_{k-1}$ point $x_k$ the pair is
$(Y_k,F+(1-\gamma)C_0;x_k)$, whose minimal resolution $C_0-F_1-\cdots-F_{k-1}-F$ has log discrepancies $a_{F_j}=\frac{k-j}{k}\gamma>0$, so it is plt there.

We now prove the ampleness of $L_k$ for $k\gg 0$. Fix $\kappa>0$ with $\kappa L-E$ ample. Then $L_k^2=L^2-\tfrac{\gamma^2}{k}$, $L_k\cdot F=\tfrac{\gamma}{k}>0$ and $L_k\cdot\widehat{E}=L\cdot E-\gamma>0$.
Consequently, if $T\neq\widehat{E},F$ is an irreducible curve on $Y_k$, then $$k\,F\cdot T<(\sigma_k)^*E\cdot T=E\cdot(\sigma_k)_*T\le\kappa\,L\cdot(\sigma_k)_*T,$$ and therefore
\[
L_k\cdot T=L\cdot(\sigma_k)_*T-\gamma\,F\cdot T\ge\Big(1-\frac{\gamma\kappa}{k}\Big)L\cdot(\sigma_k)_*T>0
\]
for $k>\gamma\kappa$. Thus, for $k>\max\{\gamma\kappa,\gamma^2/L^2\}$ the divisor $L_k$ is ample by the
Nakai--Moishezon criterion. We apply Proposition \ref{prop:two-divisors} to the morphism $Y_k'\to X$ for the pair $(Y_k',\widehat{E}+F+\Delta_k)$. Therefore, the same proposition gives the stated toric degeneration.
\end{proof}

The proof of Theorem~\ref{thm:bigM} also applies to some Gorenstein del Pezzo surfaces. The following corollary uses the same ideas as the previous theorem. 

\begin{corollary}\label{cor:gorenstein-big}
Let $X$ be a Gorenstein del Pezzo surface of degree $d=K_X^2$ with at most $A_n$ singularities. Suppose that $X$ contains an $A_n$ point $p$ satisfying one of the following conditions:
\begin{enumerate}
    \item $d\geq 3$;
    \item $d=2$ and $n\geq 2$; or
    \item $d=1$ and $n\geq 4$.
\end{enumerate}
Then $X$ admits a $\qq$-Gorenstein toric degeneration.
\end{corollary}
\begin{proof}
Let $\mu:Y\to X$ be the extraction of the $i$-th curve $E$ of the minimal resolution of $p$, where $i=1$ if $d\geq 2$
and $i=2$ for $d=1$.
Let $B\in|-K_X|$ be a general member through $p$ and $C=\mu_*^{-1}B$. By the proof of Theorem \ref{thm:gorenstein-cluster}, $B$ is a $1$-complement with a node at $p$. Indeed, for $d=1$ the point $p$ corresponds to a fiber of type $\mathrm{I}_{n+1}$ in the induced elliptic fibration. Since $\mu$ is crepant and $\mu^*B=C+E$, it follows that $K_Y+E+C\sim 0$ and that $C^2=d-\frac{n+1}{i(n+1-i)}>0$. Consequently, $C$ is a big divisor. 

Suppose that $i=1$. Since the divisor $-(K_Y+\epsilon E)=\mu^*(-K_X)-\epsilon E$ is ample for $0<\epsilon\ll 1$, it follows that $Y$ is Fano type. Moreover, $E$ meets $C$ at two points $p_0$ and $p_1$, where $p_0$ is smooth and $p_1$ is of type $A_{n-1}$, where $(E\cdot C)_{p_0}=1$ and $(E\cdot C)_{p_1}=\frac{1}{n}$. Therefore, the proof of Theorem~\ref{thm:bigM} applies verbatim for $q=n$.

Suppose that $i=2$ and let $p_0\in E\cap C$ be the $A_1$ point of $Y$. Since $C$ is irreducible and $C^2>0$, it follows that $C$ is nef. As in the proof of Theorem~\ref{thm:bigM}, we obtain an ample divisor
$L=C-\epsilon G$.  Since $C\cdot E=\frac{1}{2}+\frac{1}{n-1}$, we obtain that $\frac{1}{2}<L\cdot E<1$. Thus, making the second extraction at a general smooth point of $E$ gives $L_k\cdot\widehat{E}=L\cdot E-1<0$. We therefore perform the extraction over $p_0$.

Let $\tau:\widetilde{Y}\to Y$ be the blow-up of $p_0$ with exceptional curve $D$. For $k\gg 0$, we perform $k$ successive blow-ups as in the proof of Theorem~\ref{thm:bigM}, starting at $\widetilde E\cap D$. By contracting $D$ together with the first $k-1$ exceptional curves, we obtain a morphism $\sigma_k:Y_k\to Y$ extracting only the last exceptional curve $F$. 
Since $\tau^*E=\widetilde E+\frac{1}{2}D$, it follows that $\sigma_k^*E=\widehat{E}+(k+\frac{1}{2})F$ and $L_k=\sigma_k^*L-\frac{1}{2}F$. Since $\widehat{E}\cdot F=1$, we obtain $L_k\cdot\widehat E=L\cdot E-\frac{1}{2}>0$. As in Theorem~\ref{thm:bigM}, we obtain $L_k^2>0$ and $L_k\cdot T>0$ for every irreducible curve $T\neq\widehat{E}$ and $k\gg 0$.
Thus, $L_k$ is ample and consequently, Proposition \ref{prop:two-divisors} gives the asserted toric degeneration.
\end{proof}

\subsection{Toric degenerations via Gr\"obner degenerations}\label{subsec:toricdeg-gor}

In this subsection, we study toric degenerations of Gorenstein del Pezzo surfaces. We use weighted Gr\"obner degenerations of curvilinear blow-ups~\cite[Theorem 15.17]{Eis95}. Using these weighted blow-ups, we construct toric degenerations of Gorenstein del Pezzo surfaces of low degree. 

A {\em curvilinear} subscheme is a subscheme in $\mathbb{A}^2_{u,v}$ locally defined by $(u^m,v)$. A curvilinear blow-up is the blow-up of a curvilinear scheme. It is indeed a special version of a weighted blow-up.

\begin{lemma}\label{lem:curvilinear-toric-deg}
Let $X$ be a projective toric surface with a toric chart $U\subset X$ and quotient map
\[
 \pi\colon\mathbb{A}^2_{u,v}\to U\cong\mathbb{A}^2_{u,v}/\mu_r(1,-1).
\]
Let $Z\subset U\cap X^{\rm sm}$ be a zero-dimensional closed subscheme. Suppose that $\pi^{-1}(Z)$ is contained in the graph $v=f(u)$ for some polynomial $f\in\cc[u]$. Then $\operatorname{Bl}_ZX$ admits a $\qq$-Gorenstein toric degeneration.
\end{lemma}

\begin{proof}
The result is trivial if $Z=\emptyset$. Set $\widetilde{Z}=\pi^{-1}(Z)$. Since $\widetilde{Z}$ is contained in the graph of $f$, we have $v-f(u)\in I_{\widetilde{Z}}$.
As $\cc[u,v]/(v-f(u))\cong \cc[u]$ via $v\mapsto f(u)$, it follows that the ideal $I_{\widetilde Z}/(v-f(u))$ is principal, generated by some monic polynomial $P(u)$. Hence, $$I_{\widetilde Z}=(v-f(u),P(u))$$ with $\deg P=\operatorname{length}(\widetilde{Z})$. Since $(v-f-gP,P)=(v-f,P)$ for any $g\in \cc[u]$, we assume $\deg(f)<m=\deg(P)$. 
The weighted Gr\"obner family with weights $(1,m)$ is defined by $(G,H)$, where
\[
 G=v-t^mf(u/t),\qquad H=t^mP(u/t).
\]
We blow up this ideal in $\mathbb{A}^2\times\mathbb{A}^1$ and denote the blow-up by $\widetilde{\mathcal{X}}$. For $t\neq 0$, the center of the blow-up is the image of $\widetilde Z$ under $(u,v)\mapsto(tu,t^mv)$. Moreover, at $t=0$ the center of the blow-up is defined by $(v,u^m)$. The blow-up is covered by the charts $\{H=QG\}$\ and $\{G=RH\}$.
The second chart is isomorphic to $\mathbb{A}^3$, while the first is the hypersurface $\{H(u,t)=QG\}\subset\mathbb{A}^4$.
Since $\deg(f)<m$, the equation $H-QG$ is monic in $u$. It follows that its coordinate ring is torsion-free over $\cc[t]$. Hence $\widetilde{\mathcal{X}}\to\mathbb{A}^1_t$ is flat.
Moreover, the charts are Gorenstein, and their singular loci have codimension at least two, so $\widetilde{\mathcal{X}}$ is normal and Gorenstein.

The construction is $\mu_r$-equivariant, and the action is free in codimension one on every fiber. Hence the quotient $\widetilde{\mathcal{X}}/\mu_r$ is $\qq$-Gorenstein. We glue this quotient with $(X\times\mathbb A^1)\setminus\mathcal{Z}$ along their common open subset, where $\mathcal{Z}$ is the image of $\{G=H=0\}$ in $X\times\mathbb A^1$. This leads to a projective family $\mathcal{X}\to\mathbb{A}^1$.
For $t\neq 0$, the blow-up center is the image of $\widetilde{Z}$ under $(u,v)\to(tu,t^mv)$, thus $\mathcal{X}_t\cong\operatorname{Bl}_Z X$. For $t=0$, the center is defined by $(v,u^m)$, which is torus invariant. Hence the central fiber $\mathcal{X}_0$ is a toric surface.
\end{proof}

\begin{theorem}\label{thm:Gor-cluster-toric-degeneration}
Let $X$ be a normal Gorenstein del Pezzo surface of cluster type. Then $X$ admits a $\qq$-Gorenstein toric degeneration.
\end{theorem}
\begin{proof}
Let $d=K_X^2$ be the degree of $X$. By Corollary \ref{cor:gorenstein-big}, we assume that $X$ is smooth, that $d=2$ with only $A_1$ points, or that $d=1$ with only $A_n$ points with $n\leq 3$.
We run a $K_X$-MMP on $X$. By \cite[Lemma 2.12 and Corollary 2.15]{CP21}, we obtain a minimal surface $\sigma\colon X\to W$ and the MMP is the weighted blow up of distinct smooth points $p_1,\ldots,p_s\in W^{\rm sm}$, with weights $(1,m_i)$ in local coordinates $(u_i,v_i)$ at $p_i$. This is equivalent to saying $X\cong\operatorname{Bl}_Z W$, where $Z$ is defined at $p_i$ by the ideal $(u_i^{m_i},v_i)$. In particular, we have $K_W^2=d+\sum_i m_i$.

Let $E_i$ be the exceptional curve over $p_i$ and $C\subset W$ be an irreducible curve with strict transform $\hat{C}\subset X$. We then write $\sigma^*C=\widehat{C}+\sum_i a_iE_i$. Since $a_i$ is the weighted multiplicity of $C$ at $p_i$, it follows that $a_i\geq\operatorname{length}_{p_i}(Z\cap C)$.
Since $K_X=\sigma^*K_W+\sum_i m_iE_i$ and $E_i^2=-1/m_i$, we then observe that
\begin{equation}\label{eq:len-bound}
-K_X\cdot \widehat{C}\leq -K_W\cdot C-\operatorname{length}(Z\cap C).
\end{equation}
Since every singularity of $W$ remains on $X$, then Theorem~\ref{thm:gorenstein-noncluster} gives
\[
\sum_{A_n\in R(W)}(n+1)\leq
\sum_{A_n\in R(X)}(n+1)\leq 12-d.
\]
Consequently, by \cite[\S 69]{K05} and
\cite[\S 24, Table~2]{Kol09}, the possible minimal models $W$ are the degree two surfaces with $R(W)\in\{2A_3,2A_3+A_1\}$ listed in \cite[\S 69]{K05}. Moreover, the toric surfaces $\widetilde{W}/G$ satisfy
\[
\begin{aligned}
(\widetilde W,G)\in \{(\mathbb{P}^2,1),\ (\mathbb{P}^1\times\mathbb{P}^1,1),\
(\mathbb{P}(1,1,2),1),\ (\mathbb{P}(1,2,3),1), \ (\mathbb{P}^1\times\mathbb{P}^1,\mu_2),\ (\mathbb{P}(1,1,2),\mu_2),\ (\mathbb{P}^2,\mu_3)\}.
\end{aligned}
\]
We first address the toric minimal surfaces. Write $\pi\colon\widetilde{W}\to W$ for the quasi-étale quotient map and set $\widetilde{Z}=\pi^{-1}(Z)$. By Lemma~\ref{lem:curvilinear-toric-deg}, it suffices to find an affine toric chart $\mathbb{A}^2_{u,v}\subset\widetilde{W}$ containing $\widetilde{Z}$ such that every line $\{u=c\}$ intersects $\widetilde{Z}$ in length at most one. Indeed, this implies that the map $\cc[u]\to\oo_{\widetilde Z}(\widetilde Z)$ is surjective and therefore, $\widetilde{Z}$ is contained in a graph $v=f(u)$.

Suppose first that $G=1$. On $\pp^2$, we choose an affine chart
containing $Z$ with coordinates $(u,v)$. Since $Z$ is curvilinear, each point non reduced component of $Z$ determines a unique tangent vector. Thus, for a general choice of $u$, the lines $\{u=c\}$ avoid these tangent directions and contain at most one point of $Z$. Hence each such line meets $Z$ in length at most one.
On $\mathbb{P}^1\times\mathbb{P}^1$, we choose a product chart containing $Z$ and take a ruling coordinate $u$. On $\mathbb{P}(1,1,2)_{x,y,z}$, we choose $y$ nonzero on the support of $Z$ and use $(u,v)=(x/y,z/y^2)$.
On $\mathbb{P}(1,2,3)_{x,y,z}$, the curve $\{x=0\}$ has intersection one with $-K_W$, so $Z$ lies in the chart $(u,v)=(y/x^2,z/x^3)$. In these three cases, it follows that $\overline{\{u=c\}}\cdot (-K_W)=2$. By \eqref{eq:len-bound}, it then follows that $\operatorname{length}(Z\cap \overline{\{u=c\}})\leq 1$. Consequently, by Lemma~\ref{lem:curvilinear-toric-deg}, it follows that $X$ admits a $\qq$-Gorenstein toric degeneration.

Suppose that $G=\mu_2$ and choose a standard affine toric chart $\mathbb{A}^2_{u,v}\subset\widetilde W$. The images of its complement and of $\{u=0\}$ are unions of curves of anticanonical degree one, so \eqref{eq:len-bound} gives $\widetilde{Z}\subset\{u\neq0\}$. 
For $c\neq0$, the restriction of $\pi$ to the line $\{u=c\}$ is an isomorphism onto its image, and the closure of this image in $W$ has anticanonical degree two. The inequality \eqref{eq:len-bound} gives $\operatorname{length}(\widetilde{Z}\cap\{u=c\})\leq1$. Hence Lemma \ref{lem:curvilinear-toric-deg} gives a toric degeneration of $X$.

Suppose that $G=\mu_3$. Then $d=1$ and $\operatorname{length}(Z)=2$. On $\mathbb{P}^2_{x,y,z}$, take $(u,v)=(x/z,y/z)$. Since the images of the coordinate lines have intersection one with $-K_W$, the inequality \eqref{eq:len-bound} gives $\widetilde{Z}\subset\{uv\neq 0\}\subset\mathbb{A}^2$. 
If $Z$ is supported at one point, since $u^3$ and $v^3$
form local parameters on the quotient torus, after possibly
exchanging $u$ and $v$, every line $\{u=c\}$ intersects $\widetilde{Z}$ in length at most one. Thus Lemma \ref{lem:curvilinear-toric-deg} applies. 

If $Z=\{p,q\}$, the same argument applies unless $u^3(p)=u^3(q)$ and $v^3(p)=v^3(q)$. We rule out this possibility. Indeed, in this remaining case, since $\pi$ is quasi-étale, we have $\pi^*(-K_W)=-K_{\mathbb{P}^2}$. The inverse images under $\pi$ of the anticanonical members on $W$ are therefore defined by the $\mu_3$ invariant cubics $x^3+b y^3+c z^3+\lambda xyz=0$.
On $z=1$, the conditions that a member passes through $p,q$ gives $au^3(p)+bv^3(p)+c+\lambda(uv)(p)=0$ and $au^3(q)+bv^3(q)+c+\lambda(uv)(q)=0$.

Subtracting the two equations gives $\lambda=0$. Thus the inverse images of the elements in $|-K_W|$ through $p,q$ form the pencil
\[
 ax^3+by^3+cz^3=0,\qquad
 au^3(p)+bv^3(p)+c=0.
\]
For a smooth member it follows that $abc\neq0$. After choosing cubic roots of the coefficients $(a,b,c)$, the automorphism
\[
 [x:y:z]\longmapsto[a^{1/3}x:b^{1/3}y:c^{1/3}z]
\]
maps this member onto the Fermat cubic $\{x^3+y^3+z^3=0\}$. Since both this automorphism and the $\mu_3$-action are diagonal, they commute. Consequently, the map induces an isomorphism between the corresponding curves after the quotient. Hence every smooth quotient is isomorphic to $\{x^3+y^3+z^3=0\}/\mu_3\subset \pp^2/\mu_3$.

A general quotient curve is smooth at $p,q$, so the restriction of $\sigma$ to its strict transform is an isomorphism onto that curve. Thus the general members of $|-K_X|$ are all isomorphic to this fixed quotient curve. This implies the associated $j$-function of the elliptic fibration $Y\to \pp^1$ obtained by resolving the base point of $|-K_X|$
is constant. As in Theorem \ref{thm:gorenstein-noncluster} excludes fibers of type $\mathrm{I}_n$. Since $X$ has only $A_n$ singularities, the remaining singular fiber types are $\mathrm{II}$, $\mathrm{III}$ and $\mathrm{IV}$. Thus, the anticanonical model of $X$ as in \eqref{eq:gorenstein-weierstrass} satisfies $a_4b_6\equiv 0$, which leads to a contradiction by Theorem \ref{thm:gorenstein-noncluster}.

Finally, it remains to consider the degree two minimal surfaces $W$ with $R(W)\in\{2A_3,2A_3+A_1\}$. Their $A_3$ points remain on $X$, so $d=1$ and $\sum_i m_i=1$. Consequently, $X=\operatorname{Bl}_p W$ for a smooth point $p\in W$. We degenerate $W$ and the center simultaneously to a toric surface. By \cite[Table 3, cases $10^\circ$ and $13^\circ$]{CP21}, after a change of coordinates we denote such $W$ as hypersurfaces
\[
 W=\{wxy=z^4+\lambda wz^2+w^2\}\subset\mathbb{P}(1,1,1,2)_{x,y,z,w}
\]
for some $\lambda\in\cc$. The reduced components of $\{x=0\}$ and the curve $\{w=z=0\}$ have intersection equals to one with $(-K_W)$, so \eqref{eq:len-bound} gives $x(p)w(p)\neq 0$. Consider the family
\[
 \mathcal W=\{wxy=z^4+\lambda t^6wz^2+t^{12}w^2\}
 \subset\mathbb{P}(1,1,1,2)\times\mathbb{A}^1_t.
\]
For $t\neq0$, the map $(x,y,z,w)\mapsto(x,t^{16}y,t^5z,t^4w)$ identifies $W$ with $\mathcal{W}_t$ for $t\neq 0$. 
Since the equation is monic in $z$, it follows that the family $\mathcal{W}\to\mathbb{A}^1_t$ is flat. Its central fiber $\mathcal W_0=\{wxy=z^4\}$ is a normal toric surface. Consequently, the ambient threefold $\mathcal{W}$ is normal, and it is $\qq$-Gorenstein because $K_{\mathcal W}=\mathcal O_{\mathcal W}(-1)$ by adjunction.
In the chart $x=1$ we write
\[
 w=u^4,\qquad z=uv,\qquad \text{and} \qquad y=v^4+\lambda t^6u^2v^2+t^{12}u^4,
\]
which identifies this chart with $(\mathbb{A}^2_{u,v}/\mu_4(1,-1))\times\mathbb{A}^1_t$. Let $(a,b)\in\mathbb{A}^2_{u,v}$ be a preimage of $p\in W=\mathcal{W}_1$ under the quotient map. This gives $a^4=w(p)$, $ab=z(p)$ and $b^4+\lambda a^2b^2+a^4=y(p)$. Since $w(p)\neq 0$, we have $a\neq 0$. The isomorphism $W\cong\mathcal W_t$ sends $p$ to the image of $(ta,t^4b)$, and for $t\neq 0$ the preimage of this point in $\mathbb{A}^2_{u,v}$ is cut out by the ideal
\[
 \bigl(v-tba^{-3}u^3,u^4-t^4a^4\bigr).
\]
We blow up this ideal in $\mathbb{A}^2_{u,v}\times\mathbb{A}^1_t$ and take the quotient by $\mu_4$. As in the proof of Lemma \ref{lem:curvilinear-toric-deg}, gluing with the complement of the image of the center in $\mathcal{W}$ gives a projective flat $\qq$-Gorenstein family whose nonzero fibers are isomorphic to $X$. At $t=0$, the ideal is $(v,u^4)$, which is torus invariant. Hence the central fiber is toric.
\end{proof}

\begin{corollary}\label{cor:noncluster-toricdegeneration}
Let $X$ be a Gorenstein del Pezzo surface as in Theorem~\ref{thm:gorenstein-noncluster}.(3). Then $X$ admits a $\qq$-Gorenstein toric degeneration.
\end{corollary}
\begin{proof}
Recall that in this case $K_X^2=1$ and $X$ has a Weierstrass model defined as a hypersurface 
\[
\{w^2=z^3+a_4(x,y)z+b_6(x,y)\}\subseteq\pp(1,1,2,3) 
\]
such that $a_4b_6\equiv 0$. If $a_4=0$, a root of $b_6$ of multiplicity $m$ gives the local equation $w^2=z^3+u^m$. Since $X$ has only $A_n$ singularities it follows that $m\leq 2$ and each double root provides an $A_2$ singularity. If $b_6=0$, the local analytic equation $w^2=z^3+u^mz$ forces every root of $a_4$ to be of multiplicity one. Hence $X$ contains only $A_1$ singularities. Thus, $R(X)=kA_2$ with $0\leq k\leq 3$ for the first case or $R(X)=4A_1$ for the second one. 

Then, by keeping the notation of Theorem~\ref{thm:Gor-cluster-toric-degeneration}, it suffices to consider the minimal surface $W=\pp^2/\mu_3$. Following the proof of the previous theorem, we are only left with the situation where $Z=\{p,q\}$ and where the affine coordinate chart $(u,v)=(x/z,y/z)$ satisfy $u^3(p)=u^3(q)$ and $v^3(p)=v^3(q)$. We introduce a change of coordinates $(u',v')$ such that we find $f\in \cc[u']$ such that $\widetilde{Z}\subset \{v'=f(u')\}$.
The change of coordinates $(u,v)\mapsto(u'=u-\lambda v^2,v)$ is $\mu_3$-equivariant and moreover, the function $u-\lambda v^2$ separates the six points in $\pi^{-1}(p)\cup \pi^{-1}(q)$ for a general $\lambda\in\cc^*$.
By interpolation there exists a unique polynomial $f\in\cc[u']$ of degree at most five such that $f(u'(\xi))=v(\xi)$ for every $\xi\in\widetilde Z$. Thus,
\[
I_{\widetilde Z}=(v-f(u'),P(u')),\qquad
P(u')=\prod_{\xi\in\widetilde Z}(u'-u'(\xi)).
\]
By homogenizing the change of coordinates, we identify $\pp^2\cong\{xz=\lambda y^2+w\}\subset\pp(1,1,1,2)_{x,y,z,w}$ where $\mu_3$ acts with weights $(1,-1,0,1)$. On the chart $z=1$, we have $(w,y)=(u',v)$. 

We now degenerate $\pp^2$ and the center $\widetilde{Z}$ simultaneously. Indeed, we consider the flat family over $\mathbb{A}^1$ given by
\[
\mathcal{W}=\{xz=\lambda y^2+t^{11}w\}
\subset\pp(1,1,1,2)\times\mathbb{A}^1_t.
\]
The $\mu_3$-equivariant map $(x,y,z,w)\mapsto(t^{12}x,t^6y,z,tw)$ identifies $\pp^2\cong\mathcal W_1$ with $\mathcal W_t$ for $t\neq 0$. Its central fiber $\mathcal W_0=\{xz=\lambda y^2\}$ is a toric surface. On the chart $z=1$, we have $x=\lambda y^2+t^{11}w$, which identifies the chart with $\mathbb{A}^2_{w,y}\times\mathbb{A}^1_t$. Since the isomorphism $\mathcal{W}_1\cong\mathcal{W}_t$ maps $(w,y)$ to $(tw,t^6y)$, then the image of $\widetilde{Z}$ is determined by the ideal $\mathcal{I}=(y-t^6f(w/t),t^6P(w/t))$. We blow up $\mathcal{I}$ in $\mathbb{A}^2_{w,y}\times\mathbb{A}^1_t$ and take the quotient by $\mu_3$. As in Lemma~\ref{lem:curvilinear-toric-deg}, we obtain a $\qq$-Gorenstein deformation $\mathcal{X}\to\mathbb{A}^1$ such that $\mathcal{X}_t\cong X$ for $t\neq 0$. Since $\mathcal{W}_0$ is toric and $\mathcal{I}_0=(y,w^6)$ is a monomial ideal, it follows that $\mathcal X_0$ is a toric surface.
\end{proof}

\subsection{Non-Gorenstein del Pezzo surfaces with no toric degeneration}\label{subsec:toric-degree-one}
In this subsection, we fully classify non-Gorenstein del Pezzo surfaces which fail to admit a toric degeneration.

By Proposition~\ref{prop:nonbigM}, it remains to consider non-Gorenstein del Pezzo surfaces of degree one with a unique non-Gorenstein point of type $\frac{1}{4}(1,1)$. We first describe the surfaces that are not of cluster type. We then use the fibration $\pi\colon S\to\pp^1$ of Setting~\ref{set:conic} to construct isotrivial toric degenerations when $\min\{b_0,b_\infty\}\leq 2$. We use the criterion of Theorem~\ref{thm:clusterMnotbig} and the classification of klt del Pezzo surfaces of index two in~\cite{Na07}.

\begin{theorem}\label{thm:nonGor-nontoricdeg}
Let $X$ be a del Pezzo surface with $K_X^2=1$, with exactly one singularity of type $\frac{1}{4}(1,1)$ and at most $A_n$ singularities elsewhere.
For a nonzero homogeneous quartic $F_4\in \cc[x,y]_4$, set
\[
X_{F_4}:=\bigl\{w^2=xy\bigl(z^2-F_4(x,y)\bigr)\bigr\}
\subset \pp(1,1,2,3).
\]
Then the following statements hold.
\begin{enumerate}[label=\textup{(\roman*)},ref=\thetheorem(\roman*)]
\item \label{prop:noncluster-quartic} $X$ is not of cluster type if and only if $X\cong X_{F_4}$ for some $F_4$.
\item \label{item:nonGor-nontoricdeg} $X$ does not admit a toric degeneration if and only if $X\cong X_{F_4}$ for some $F_4$.
\end{enumerate}
\end{theorem}

\begin{proof}[Proof of Theorem~\ref{thm:nonGor-nontoricdeg}.(i)]
By \cite[Proposition 7.20]{Na07}, the surface
$X=X_{F_4}$ has type $[1;2,2]_0$ following the notation of \cite[Table 6]{Na07}. Hence, it admits an equation $w_0^2=f_3(x,y)w_0+f_4(x,y)z+xyz^2$ in $\pp(1,1,2,3)$,
where $\deg f_i=i$. The change of coordinates $w=w_0-\frac{1}{2}f_3$ gives
\begin{equation}\label{eq:ncluster_transform}
w^2=xyz^2+q_4(x,y)z+q_6(x,y),
\qquad q_4=f_4,\quad q_6=\frac{1}{4}f_3^2.
\end{equation}
Let $\mu\colon Y\to X$ resolve only $p=[0:0:1:0]$, with exceptional $(-4)$-curve $E$. The construction in
\cite[Lemma~7.7 and Proposition~7.20]{Na07} identifies the associated fibration $\pi_Y\colon Y\to\mathbb P^1$ with the resolution of the projection
$X\dashrightarrow\pp^1$, $[x:y:z:w]\mapsto [x:y]$. The restriction $\pi_Y|_E$ is the double cover
$[u:v]\mapsto[u^2:v^2]$ with branch points $0,\infty$.
Moreover,  pick $D\in|-K_X|$ general, with strict transform $F$. Since $F\cdot E=2$ and $E^2=-4$, we have
$\mu^*D=F+\frac12E$. Together with
$\mu^*K_X=K_Y+\frac{1}{2}E$, this gives
$F+K_Y+E=\mu^*(D+K_X)\sim 0$, and consequently $F\sim -(K_Y+E)$. 
By Theorem \ref{thm:clusterMnotbig} , $X$ is not cluster
type precisely when both branch fibers $\pi_Y^*0,\pi_Y^*\infty$ are double. 

Suppose that $X$ is not cluster type. On the chart $y=1$, the fiber $\pi_Y^*0$ has equation $w^2=q_4(0,1)z+q_6(0,1)$. This fiber has multiplicity two precisely when both coefficients $q_4(0,1),q_6(0,1)$ vanish.
The same calculation over $\infty$ gives $xy\mid q_4$ and $xy\mid q_6$.
Write $q_4=xyh_2$ and $q_6=xyh_4$. Thus, the change of coordinates $z'=z+\frac{1}{2}h_2$ transforms \eqref{eq:ncluster_transform} into $$w^2=xy\bigl((z')^2-F_4(x,y)\bigr), \qquad F_4=\frac{1}{4}h_2^2-h_4.$$ Since $X$ is assumed to be normal, then it follows that $F_4\ne0$.

Conversely, suppose that $X$ has the stated quartic equation. Resolving the projection $[x:y:z:w]\mapsto [x:y]$ gives the same fibration induced by $|-K_Y-E|$, with branch points $0,\infty$ when restricted to the exceptional divisor $E$.
On $y=1$, its fiber over $0$ is defined by $x=w^2=0$. Thus, its support is irreducible and with multiplicity $2$. Since the only $\mu$-exceptional curve is the horizontal curve $E$, resolving $p$ introduces no additional fiber component.
Applying the same argument over $\infty$, we obtain $\pi_Y^*(0)=2C_0$ and $\pi_Y^*(\infty)=2C_\infty$ where $C_0,C_\infty$ are the strict transforms of $\{x=w=0\}$ and $\{y=w=0\}$, respectively.
Consequently, Theorem \ref{thm:clusterMnotbig} shows that $X$ is not cluster type.
\end{proof}

Put $P=\frac{1}{4}(1,1)$. For a non-cluster surface $X$ as above, let $\mathcal N_{R(X)}$ denote the moduli locus of non-cluster surfaces $X'$ with $R(X')=R(X)$. By Theorem~\ref{prop:noncluster-quartic}, write
\[
F_4=\gamma x^a y^b\prod_{i=1}^{s}(x-\lambda_i y)^{m_i},
\qquad a,b\in\{0,1\},\qquad a+b+\sum_i m_i=4,
\]
where $\gamma\ne0$ and the $\lambda_i\in\mathbb C^*$ are distinct.
For fixed $a,b$ and multiplicities $m_i$, the tuple of roots form an irreducible open subset of $(\cc^*)^s$. Thus $\mathcal N_{R(X)}$ is irreducible with dimension
$$\dim\mathcal N_{R(X)}=s-1=7-\sum_{p\in  X^{\rm sing}}\mu_p.$$

Here $\sum_{p\in  X^{\rm sing}}\mu_p=\sum_j n_j$ for $R(X)=P+\sum_j A_{n_j}$.
The numbers $b_0,b_\infty$ count the components of the corresponding fibers on the minimal resolution. They satisfy $(b_0,b_\infty)=(3+a,3+b)$.
In Table \ref{tab:noncluster-baskets}, the parameters $\lambda,\mu,\nu$ belong to $\mathbb C\setminus\{0,1\}$ and are pairwise distinct. Each row parametrizes the entire corresponding non-cluster locus in the corresponding singularity basket moduli space. Each zero-dimensional row consists of a single isomorphism class.

\begin{table}[htbp]
\centering
\small
\renewcommand{\arraystretch}{1.5}
\setlength{\aboverulesep}{0pt}
\setlength{\belowrulesep}{0pt}
\begin{tabular}{|l|l|c|c|}
\toprule
$R(X)$ & $F_4(x,y)$
& $(b_0,b_\infty)$ & $\dim\mathcal N_{R(X)}$ \\
\midrule
$P+4A_1$
& $(x-y)(x-\lambda y)(x-\mu y)(x-\nu y)$ & $(3,3)$ & $3$ \\
\midrule[\cmidrulewidth]
$P+5A_1$
& $(x-y)^2(x-\lambda y)(x-\mu y)$ & $(3,3)$ & $2$ \\
\midrule[\cmidrulewidth]
$P+6A_1$
& $(x-y)^2(x-\lambda y)^2$ & $(3,3)$ & $1$ \\
\midrule[\cmidrulewidth]
$P+A_2+4A_1$
& $(x-y)^3(x-\lambda y)$ & $(3,3)$ & $1$ \\
\midrule[\cmidrulewidth]
$P+A_3+4A_1$
& $(x-y)^4$ & $(3,3)$ & $0$ \\
\midrule[\cmidrulewidth]
$P+A_3+2A_1$
& $x(x-y)(x-\lambda y)(x-\mu y)$ & $(4,3)$ & $2$ \\
\midrule[\cmidrulewidth]
$P+A_3+3A_1$
& $x(x-y)^2(x-\lambda y)$ & $(4,3)$ & $1$ \\
\midrule[\cmidrulewidth]
$P+A_3+A_2+2A_1$
& $x(x-y)^3$ & $(4,3)$ & $0$ \\
\midrule[\cmidrulewidth]
$P+2A_3$
& $xy(x-y)(x-\lambda y)$ & $(4,4)$ & $1$ \\
\midrule[\cmidrulewidth]
$P+2A_3+A_1$
& $xy(x-y)^2$ & $(4,4)$ & $0$ \\
\bottomrule
\end{tabular}
\captionsetup{justification=centering,singlelinecheck=false}
\caption[Non-cluster degree-one del Pezzo surfaces]{Non-cluster degree-one del Pezzo surfaces\\[0.35em]
\mbox{$X_{F_4}=\{w^2=xy(z^2-F_4)\}\subseteq \mathbb P(1,1,2,3)$.}}
\label{tab:noncluster-baskets}
\end{table}

We next construct the toric degeneration needed for part~\textup{(ii)} of Theorem~\ref{thm:nonGor-nontoricdeg}.

\begin{proposition}\label{prop:nobig-toricdeg}
Let $X$ be a del Pezzo surface with $K_X^2=1$ and at most a unique non-Gorenstein point $\frac{1}{4}(1,1)$ and at most $A_n$ singularities elsewhere. Let $S\to X$ be its minimal resolution and $\pi:S\to \pp^1$ the associated $\pp^1$-fibration as in Setting~\ref{set:conic}. If $\min\{b_0,b_\infty\}\le 2$, then $X$ admits a $\qq$-Gorenstein toric degeneration.
\end{proposition}

\begin{proof}
Without loss of generality assume that $b_\infty\leq 2$. Each reduced and reducible fiber of $\pi\colon S\to \pp^1$ is a chain of curves rational curves with self-intersections $$(-1)-(-2)-\cdots-(-2)-(-1)$$ where the chain of $(-2)$s may be empty. We perform a $K_S$-MMP such that in each of such fibers, we contract one ending $(-1)$ curve and contract the neighboring ones successively. 
If $b_0\geq3$, first contract the unique $(-1)$-component, and repeat until two $(-1)$-components remain, as in Lemma~\ref{lem:fibers}. We then contract either $(-1)$. 

This produces a birational morphism $\rho\colon S\to\mathbb F_e$. Let $\Delta_0$ be the negative section if $e>0$, and a section of self-intersection zero if $e=0$. Write $\bar{E}=\rho_*E$ and let $f$ be a fiber. Each contracted $(-1)$-curve is vertical. Let $\sigma_i\colon S\to S_i$ denote the contraction of the $i$-th vertical $(-1)$-curve $D_i$, and let $E_i=(\sigma_i)_*E$. Then, $E_i\cdot D_i=1$ because 
\[
K_S+E+F\sim 0 \qquad \text{and} \qquad K_S+E+F=\sigma_i^*(K_{S_i}+E_i+F_i),
\]
 where $F_i$ is the general fiber of the associated fibration $\pi_i\colon S_i\to\pp^1$. 
This implies that $\bar{E}$ is smooth and $K_{\mathbb{F}_e}+\bar{E}+f\sim 0$. Since $\bar{E}\sim2\Delta_0+(e+1)f$ and $\bar{E}\cdot\Delta_0=1-e\geq0$, we derive that $e\in\{0,1\}$ and $\bar{E}^2=4$. Since $E^2=-4$, the surface $S$ is obtained by eight successive point blow-ups on $\bar{E}$. Let $\Delta=\sum_i m_ip_i\subset\bar E$ be the corresponding effective divisor, viewed as a zero-dimensional subscheme of $\mathbb F_e$. 
Thus $\sum_i m_i=8$ and locally at $p_i$ its defining ideal is given by $(v,u^{m_i})$, where $\bar E=\{v=0\}$. 

If $b_0\leq 2$, we choose $e=0$ whenever possible. Let $\mathbb{F}_{e'}$ be the ruled surface obtained by contracting the other end of a reduced fiber with $m_i+1$ components. 
Both fiber contractions differ by $m_i$ elementary transformations, each of which changes the index of the Hirzebruch surface by one. Hence $e'\equiv e+m_i\pmod 2$. Since $e,e'\in\{0,1\}$, if some $m_i$ is odd, one choice must give $\mathbb F_0$. 
Therefore, if every choice gives $\mathbb F_1$, all $m_i$ are even. In particular, $b_0=b_\infty=1$, since a branch fiber with two components would change the parity.
If $b_0\in\{3,4\}$, the two choices after the preceding contractions differ by one elementary transformation, so we may choose $e=1$. In this case the center over $t=0$ is the ramification point of $\bar{E}\to\pp^1$ and has length $b_0-1$.

Suppose first that $b_0\leq 2$ and $e=0$. Then $\bar{E}$ is a section of the second ruling of $\mathbb{F}_0$. The fibers of this ruling through the points $p_i$ are distinct, and their total transforms are chains
\[
 G_i-D_{i,1}-\cdots-D_{i,m_i},
\]
where the end curves have self-intersection $(-1)$ and the inner curves have self-intersection (-2) curves. Moreover, only $D_{i,m_i}$ meets $E$. Contracting the curves $G_i,D_{i,1},\ldots,D_{i,m_i-1}$ for every $i$ gives $\mathbb{F}_4$, with negative section $E$. 
These contractions include every $\pi$-vertical $(-2)$-curve. Contracting $E$ therefore gives a morphism $X\to W=\pp(1,1,4)$ which is the weighted blow-up of distinct smooth points with weights $(1,m_i)$. Thus $X\cong\operatorname{Bl}_ZW$ for a curvilinear subscheme $Z\subset W^{\rm sm}$.

We choose weighted coordinates $(x,y,z)$ with $y$ nonzero on the support of $Z$, and use $(u,v)=(x/y,z/y^4)$ on the chart $\{y\neq 0\}$. The closure of $\{u=c\}$ is the curve $\{x-cy=0\}\subset W=\pp(1,1,4)$, which has weighted degree one. Hence, we obtain $(-K_W)\cdot\overline{\{u=c\}}=\frac{3}{2}$.
Since $-K_X$ is ample, then the inequality \eqref{eq:len-bound} implies that each such curve meets $Z$ in length at most one. Hence $\cc[u]\to\mathcal O_Z(Z)$ is surjective, so as in Theorem \ref{thm:Gor-cluster-toric-degeneration}, $Z$ is contained in a graph $v=f(u)$. Then, Lemma~\ref{lem:curvilinear-toric-deg} gives the required toric degeneration.

We may now assume that $e=1$. Let $C\subset X$ be the image of the strict transform of $\Delta_0\subset \mathbb{F}_1$. Denote its strict transform on $S$ by $\widehat{C}$. Suppose that $b_0=3$, and first perform only the two blow-ups over the fiber over $t=0$. In the notation of Lemma~\ref{lem:fibers}, the fiber is $C_1-C'-C_2$, with $C_1^2=C_2^2=-2$ and $(C')^2=-1$, and we label the curves so that $\widehat{C}$ meets $C_1$. Contracting $\widehat{C}$ makes $C_1$ a $(-1)$-curve. We then contract $C_1$, after which the images of $C'$ and $C_2$ have self-intersection zero and $-2$, respectively. Denote by $\sigma\colon\mathbb{F}_1\dashrightarrow W$ the resulting birational map. Since the strict transform of $\bar{E}$ meets $C'$ once and is disjoint from the contracted curves, we obtain $(W,\sigma_*\bar E)\cong(\mathbb{F}_2,\Delta_\infty)$, where $\Delta_\infty$ is a section of self-intersection two. The remaining six blow-ups are performed along $\Delta_\infty$. For $b_0=4$, the same argument applies verbatim. After the three blow-ups over $0$, contract $\widehat{C},C_1,C_2,C_3$ successively. The resulting pair is $(W,\sigma_*\bar E)\cong(\pp^2,L)$, where $L$ is a line. The remaining five blow-ups are performed along $L$.

Assume $b_0\leq2$ and some $m_i=2$. Since we choosed $e=1$, this implies $b_0=b_\infty=1$. We contract the negative section $\Delta_0\subset\mathbb F_1$ to a point $o\in\pp^2$. We keep the notation $\bar{E}$ for its image, which is a conic avoiding $o$, and the ruling becomes the pencil of lines through $o$. Here, the point $p_i$ is unramified for the double cover $\bar E\to\pp^1$ induced by this pencil. Hence, the tangent line at $p_i$ avoids $o$. Its strict transform on $S$ maps to a $(-1)$-curve in $X^{\rm sm}$ disjoint from $C$. Contracting this curve and $C$ gives a model $(\mathbb{F}_2,\Delta_\infty)$ as above.

The corresponding models let us identify $X$ into the Nakayama classification. Indeed, by \cite[Proposition 7.11.(1) and Proposition 7.12.(1)]{Na07}, we obtain
\[
 X=\operatorname{Bl}_ZW_a,\qquad
 W_a=\{zw=F_{a+4}(x,y)\}\subset\pp(1,1,a,4),
\]
where $a=1$ if $b_0=4$ and $a=2$ otherwise. The contracted curves are disjoint from the section or line given by the equation $\{z=0\}$. So the loci $Z\subset W_a^{\rm sm}\cap\{z\neq0\}$ is curvilinear of length $4/a$.

Let $\psi\colon\mathbb A^2_{u,v}\to\mathbb{A}^2_{u,v}/\mu_a(1,-1)\cong\{z\neq 0\}$. Since $\psi$ is étale of degree $a$ over $Z$, its scheme-theoretic inverse image satisfies $\operatorname{length}(\psi^{-1}(Z))=a\operatorname{length}(Z)=4$. Since $a\leq 2$, the $\mu_a$-action is trivial or $(u,v)\mapsto (-u,-v)$, so every linear change of coordinates is equivariant. As in Theorem \ref{thm:Gor-cluster-toric-degeneration}, general coordinates put the curvilinear scheme $\psi^{-1}(Z)$ in a graph $v=f(u)$. After a possible change of coordinates, we assume $F_{a+4}(0,1)\neq0$. We consider the $\qq$-Gorenstein family
\[
 \mathcal W_a=\{zw=F_{a+4}(t^3x,y)\}
 \subset\pp(1,1,a,4)\times\mathbb A^1_t.
\]
Its central fiber is normal and toric. For $t\neq0$, the map $[x:y:z:w]\mapsto[tx:t^4y:z:t^{4(a+4)}w]$ identifies $W_a$ with $\mathcal W_{a,t}$. On the quotient covers of the charts $\{z\neq0\}$, this map is $(u,v)\mapsto(tu,t^4v)$. The construction in the proof of Lemma \ref{lem:curvilinear-toric-deg} with $m=4$, gives a family $\mathcal X\to\mathbb A^1_t$ whose fiber over $t\neq0$ is the blow-up of $\mathcal W_{a,t}$ along the scheme-theoretic image of $Z$ under the identification above. Consequently, $\mathcal X_t\cong\operatorname{Bl}_Z W_a\cong X$ for every $t\neq0$. At $t=0$, the blow-up ideal in $\mathbb{A}^2_{u,v}$ is $(v,u^4)$ which is torus invariant. Hence $\mathcal{X}_0$ is a normal toric surface.

It remains to consider the cases $\Delta=4p_1+4p_2$ or $\Delta=8p$. For both cases it follows that $b_0=b_\infty=1$. Suppose first that $\Delta=4p_0+4p_1$. We contract $E$, $\widehat{C}$ and the two $A_3$ chains over the points $p_i$. By \cite[Proposition 7.11(2)]{Na07}, it follows that
\[
 W=\{w(xy-z^2)=z^4\}\subset\pp(1,1,1,2)_{x,y,z,w}.
\]
Let $q$ be the image of $\widehat{C}$. Since $p_0,p_1$ lie on distinct fibers and neither is a ramification point of $\bar E\to\pp^1$, we have $w(q)x(q)y(q)\neq0$. Moreover, $X\cong\operatorname{Bl}_qW$. As in the deformation of Theorem \ref{thm:Gor-cluster-toric-degeneration} (with $\lambda=1$ and $w^2$ omitted), we obtain the toric degeneration of $X$. 

Suppose now that $\Delta=8p$. Let $C_0$ be the strict transform of the ruling fiber through $p$, and let $C_1-\cdots-C_8$ the chain of curves over $p$. We contract $C_0,C_1,C_2,C_3$, followed by $C_8,C_7,C_6,C_5$. Denote the resulting contraction by $\rho'\colon S\to\mathbb F_1$.
Its restriction to $C_4$ is an isomorphism onto a fiber of $\mathbb F_1$. Set $p_0=\rho'(C_3\cap C_4)$ and $p_1=\rho'(C_4\cap C_5)$. The two chains are contracted to distinct points $p_0,p_1$ on this fiber. Reversing these contractions gives four successive blow-ups along the image of $E$ at each point, so the new center is $\Delta=4p_0+4p_1$. 
The construction of $W$ applies verbatim. Here $q=[1:c:0:0]$ lies on $L=\{w=z=0\}$, where $c\neq0$, and $X$ is obtained from $\operatorname{Bl}_qW$ by contracting the strict transform of $L$. Applying the same blow-up construction to $I=(u,v^4-s^{16}c)$ gives a projective flat $\qq$-Gorenstein family $\mathcal{X}\to\mathbb A^1$, with nonzero fibers $\operatorname{Bl}_qW$ and normal toric central fiber.
\end{proof}

\begin{proof}[Proof of Theorem~\ref{thm:nonGor-nontoricdeg}.{\rm (ii)}]
By Proposition~\ref{prop:noncluster-quartic} and Proposition~\ref{prop:nobig-toricdeg}, it follows that $X$ different from such hypersurface admits a toric degeneration. Conversely, for such hypersurface $X$, Theorem \ref{thm:clusterMnotbig} shows that $X$ is not cluster type. Indeed, let $F$ be a general fiber of $\pi_Y$ and set $B=\mu_*F$. Since the  boundary $E+F$ has two transverse intersection points it follows that $B$ is a $1$-complement of coregularity zero. Consequently, by Theorem \ref{thm:topo-char-cluster-type-surf} it follows that if $U=X\setminus \{p_1,\dots,p_k\}$ are the singularities off the complement then Theorem~\ref{thm:topo-char-cluster-type-surf} shows that $N=|\pi_1(U)|\geq 2$. Furthermore, by Lemma~\ref{lem:gorenstein-covering}, there exists a quasi-étale covering $Z\to X$ of degree $N$ that is étale on $B$.

Suppose $\mathcal{X}\to \mathbb{D}$ were an isotrivial $\qq$-Gorenstein toric  degeneration. By Remmert-Grauer extension theorem, see \cite[Theoréme 5.4]{Gro03}, we construct a $\qq$-Gorenstein degeneration of $Z$, $\mathcal{Z}\to \mathbb{D} $ where $\mathcal{Z}_0$ is a quasi-étale covering of $X_0$. Indeed, let $\mathcal X^\circ=\mathcal X\setminus X_0$, which is dense in the normal total space $\mathcal{X}$ because $X_0$ is a Cartier divisor in $\mathcal{X}$. 
After a finite base change, the identification $\mathcal{X}^\circ\cong X\times\mathbb{D}^*$ gives the finite normal cover $f^\circ=f\times\mathrm{id}_{\mathbb{D}^*}$ of $\mathcal{X}^\circ$. The singular locus $S=\mathcal{X}^{\rm sing}$ is closed analytic in $\mathcal{X}$ and nowhere dense because its fibers $S_t=S\cap \mathcal{X}_t$ are a finite set of points.
Since $\mathcal{X}^\circ\setminus S=X^{\rm sm}\times\mathbb D^*$ and $f$ is étale over $X^{\rm sm}$, the cover $f^\circ$ is étale over $\mathcal{X}^\circ\setminus S$. Then, the theorem applies giving a finite normal cover $\mathcal{Z}\to\mathcal{X}$ extending $f^\circ$, unique up to isomorphism.

The surface $\mathcal{Z}_0$ is toric. Furthermore, the cover $\mathcal{Z}_0\to X_0$ is determined by the same fan in a finite-index sublattice, consequently each torus invariant point of $X_0$ has a unique preimage. Let $q$ be the limiting singularity of the non-Gorenstein point $p\in \mathcal{X}_t$. Then, the $N$ singularites over $p$ in $Z_t$ collapse into the point $q\in \mathcal{Z}_0$. This is contradictory, since $(\mathcal{Z}_0;q)$ is a T-singularity by Proposition \ref{prop:toric-deg-sing}, and a T-singularity can deform to at most one non-Gorenstein point by \cite[Proposition 2.3]{HP10}.
\end{proof}

\subsection{Proof of Theorem~\ref{thm:deg-toric-ct}}\label{subsec:proof-deg-toric-ct}
We collect the descriptions of the exceptional families $\mathcal{F}$ and $\mathcal{G}$ which appear in the statement of Theorem~\ref{thm:deg-toric-ct}.
In particular, we will see that $\mathcal{G}$ is the union of $\mathcal{F}$ and the surfaces in Theorem~\ref{thm:gorenstein-noncluster}.(3).

\begin{theorem}\label{thm:explicit}
Let $X$ be a del Pezzo surface of degree $d=K_X^2$ with at most $T$-singularities. 
Then the following statements hold:
\begin{enumerate}
\item The surface $X$ does not admit a toric degeneration if and only if one of the following holds: 
\begin{enumerate}  
\item $X\cong X_{F_4}$ for some non-zero homogeneous quartic $F_4\in \cc[x,y]_4$.
\item $d=2$ and $X$ has singularity basket $R(X)=6A_1$.
\item $d=1$ and $X$ has singularity basket $R(X)\in\{6A_1,\ A_3+4A_1,\ 2A_3+2A_1,\ 4A_2\}$.
\item $X$ contains a $D$ or $E$ singularity. Moreover, the singularity basket of $X$ is described in Tables~\ref{tab:gorE}, \ref{tab:gorD} and~\ref{tab:nongorD}.  
\end{enumerate}
\item The surface $X$ is not of cluster type if and only if one of the following holds:
\begin{enumerate}
\item the surface $X$ is as in (1); or 
\item $d=1$ and $X$ is a weighted hypersurface of the form 
\[
\{[x:y:z:w]\mid w^2=z^3+a_4(x,y)z+b_6(x,y)\} 
\subset \pp(1,1,2,3)
\]
where $a_4(x,y)=0$ or $b_6(x,y)=0$.
\end{enumerate} 
\end{enumerate} 
\end{theorem}

\begin{proof}[Proof of Theorem~\ref{thm:deg-toric-ct}]
For (1), we observe that none of the listed surfaces admit a toric degeneration. For (a), it follows that $X_{F_4}$ does not admit toric degenerations by Theorem \ref{thm:nonGor-nontoricdeg}. The surfaces in (b) and (c) all satisfy $|X^{\rm sing}|>\rho(X)+2$ and consequently they do not admit toric degenerations by Proposition~\ref{prop:toric-deg-sing}. For (d), a surface with at most toric singularities only admits $\qq$-Gorenstein deformations to surfaces with toric singularities by \cite[Corollary 7.15]{KSB88}.

Conversely, let $X$ be a non-Gorenstein smoothable del Pezzo surface that does not admit a toric degeneration. Then $K_X^2=1$ and $X$ contains at most one non-Gorenstein point $p$ of type $\frac{1}{4}(1,1)$ by Proposition~\ref{prop:nonbigM} and Theorem~\ref{thm:bigM}. If $X$ contains a non-toric singularity, then Theorem \ref{thm:D/Esing} implies $X$ contains a $D_n$ point and its singularity basket is described in Table \ref{tab:nongorD}. 
If $X$ contains only toric singularities, then Theorem~\ref{thm:nonGor-nontoricdeg} shows that $X\cong X_{F_4}$ for some non-zero homogeneous quartic $F_4\in \cc[x,y]$. 

For the Gorenstein case, if $X$ contains a $D_n$ or $E_n$ singularity, then the possible singularity baskets of $X$ are described in Tables \ref{tab:gorE} and \ref{tab:gorD}. If $X$ contains at most $A_n$ singularities, Theorem~\ref{thm:Gor-cluster-toric-degeneration} shows that Gorenstein del Pezzo surfaces that are of cluster type admit toric degenerations. Moreover, by Corollary~\ref{cor:noncluster-toricdegeneration} it follows that those non-cluster type surfaces in Theorem \ref{thm:gorenstein-noncluster}.(3) admit a toric degeneration. Consequently, $X$ belongs to the list above and the family $\mathcal{F}$ is fully classified. 

The description of the surfaces that are not of cluster type follows directly from Theorem~\ref{thm:unbounded-cluster}, Theorem~\ref{thm:gorenstein-noncluster}, and Theorem~\ref{thm:nonGor-nontoricdeg}.
\end{proof}

\section{Slc degenerations of del Pezzo surfaces}

In this section, we prove the theorems regarding slc degeneration of smooth del Pezzo surfaces. 
First, we state two results due to Hacking on the classification of lc and slc Fano surface pairs (see~\cite[Theorem 5.3 and Theorem 5.5]{Hac04}). 

\begin{theorem}\label{thm:hacking-lc-Fano}
Let $X$ be a normal surface and $C$ be an effective divisor on $X$. Assume that the pair $(X,C)$ is log canonical and $-(K_X+C)$ is ample. Then, the pair $(X,C)$ is one of the following:
\begin{enumerate}
\item[{\rm (I)}] we have $C=0$; 
\item[{\rm (II)}] we have $C\simeq \pp^1$ and $(X,C)$ is plt; 
\item[{\rm (III)}] we have $C\simeq \pp^1\cup\pp^1$ where the curves meet at a single slc node; or
\item[{\rm (IV)}] we have $C\simeq \pp^1$ and there a single singularity $x\in X$ for which the pair $(X,C;x)$ is a strictly log canonical $2$-complemented reduced D-type singularity.
\end{enumerate}
Moreover, in case {\rm I} the surface $X$ has at most one strictly log canonical singularity. In cases {\rm III} and {\rm IV} there is a unique strictly log canonical singularity and the pair is plt away from it. If ${\rm coreg}(X,C)\geq 1$, then we are in cases {\rm I} or {\rm II}.
\end{theorem} 

Now, we turn to describe slc Fano surfaces following Hacking's treatment. In what follows, we may talk about lc Fano surface pairs of Type I, II, III and IV to be the classes described in the previous theorem. 

\begin{theorem}\label{thm:slc-Fano}
Let $X$ be an slc surface with $-K_X$ ample.
Let $\nu\colon Y\rightarrow X$ be its normalization.
We write $Y_1,\dots,Y_k$ for the irreducible components of $Y$ and $C_i\subset Y_i$ for the conductor curves.
Then, the surface $X$ is one of the following:
\begin{enumerate}
\item[{\rm (A)}] the surface $X$ is normal;
\item[{\rm (B)}] the surface $X$ is semi-log terminal, it has two normal components intersecting along a smooth rational curve; 
\item[{\rm(${\rm B}^*$)}] the surface $X$ is irreducible, non-normal, and semi-log terminal, the pair $(Y_1,C_1)$ is of type (II) and $C_1\rightarrow X$ is the quotient by an involution; 
\item[{\rm (C)}] we have $k\geq 2$, each $(Y_i,C_i)$ is of type {\rm III}, we can write $C_i=C_{i,1}+C_{i,2}$ such that $C_{i,2}$ is glued isomorphically via $\nu$ with $C_{i+1,1}$ cyclically; 
\item[{\rm (D)}] we have $k\geq 2$, the pairs $(Y_1,C_1)$ and $(Y_k,C_k)$ are of type {\rm IV}, the pairs $(Y_i,C_i)$ are of type {\em III} for $1<i<k$.
Moreover, we can write $C_i=C_{i,1}+C_{i,2}$ for $1<i<k$ such that $\nu$ glues the pairs of curves 
$(C_1,C_{2,1})$, $(C_{i,2},C_{i+1,1})$ and $(C_{k-1,2},C_k)$ isomorphically for $1<i<k$.
\end{enumerate} 
Moreover, if ${\rm coreg}(X)\leq 1$, then we are in the cases {\rm A}, {\rm B}, or {\rm C}.
\end{theorem} 

Now, we continue with a lemma that allows us to control the index of $T$-singularities which are not contained in some log canonical center.

\begin{lemma}\label{lem:index-of-singularities}
Let $(X,B)$ be a normal projective log canonical pair with $I(K_X+B)\sim 0$. Let $x\in X$ be a closed point which is not contained in some connected component of the non-klt locus of $(X,B)$. If $(X;x)$ is a T-singularity, then its local index is at most $2I$.
\end{lemma} 

\begin{proof}
The Calabi--Yau condition and the existence of log canonical centers implies that ${\rm coreg}(X,B)=0$ (see, e.g.,~\cite{FS20}).
Let $N=\zz^2+\zz(1,sna-1)/(sn^2)$ be the lattice associated to the $T$-singularity $(X;x)$ so $(X;x)$ is defined by the positive orthant. In this case, the $T$-singularity has local index $n$. The primitive vectors associated to the lattice points $v_b=\frac{1}{sn^2}(b,2n-b)$ with $0<b<2n$ induce divisorial valuations $E_b$ with $a_{E_b}(X) \leq 2/n$. Indeed, such lattice vectors are in the first orthant. Therefore, if $n>2I$, each such valuation gives a log canonical place of $(X,B)$. There are at least two such valuations. This implies that ${\rm coreg}(X,B;x)=0$ contradicting the disconnectedness of the non-klt locus.
\end{proof}

We turn to prove that for slc degenerations of smooth del Pezzo surfaces, the components of the normalization are either cluster type or belong to a bounded family.

\begin{proof}[Proof of Theorem~\ref{thm:slc-deg-nice-cases}]
First, we assume that $X$ is normal.
Below, we may write $\pi\colon \mathcal{X}\rightarrow \mathbb{D}$ for the $\qq$-Gorenstein smoothing of $X$. Therefore, we have $\mathcal{X}_0\simeq X$.
Below, we set $d$ to be the degree of the anti-canonical divisor on a general fiber.
Since $X$ is an strictly lc Fano surface, we conclude that its non-klt locus is a single point of local index at most $6$ (see~\cite[Theorem 2.4 and Corollary 2.6.1]{Pro19}).
Let $(X,B)$ be a $N$-complement of $X$ (see~\cite[Theorem 1.4]{Sho00}). Indeed, in this case we can argue that $N\leq 6$ and $N\neq 5$ (see, e.g.,~\cite[Theorem 5]{FFMP22}).
By Lemma~\ref{lem:index-of-singularities}, we conclude that $-2NK_X$ is Cartier and ample. Therefore, the surface $X$ must belong to a bounded family. Thus, the normal surface $X$ is an lc Fano surface for which $-12K_X$ is an ample Cartier divisor.

Now, we turn to prove the statement when $X$ is non-normal and ${\rm coreg}(X)=1$. By Theorem~\ref{thm:slc-Fano}, we are either in the case B or case ${\rm B}^*$. 
Either $X$ has two components intersecting along a rational curve 
or $X$ has a unique component with a nodal rational curve. 
Let $C$ be such rational curve. 
By adjunction, we have $(K_X)|_C=K_C+\Delta_C$ where $(C,\Delta_C)$ is a log Fano pair and $\Delta_C$ has standard coefficients. Let $X_i$ and $X_j$, with $1\leq i\leq j \leq 2$, be the components of the normalization of $X$. 
We let $C_i\subset X_i$ be the pre-image of $C$ on $X_i$ so that the pair $(X_i,C_i)$ is log Fano of coregularity one. Moreover, the curve pair associated to $(K_{X_i}+C_i)|_{C_i}=K_{C_i}+\Delta_{i}$ is naturally isomorphic to $(C_i,\Delta_i)$. For each $i$, we consider the $\qq$-ample line bundle $L_i:=-(K_{X_i}+C_i)$. 

First, we assume that the pair $(X_i,C_i)$ does not admit a $1$-complement. In this case, we argue that for any closed point $p\in C_i$ the local index of $K_{X_i}$ at $p$ is at most $6$. By the classification of log Fano curve pairs with standard coefficients, we conclude that the index can only by larger than $6$ if and only if  
\[
\Delta_i=\left(1-\frac{1}{r}\right)p+\frac{1}{2}q_1+\frac{1}{2}q_2,
\]
for three distinct points $p,q_1$ and $q_2$ in $C_i$.
We argue that in this case $X$ must have precisely two components. Otherwise the quotient $C_1\rightarrow C$ is an involutive quotient and must fix $p$. Therefore, near $p \in C$ the normalization is singular, this contradicts the classification of smoothable semi-log terminal singularities (see, e.g.,~\cite[Proposition 6.1]{Hac04}). 
Thus, we may assume that $(\mathcal{X},X;p)$ is a finite quotient of a log smooth pair (see, e.g.,~\cite{MS21}).
In this case, the local smoothing sheaf restricted to $C$ is a line bundle of degree $C_1^2+C_2^2$ (see~\cite[Lemma 9.2]{Hac04}).
We argue that the local smoothing sheaf admits a section and so $C_1^2+C_2^2\in \zz_{\geq 0}$.
Applying the argument of~\cite[Lemma 2.6]{Pet20} to the canonical covering stack near $C$, we conclude that $H^0(C,\mathcal{L})\neq 0$.
By computing the minimal resolution of $X_i$, we observe that $rL_i^2\in \zz_{>0}$, $rC_i^2 \in \zz$ and $C_i^2\not\in \zz$.
We argue that the local smoothing sheaf admits a section and so $C_1^2+C_2^2\in \zz_{\geq 0}$.
Assume without generality that $C_1^2>0$. 
Using the Hodge-index theorem we can compute 
\[
\frac{1}{r^2} = (L_1\cdot C_1)^2 \geq L_1^2C_1^2 \geq \frac{1}{r}
\]
from where we conclude $L_1^2=C_1^2=\frac{1}{r}$.
If $C_2^2$ was positive, we would get a contradiction.
Thus, we have $C_2^2=-\frac{1}{r}$ and $L_2^2=d-\frac{1}{r}$. Hence, we conclude that $K_{X_2}^2=d$.
We argue that $(X_2;p)$, with $p\in C_2$, is an $A_r$ singularity.
Indeed, let $\widetilde{C}_2$ be the strict tranform of $C_2$ on its minimal resolution.
Then, we have 
\[
-\frac{1}{r} = C_2^2 = \widetilde{C}_2^2 + \frac{1}{2}+\frac{1}{2}+\delta_p
\]
where $\delta_p \in (0,1)$ only depends on the germ $(X_2,C_2;p)$. We conclude that $\delta_p=1-\frac{1}{r}$.
By looking at Hirzebruch-Jung sequences, the only quotient singularity with such $\delta_p$ is an $A_r$ singularity. We conclude that $X_2$ is has only $T$-singularities and Picard rank at least $2$ as it contains a curve of negative self-intersection, namely $C_2$. Noether formula~\eqref{eq:Noether-eq} implies 
$K_{X_2}^2+\rho+\sum_{p\in X_2}\mu_p =10$.
Hence, we get $10\geq d+r+3$. This concludes the statement. By Lemma~\ref{lem:index-of-singularities} and~\cite[Theorem 1.4]{FFMP22}, we conclude that near every point $x\in X$ outside $C$ the divisor $12K_X$ is Cartier. Then, by the previous discussion, we conclude that $12K_X$ is Cartier along $C$. Thus, the divisor $-K_X$ is ample and $-12K_X$ is Cartier. Therefore, the surface $X$ belongs to a bounded family. 

Now, we assume that $(X_i,C_i)$ admits a $1$-complement. 
Let $(X_i,C_i+\Gamma_i)$ be the $1$-complemented surface pair. By perturbing the coefficient of $C_i$ we can see that $X_i$ of Fano type. Note that $\Gamma_i$ is ample. Therefore, the pair $(X_i,C_i+\Gamma_i)$ is of cluster type by Proposition~\ref{prop:cluster-criterion}.
\end{proof}

Now, we proceed to prove the theorem regarding slc degenerations of coregularity zero of the $2$-dimensional projective space.

\begin{proof}[Proof of Theorem~\ref{thm:slc-deg-p2}]
Since we are assuming that ${\rm coreg}(X)=0$, then we are in the cases C or D of Theorem~\ref{thm:slc-Fano}. 

First, we argue that the case D does not occur. 
Let $\pi\colon \mathcal{X}\rightarrow \mathbb{D}$ be the flat projective family with $\mathcal{X}_t\simeq \pp^2$ for $t$ general and $\mathcal{X}_0\simeq X$.
Assume that $X$ is of type D. 
Consider the $D$-type singularity $(Y_1,C_1;y)$.
Therefore, the pair $(Y_1,C_1;y)$ is a strictly log canonical reduced $2$-complement of a $D$-type singularity. Let $(\cc^2,D_2;0)\rightarrow (Y_1,C_1;y)$ be the universal cover of $\pi_1^{\rm reg}(Y_1;y)$. Therefore there is a finite group $G$ acting on $\cc^2$. The divisor $D_2$ is snc with two components and some element of $G$ swap both components. 
We may assume that $G$ is a unitary monomial group.
Therefore, it preserves the link 
$S^3_{\rho}:=\{ (u,v)\mid |u|^2+|v|^2=\rho\}$ of $(\cc^2;0)$. In particular, the group $G$ acts on the Clifford torus 
\[
T_\rho=\{(u,v)\mid |u|=|v|=\rho\sqrt{2}^{-1}\}.
\]
Since some element of $G$ swaps two coordinates, we conclude that $T_\rho/G\simeq K$ is a Klein bottle. Since $G$ acts freely and unitarily outside the origin, the quotient map is a local symplectomorphism. Hence, we conclude that $K\hookrightarrow X$ is a Lagrangian Klein bottle. Note that $K$ lies in the smooth locus of $X$.
Thus, $K$ is contained in the locus where $\pi$ is a submersion. 
Let $K_t$ be the symplectic parallel transport of $K$ in $\mathcal{X}_t$ (see, e.g.,~\cite[Section 2.1]{WW16}).
The symplectic parallel transport preserves the Lagrangian property (see~\cite[Equation (4)]{WW16}). Therefore $K_t$ is a Lagrangian Klein bottle in $\pp^2$.
This contradicts~\cite[Theorem 0.1]{She09}.
Thus, we conclude that $X$ cannot be in the case D.

We may assume that $X$ is of type C. 
In this case, all the singularities of $Y_i$ which are not contained in $C_i$ are Wahl singularities (see, e.g.,~\cite[Propositon 6.2]{Hac04}). Furthermore, each pair $(Y_i,C_i)$ admits a $1$-complement $(Y_i,C_i+\Gamma_i)$ (see~\cite[Theorem 10.1]{Kud04} and~\cite[Theorem 4]{FFMP22}). Since Wahl singularities admit at least one non-canonical exceptional divisor, we conclude that each such Wahl singularity is a node of $C_i+\Gamma_i$. Thus, we conclude that $Y_i^{\rm sing}$ is contained in the support of $C_i+\Gamma_i$. 
Thus, by~\cite[Theorem 3.7]{Mor26}, we conclude that the pair $(Y_i,C_i+\Gamma_i)$ is of cluster type. Finally, we argue that all but at most three of the log Calabi--Yau pairs $(Y_i,C_i+\Gamma_i)$ are toric. 
Note that $C_i+\Gamma_i$ has at least three irreducible components. Thus, provided that $\rho(Y_i)=1$, we conclude that the log Calabi--Yau pair $(Y_i,C_i+\Gamma_i)$ is toric (see, e.g.,~\cite{MS21}). 
We will indeed show that all but at most three of the klt surfaces $Y_i$ have Picard rank at most one.
In what follows, we write $\Delta$ for the double curve of $X\simeq \mathcal{X}_0$ and $p$ for the common point of all the irreducible components.
For each point $x\in \mathcal{X}_0$ we write $M_x$ for its Milnor fiber. 
We apply Euler specialization\cite[Corollary~3.6 and Proposition~4.1]{Ver81}, to conclude that 
\begin{equation}\label{eq:Euler-specialization} 
3=e(\pp^2)=e(\mathcal{X}_t)=\int_{\mathcal{X}_0} e(M_x)de_c(x).
\end{equation}
This formula implies that each strata of $\mathcal{X}_0$ contributes its compact Euler characteristic times the Euler characteristic of the local Milnor fiber of the strata. First, we study the contribution from 
$X\setminus \Delta$. By~\cite[Proposition 6.2]{Hac04}, the Milnor number of each point of $X\setminus \Delta$ is one, we conclude that the contribution of $X\setminus \Delta$ is simply $e_c(X\setminus \Delta)$. Thus, we get that this contribution is 
\[
e_c(X\setminus\Delta)=\sum_{i=1}^k e_c(Y_i\setminus C_i) 
= \sum_{i=1}^k (e(Y_i)-e(C_i))= \sum_{i=1}^k (\rho(Y_i)-1).
\]
Each point in $\Delta\setminus \{p\}$ is a finite quotient of a log smooth pair. Therefore, the contribution to right hand side of equality~\eqref{eq:Euler-specialization} is positive. Thus, we conclude that 
\[
3 \geq \sum_{i=1}^k(\rho(Y_i)-1) + e(M_p).
\]
For our purposes, it suffices to show that $e(M_p)$ is non-negative. 

We argue that the Milnor number of $(X;p)$ is non-negative. Let $M_p$ be its Milnor fiber. First, we argue that $L_p=\partial M_p$ is a $T^2$-bundle over a circle $S^1$. Here, $T^2$ represents a $2$-dimensional torus.
In $X_i$, the link of $(X_i;p)$ is a homotopic to $S^3/\mu$ where $\mu$ is a finite group. In a finite cover $\cc^2\rightarrow X_i$ near $p$ the link is simply $S^3$. We remove from $S^3$ the two open $3$-dimensional solid tori from $S^3$ that correspond to the pre-images of the two curves $C_{i,1}$ and $C_{i,2}$. 
We obtain $T^2\times I$, where $I$ is a closed interval, and $\mu$ acts by translation in the $T^2$ factor. We conclude that in a neighborhood of $X_i\setminus (\cup_{j\neq i} X_j)$ the link $L_p$ is just $T^2\times I$. Gluing around all the $X_i$'s we conclude that $L_p$ is a $T^2$-bundle over $S^1$. The manifold $M_p$ is Stein and so its handle decomposition has indices $0,1$, and $2$ (see~\cite[Theorem 1.3]{Gom98}). Reversing the handle decomposition builds $M_p$ from a collar of $L_p$ by attaching handles of indices $2,3$, and $4$ (see~\cite[\S 4.2, Page 107]{GS99}). Therefore, we have a surjective homomorphism $\pi_1(L)\twoheadrightarrow \pi_1(M_p)$ (see~\cite[\S 4.2, Page 111]{GS99} and~\cite[Proposition 1.26]{Hat02}). The original handle decomposition gives $M_p$ and all its finite covers the homotopy type of a  finite CW complex of dimension at most two. If $e(M_p)<0$, then $b_1(M_p)>0$ and so we can consider a surjection $\pi_1(M_p)\twoheadrightarrow \zz$. 
We consider $M_{p,3}$ be the cover induced by the pre-image of the finite index subgroup $3\zz \leqslant \zz$.
Note that $L_{p,3}=\partial M_{p,3}$ is connected and is a finite cover of $L_p$. In particular, we have that  $\pi_1(L_{p,3})\leqslant \zz^2 \rtimes \zz$ is a finite index subgroup. 
We conclude that $\pi_1(L_{p,3})$ is generated by at most $3$ elements and so $b_1(M_{p,3})\leq 3$.
We conclude that
\[
e(M_{p,3})=1-b_1(M_{p,3})+b_2(M_{p,3})\geq -2.
\]
However, $e$ is multiplicative with respect to finite covers. Thus, if $e(M_p)$ was negative, then $e(M_{p,3})$ would be at most $-3$, leading to a contradiction. We conclude that $e(M_p)\geq 0$ finishing the proof.
\end{proof}

\appendix
\section{Use of AI disclosure}
\label{appendix-A}

During the course of the research AI was used to suggest two crucial ideas. 
The first was to construct weighted Gr\"obner degenerations 
of blow-ups along curvilinear subschemes (see~Lemma~\ref{lem:curvilinear-toric-deg}).
The second was to rule out $D$ type 
conductors on slc degenerations of $\pp^2$.
AI suggested to use the non-existence of Lagrangian Klein bottles in $\mathbb{P}^2$
(proof of Theorem~\ref{thm:slc-deg-p2}).
All other ideas in this paper are due to the authors or the explicitly stated references.
The authors wrote this paper 
in its entirety.
This paper builds on
earlier work of Z\'u\~niga~\cite{Zun26}, 
Urz\'ua and Z\'u\~niga~\cite{UZ24,UZ25},
and Moraga and Z\'u\~niga~\cite{MZ25}.

At the final stage, the
authors also used AI to check the manuscript for mathematical errors and uniformization of the notation. AI only performed changes of notation and did not modify the writing.

\bibliographystyle{habbvr}
\bibliography{bib}
\end{document}